\documentclass[11pt]{article}
\usepackage{amsmath,amssymb,amsthm,mathtools,booktabs}
\usepackage[margin=1in]{geometry}
\usepackage{microtype,needspace}
\usepackage[hidelinks,bookmarksnumbered]{hyperref}
\hypersetup{
  pdftitle={The Pythagoras Number of Real 5 x 5 Biquadratic Forms},
  pdfauthor={Yi Xu and Liqun Qi},
  pdfkeywords={biquadratic form, sum of squares, Pythagoras number, Gram matrix, matrix polynomial}}
\numberwithin{equation}{section}
\newtheorem{theorem}{Theorem}[section]
\newtheorem{proposition}[theorem]{Proposition}
\newtheorem{lemma}[theorem]{Lemma}
\newtheorem{corollary}[theorem]{Corollary}
\theoremstyle{definition}
\newtheorem{algorithm}{Algorithm}

\newcommand{\R}{\mathbb R}
\newcommand{\C}{\mathbb C}
\newcommand{\rank}{\operatorname{rank}}
\newcommand{\im}{\operatorname{im}}
\newcommand{\tr}{\operatorname{tr}}
\newcommand{\diag}{\operatorname{diag}}
\newcommand{\spanv}{\operatorname{span}}
\newcommand{\prj}{\operatorname{proj}}
\newcommand{\I}{\mathcal I}
\DeclareMathOperator{\Sym}{Sym}
\UseRawInputEncoding
\DeclareMathOperator{\Hom}{Hom}
\DeclareMathOperator{\codim}{codim}
\DeclareMathOperator{\BSR}{BSR}
\newcommand{\runin}[1]{\par\Needspace{3\baselineskip}\medskip
  \noindent\textit{#1.}\enspace\ignorespaces}
\newcommand{\subargument}[2]{\subsubsection{#2}\label{st:#1}}
\newcommand{\stepref}[1]{\ensuremath{\mathsection}\ref{st:#1}}
\newcommand{\steprange}[2]{\ensuremath{\mathsection\mathsection}\ref{st:#1}--\ref{st:#2}}

\makeatletter
\renewcommand{\@fnsymbol}[1]{\ifcase#1\or\ensuremath{*}\or
  \ensuremath{\dagger}\else\@arabic{#1}\fi}
\makeatother

\title{The Pythagoras Number of Real\\[2pt]
  $5\times 5$ Biquadratic Forms\thanks{Zenodo. doi:10.5281/zenodo.25445584.}}
\author{Yi Xu\thanks{School of Mathematics, Southeast University, Nanjing
211189, China. Nanjing Center for Applied Mathematics, Nanjing 211135,
China. Jiangsu Provincial Scientific Research Center of Applied
Mathematics, Nanjing 211189, China.
\texttt{yi.xu1983@hotmail.com}}
\qquad and \qquad
Liqun Qi\thanks{Jiangsu Provincial Scientific Research Center of Applied
Mathematics, Nanjing 211189, China. Department of Applied Mathematics,
The Hong Kong Polytechnic University, Hung Hom, Kowloon, Hong Kong.
\texttt{maqilq@polyu.edu.hk}}}
\date{\today}

\begin{document}
\maketitle

\begin{abstract}
Every real biquadratic form in two sets of five variables that is a
sum of squares of bilinear forms is a sum of at most seventeen such
squares. This bound is sharp. We give eight real zeros that force a
unique positive semidefinite Gram matrix of rank seventeen. If seventeen
squares did not suffice, the set of sums of
seventeen squares would have a boundary in the interior of the cone
of all sums of squares. At a general point of this boundary a normal
gives a flat bilinear map with an eight-dimensional target.
A cyclic self-adjoint operator then reduces the problem to a
$3\times3$ matrix of binary quartics and two systems of moment
equations. We bound the dimension of the resulting families by
examining the rank of the matrix at the roots of its determinant,
including roots of arbitrary multiplicity. The same bound settles
the second-order Zarankiewicz number at $5\times5$, where the
combinatorial and the polynomial value coincide,
$\BSR(5,5)=z_2(5,5)=17$.
\end{abstract}

\begingroup\small
\noindent\textbf{Keywords.} Biquadratic form, sum of squares, Pythagoras
number, Gram matrix, matrix polynomial,
second-order Zarankiewicz number.

\smallskip
\noindent\textbf{2020 Mathematics Subject Classification.}
Primary 11E25, 14P10. Secondary 05C35, 15A63, 90C22.\par
\endgroup

\section{Introduction}\label{sec:intro}

Let $A$ and $B$ be the spaces of real linear forms in $m$ and $n$
variables, respectively. A bilinear form $h\in V=A\otimes B$ has the
form $h(x,y)=x^\top H y$. Write $\Sigma_{m,n}$ for the cone of sums
of squares of such forms. For $F\in\Sigma_{m,n}$ put
\[
 \ell(F)=\min\left\{r:F=\sum_{i=1}^r h_i^2,\ h_i\in V\right\},
 \qquad P_n(m)=\max_{F\in\Sigma_{m,n}}\ell(F),
\]
where $\ell(0)=0$. The integer $P_n(m)$ is also denoted by
$\BSR(m,n)$. Under the Segre embedding of
$\mathbb P^{m-1}\times\mathbb P^{n-1}$, the bilinear forms are precisely
the restrictions of linear forms. Thus $P_n(m)$ is the Pythagoras
number of this real projective variety. We determine this number for two sets of five variables.

\begin{theorem}\label{main:exact}
Every sum of squares of real bilinear forms in two sets of five
variables can be written as a sum of seventeen squares, and some
require all seventeen. In particular,
\[
                         P_5(5)=\BSR(5,5)=17 .
\]
\end{theorem}

Blekherman, Sinn, Smith and Velasco \cite{BSSV} relate the Pythagoras
number to the quadratic equations that remain after projection from
points of the variety. For biquadratic forms, see \cite{BDZ} and the
survey \cite{QO}. In the four-column case \cite{XQ}, the analysis of
the boundary of the sum-of-squares cone gives, in particular,
$P_4(5)=13$. Here we study a different boundary, one that could occur
inside the cone itself. Throughout the paper we consider only forms
that admit a sum-of-squares representation.

\subsection{The second-order number}

The value $P_5(5)$ also settles the combinatorial parameter that
bounds it from below. Call two cells of an $m\times n$ array
\emph{incomparable} when they are in different rows and different
columns, and let $z(m,n)$ be the largest number of cells no two of which
lie in a common $2\times2$ subarray, the Zarankiewicz number. A
\emph{display} is a sum with one square per edge,
\[
 P_G=\sum_{(i,j)\in E_1}(x_iy_j)^2
     +\sum_{(i,j;k,l)\in E_2}(x_iy_j+x_ky_l)^2 ,
\]
whose length is $|E_1|+|E_2|$. It is \emph{irreducible} when the
recursive-line certificate of L\"ofberg and Qi \cite{LQ} does not reduce
it to a shorter sum of squares, so that its own length is the length of
$P_G$. They define $z_2(m,n)$ as the largest length of an irreducible
display with $|E_1|=z(m,n)$, and they prove
\begin{equation}\label{eq:z2chain}
              z_{RL}(m,n)\le z_2(m,n)\le\BSR(m,n),
\end{equation}
where $z_{RL}$ is their recursive-line number. Since an irreducible
display of length $r$ is a sum of $r$ squares, the second inequality of
\eqref{eq:z2chain} is immediate; the first is the content of their
recursive certificate. Dropping the requirement that the singleton
cells be maximum gives the augmented number $z_{2A}$, and relaxing
exclusivity for secondary halves gives the extended number $z_{2M}$;
both classes still consist of irreducible displays, so
$z_2\le z_{2A}\le\BSR$ and $z_2\le z_{2M}\le\BSR$.

At $5\times5$ the upper bound of Theorem~\ref{main:exact} meets the
combinatorial lower bound, and the second-order hierarchy is pinned at
its bottom.

\begin{corollary}\label{cor:z255}
$z_2(5,5)=z_{2A}(5,5)=z_{2M}(5,5)=17$. Consequently
\[
      \BSR(5,5)=z_{2M}(5,5)=z_{2A}(5,5)=z_2(5,5)=17 .
\]
\end{corollary}

\begin{proof}
Theorem~\ref{main:exact} gives $\BSR(5,5)=17$, and every irreducible
display is a biquadratic sum of squares, so $z_2(5,5)\le17$ and likewise
$z_{2A}(5,5),z_{2M}(5,5)\le17$. In the other direction
L\"ofberg and Qi \cite[Proposition~4.22]{LQ} prove $z_{RL}(5,5)=17$, and
\eqref{eq:z2chain} gives $z_2(5,5)\ge z_{RL}(5,5)=17$. Hence
$z_2(5,5)=17$, and $z_2\le z_{2A}$ together with $z_2\le z_{2M}$ forces
both remaining values to be $17$.
\end{proof}

Two consequences are worth recording. First, no overtake occurs at
$5\times5$: the augmented parameter, which overtakes $z_2$ at $4\times4$
through the eleven-square display, stays at seventeen here. Second, the
chain $z_{2M}(5,5)=z_{2A}(5,5)=z_2(5,5)$ shows that the combinatorial
lower bound is already sharp at $5\times5$, so any improvement of
$\BSR(5,5)$ beyond seventeen would have to come from a form whose
shortest representation is not an irreducible display at all.

\subsection{Gram matrices and quadratic relations}

Order the products $x_i y_j$ first by $i$ and then by $j$, and let $z$
be the column of these products. With this choice of basis the
multiplication map is
\[
 \mu:\Sym^2 V\longrightarrow\Sym^2 A\otimes\Sym^2 B,\qquad
 X\longmapsto z^\top Xz .
\]
We use $u\odot v=(u\otimes v+v\otimes u)/2$. A positive semidefinite
Gram matrix for $F$ is a matrix $X\succeq0$ with $\mu(X)=F$.
Factoring $X$ gives
\[
        \ell(F)=\min\{\rank X:X\succeq0,\ \mu(X)=F\}\le mn .
\]
In particular, the maximum defining $P_n(m)$ exists.

In every $2\times2$ submatrix of $(x_i y_j)$ the products
on the two diagonals agree. These relations give
\[
 I=\ker\mu=\Lambda^2 A\otimes\Lambda^2 B,\qquad
 \dim I=\binom m2\binom n2 .
\]
Indeed, they have disjoint supports in the matrix coordinates, and
their number is the difference between the dimensions of the source
and target of the surjective map $\mu$. The image of $\mu^*$ is the
annihilator of $I$. For $L\subset V$ write
$\I(L)=I\cap\Sym^2 L$. If $\mu(X_0)=F$, all symmetric representatives
of $F$ form the affine space $X_0+I$. Its positive semidefinite part
is compact, since the trace is the sum of the coefficients of
$x_i^2y_j^2$ in $F$.

For $m=n=5$ this description already gives $P_5(5)\le20$. Indeed,
let $X$ be an extreme point of the compact set of positive semidefinite
Gram matrices of $F$, and put $L=\im X$. If $0\ne R\in\I(L)$,
then $X\pm\varepsilon R$ are both positive semidefinite for sufficiently
small $\varepsilon>0$, contradicting extremality. Hence multiplication
is injective on $\Sym^2 L$. Writing $p=\rank X$, we obtain
\[
                 \binom{p+1}{2}\le \dim(\Sym^2 A\otimes\Sym^2 B)=225 .
\]
This estimate permits ranks eighteen, nineteen and twenty. To reach
seventeen we shall use the position of the kernel as well as its
dimension.

\subsection{Eight zeros and a unique Gram matrix}

\begin{proposition}\label{prop:17lower}
There exists $F\in\Sigma_{5,5}$ whose only positive semidefinite Gram
matrix has rank seventeen.
\end{proposition}

\begin{proof}
Take the five vectors $e_i\otimes e_i$, $1\le i\le5$, and the three
vectors $x\otimes y$ in the following table.
\[
 \begin{array}{c|c}
 x^\top&y^\top\\\hline
 (1,1,1,1,1)&(1,1,1,1,1)\\
 (1,0,1,-1,-1)&(0,-1,-1,-1,0)\\
 (0,1,1,-1,1)&(-1,-1,0,1,0)
 \end{array}
\]
Let $Z$ have these eight columns. The last three columns are independent
even on the three coordinates $(1,2),(1,5),(2,1)$, so $\rank Z=8$.
Put
\[
 P=I_{25}-Z(Z^\top Z)^{-1}Z^\top,\qquad F=z^\top Pz .
\]
The orthogonal projection $P$ has rank seventeen. If $X\succeq0$
represents $F$, then $XZ=0$, since $F$ vanishes at each of the eight
points. Thus $R=X-P$ belongs to $I$ and annihilates all eight columns.

Put $J_{ij}=e_i e_j^\top-e_j e_i^\top$ for $i<j$. The one hundred
matrices $J_{ij}\otimes J_{kl}$ form a basis of $I$. Applying $R$ to
$e_a\otimes e_a$ kills the coefficient of every term with
$a\in\{i,j\}\cap\{k,l\}$, as the nonzero outputs of these terms occupy
distinct coordinates. This leaves thirty coefficients.

Order the remaining basis elements lexicographically by $(i,j,k,l)$.
For each basis element form a column by applying it to the last three
points in order, reading off the twenty off-diagonal entries in row
order at each point. In the resulting $60\times30$ matrix select rows
\[
 \begin{gathered}
 2,3,4,5,7,8,10,11,14,16,19,21,22,24,25,\\
 26,28,29,30,33,34,41,42,44,45,46,48,49,50,52 ,
 \end{gathered}
\]
numbered from one. This minor is $416$. For a shorter verification of
nonvanishing, work modulo three, at each step moving the first available
nonzero pivot into place by a row interchange. There are seventeen
interchanges. The pivots equal $-1$ in positions
\[
 4,5,6,7,9,11,12,14,15,17,20,21,23,24,27,28,29,30
\]
and $1$ elsewhere. Hence $R=0$, proving uniqueness.
\end{proof}

\subsection{The upper bound}

The difficulty is to bound the length throughout $\Sigma_{5,5}$.
Even a full-dimensional family of sums of seventeen squares could
leave an open subset of this cone uncovered. If such a subset exists,
its boundary inside the cone supplies both a normal and a second-order
inequality. In Proposition~\ref{int:normal} we use them to obtain a
$100$-dimensional family of flat bilinear maps. Sections~\ref{cv:zeros}
and~\ref{cv:pencil} examine the zeros and rank-two relations of these
maps. The outcome is a cyclic operator on an eight-dimensional space.

Section~\ref{pa:section} uses the cyclic basis to describe a map, up
to changes of coordinates, by a matrix $D$ of binary quartics and an
invertible $6\times6$ matrix $c$ of moments. The cofactor matrix of
$D$ and a second matrix formed from the moments determine an integer
$r$. The essential dimension estimate is
\[
               r\in\{4,5\},\qquad \dim\{(D,c)\}\ge 36+r .
\]
Algorithm~\ref{alg:span} in Appendix~\ref{app:data} gives a common
method for the larger rank calculations.

The rest of the proof gives the opposite bound $35+r$.
If $D$ has rank two at every root of $\det D$, we work in the quotient
by the determinant, retaining the multiplicity of each root
(Sections~\ref{sec:simple} and~\ref{sec:mult}). If the rank drops to
one, evaluation at that root leads to a smaller system of moment
equations (Sections~\ref{sec:rankone} and~\ref{sec:half}).
Three linear algebra facts enter at different points. Symmetry of two
successive moments rules out a common factor of the entries of $D$
(Lemma~\ref{tool:mom}). The first increase in dimension of a sum
of iterated images bounds all later increases (Lemma~\ref{tool:growth}).
A pairing on a subspace and its image gives a direct sum decomposition
(Lemma~\ref{tool:pair}). The table in Section~\ref{sec:half} collects
the dimension bounds and completes the proof.

\section{An interior boundary in the five-by-five case}\label{int:section}

Throughout this section $\dim A=\dim B=5$. Write $V=A\otimes B$,
$\mathcal F=\Sym^2 A\otimes\Sym^2 B$ and
$I=\ker\mu=\Lambda^2 A\otimes\Lambda^2 B$. We abbreviate $x\otimes y$
to $xy$ and use transposes for dual maps.
Given a surjection $T:V\to E$ and a nondegenerate symmetric bilinear
form $G$ on $E$, we call $T$ \emph{flat} if
\begin{equation}\label{int:flat}
 G(T(x,y),T(z,b))=G(T(x,b),T(z,y)).
\end{equation}
Equivalently, $Q=T^\top GT$ belongs to $\im\mu^*$, or
$\tr(QR)=0$ for all $R\in I$. We write $P_x=T(x,B)$, $S_y=T(A,y)$
and $B_\ell(x,y)=\ell T(x,y)$. The joint image of two slices is the
sum of their images.

\begin{proposition}\label{int:normal}
If $P_5(5)>17$, there are an eight-dimensional real space $E$, an
indefinite nondegenerate form $G$ on $E$ and a nonempty smooth real
open subset of the variety of flat surjections $T:V\to E$ with the
following properties.
\begin{enumerate}
\item For fixed $G$ this open subset has dimension $100$. The
corresponding forms $Q$ constitute a smooth family of dimension $72$.
Writing $W=\ker T$, we have $\dim W=17$ and $\I(W)=0$. On $I$, the
maps $R\mapsto RT^\top$ and $R\mapsto TRT^\top$ have ranks $100$ and
$35$, respectively. The annihilator of the tangent space to the flatness
equations is $\{RT^\top G:R\in I\}$.
\item There is a positive definite form $X$ on $W$ for which $X\otimes G$
is negative definite on the real space
\[
 \mathcal K=\{RT^\top:R\in I,\ TRT^\top=0\}\subset W\otimes E.
\]
\item Over $\C$, every nonzero $\ell$ gives a form $B_\ell$ of rank at
least two. Each row or column slice in a nonzero direction has rank at
least four, and a general slice has rank five. Two slices in linearly
independent row directions have joint image of dimension at least
six, and likewise for column directions.
\item At every zero $T(x,y)=0$ with $x,y\ne0$, we have
$P_x=S_y^\perp$. Both spaces have dimension four and their intersection
has dimension at most three. At a real zero the two spaces are complementary.
\end{enumerate}
\end{proposition}

We prove the proposition in several steps. Orthogonal complements refer
to the specified bilinear form, even after complexification. When using
negative definiteness over $\C$ we pass to the associated Hermitian form.

\subsection{A smooth section and a second-order condition}

Consider $\sigma:V^{17}\to\mathcal F$, $h\mapsto\sum_i h_i^2$.
Its image $\Sigma_{17}$ is semialgebraic and closed. Indeed, the sum
of the coefficients of the $x_i^2y_j^2$ is $\sum_i\|h_i\|^2$, so the
preimage of a bounded set is bounded.

The differential of $\sigma$ is surjective at some point. Identify
$V^*$ with the space of $5\times5$ matrices and take any
eight-dimensional subspace $L$ of the skew-symmetric matrices. The
$2\times2$ minors span all quadrics on the skew-symmetric matrices.
They give the squares and the products with a common index directly.
For $i<j<k<l$ put $a=z_{ij}z_{kl}$, $b=z_{ik}z_{jl}$,
$c=z_{il}z_{jk}$. Three minors give $b-c,a+c,-a+b$, which are
independent. Now choose the $h_i$ to form a basis of the annihilator of
$L$. If $\lambda$ annihilates $\im d\sigma_h$, then $\mu^*\lambda$
belongs to $\Sym^2 L$ and annihilates all the minors. Thus it is zero.
A maximal Jacobian minor nonzero at this point remains nonzero on a
dense open set. It follows that $\Sigma_{17}$ is the closure of its
interior.

Suppose that the cone $\Sigma$ of sums of squares properly contains
$\Sigma_{17}$. Since $\Sigma$ is convex with nonempty interior,
$\operatorname{int}\Sigma$ meets the complement of $\Sigma_{17}$.
The relative boundary of $\Sigma_{17}$ in $\operatorname{int}\Sigma$
separates two open sets and hence contains a smooth piece $M$ of
dimension $224$. We use semialgebraic smooth stratification and the
dimension theorem as in \cite{BCR}. Indeed, a semialgebraic set of
codimension at least two cannot separate a convex open set, as one
can join any two points of its complement by two segments through a
general intermediate point. Near a general point of a top-dimensional
boundary stratum there is no other boundary stratum. Since
$\Sigma_{17}$ is the closure of its interior, it locally occupies
precisely one side of $M$. Stratify $\sigma^{-1}(M)$ so that the
projection has constant rank on each stratum. Discard the closures
of the images of the strata on which this rank is less than $224$.
The local section theorem then gives, after shrinking $M$, a smooth
semialgebraic map $p\mapsto h(p)$ with $\sigma(h(p))=p$.

Express $M$ locally as the graph of a smooth semialgebraic function.
Subtract this function from the last coordinate, changing the sign if
necessary, to get a defining function $\rho$ with $\Sigma_{17}$ on the
side $\rho\le0$. Put $\lambda=d\rho_p$, $Q=\mu^*\lambda$ and
$W=\spanv\{h_i\}$. The local maximum of $\rho\circ\sigma$ and the
section identity give
\begin{equation}\label{int:tangent}
 \mu(W\odot V)=T_pM=\ker\lambda,\qquad W\subset K=\ker Q.
\end{equation}
Since $\lambda(p)=0$ and $p\in\operatorname{int}\Sigma$, the form
$Q$ is indefinite. If the complex annihilator of $W$ contained a
nonzero decomposable covector, its square would yield a rank-one
normal annihilating $\mu(W\odot V)$, contrary to uniqueness of the
normal direction. If $p$ admitted a shorter representation, we could
pad it with zeros and perturb a zero summand in a positive direction
of $Q$. The quadratic term of $\rho$ along this perturbation would
be positive. Thus the $h_i$ are independent and $\dim W=17$.
A nonzero relation in $\I(W)$ would allow us to move from a positive
definite Gram matrix on $W$ to the positive semidefinite boundary,
giving a shorter representation. Hence $\I(W)=0$.

Shrink $M$ so that $q=\rank Q\le8$ is constant. Fix a signature matrix
$G$ on a real space $E$ of dimension $q$ and choose a smooth
semialgebraic family of surjections $T$ with $Q=T^\top GT$.
For this, a fixed basis change makes all leading principal minors of
a principal block of order $q$ nonzero throughout a neighborhood.
Successive completion of squares and normalization by positive square
roots determine the first $q$ columns. Their pairings with the
remaining columns determine those columns as well.
Then $T$ satisfies \eqref{int:flat}, and $B_\ell$ has rank at least
two for each nonzero $\ell\in E^*_{\C}$. Put $c=\dim(K/W)=8-q$.
Let $X$ be the inner product on $W$ for which the $h_i$ are orthonormal.

\begin{lemma}\label{int:negative}
Define $\Phi:W\otimes E\to T_p^*M$ by
\[
 \Phi(w\otimes e)(u)=(\partial_u Q)(w,\widetilde e)=G((\partial_u T)w,e),
 \qquad u\in T_pM,\quad T\widetilde e=e .
\]
Then $X\otimes G$ is negative definite on $\ker\Phi$.
\end{lemma}
\begin{proof}
If $\sum_i h_i a_i=0$, the negative semidefinite Hessian of
$\rho\circ\sigma$ gives $\sum_i Q(a_i,a_i)\le0$. Equality makes the
Hessian pair this direction to zero with every other direction.
Thus $\sum_i Q(a_i,b_i)=0$ for arbitrary $b_i$, so that each $a_i\in K$.

Now let $\xi=\sum_i h_i\otimes Ta_i\in\ker\Phi$ and put
$v=\sum_i h_i a_i\in T_pM$. We have $D^2\rho(u,v)=0$ for all tangent
vectors $u$, so $\partial_v\lambda$ is proportional to $\lambda$.
Differentiating $Q(h_i,-)=0$ gives $\partial_v h_i\in K$.
Since $v=2\sum_i h_i\partial_v h_i$, replacing $a_i$ by
$a_i-2\partial_v h_i$ leaves $\xi$ unchanged and reduces the claim to
the preceding paragraph.
\end{proof}

\subsection{Flatness and the inertia of a slice}

\begin{lemma}\label{int:wedge}
Let $U:D\times C\to F$ be a real bilinear map satisfying
\eqref{int:flat} for a nondegenerate form $g$, and let
$c_1,\ldots,c_t$ be a basis of $C$ with $t\ge2$. If
$\sum_i g(v_i,v_i)$ is negative definite on the kernel of
\[
 F^t\longrightarrow D^*,\qquad (v_i)\longmapsto\big[z\mapsto\textstyle\sum_i g(U(z,c_i),v_i)\big],
\]
then $g$ is negative definite.
\end{lemma}
\begin{proof}
Suppose that the positive index of $g$ is $p>0$. In a signature
basis, write the coordinates of $U$ as matrices with $t$ columns.
Concatenate the positive blocks horizontally to form $M_+$ and the
negative blocks to form $M_-$. The hypothesis implies that
$M_+u=M_-v$ with $(u,v)\ne0$ forces $\|u\|<\|v\|$. Hence $M_+$
has full column rank, and a change of basis in $D$ gives
\[
 M_+=\binom{I_{pt}}{0},\qquad M_-=\binom{D_0}{N}.
\]
Subtract from each row of $D_0$ its orthogonal projection onto the
row space of $N$, obtaining $D_*$. This simultaneous row operation
leaves $M_+$ unchanged. Since $D_*$ kills $(\ker N)^\perp$ and
$\|D_*v\|<\|v\|$ for nonzero $v\in\ker N$, we have
$\|D_*\|_{\rm op}<1$.

In the first $t$ rows the positive blocks are $I_t,0,\ldots,0$.
Write the negative blocks there as $D_j$ and their concatenation
as $D'$. Comparing $2\times2$ minors in the flatness identity gives
$\sum_j\Lambda^2 D_j=I$. Pair the transposed identity with
$a\wedge b$ for orthonormal vectors $a,b$. Then
\[
 1\le\sum_j\|D_j^\top a\|\,\|D_j^\top b\|
 \le\|(D')^\top a\|\,\|(D')^\top b\|<1,
\]
a contradiction.
\end{proof}

Whenever we mark a slice, a kernel or a zero at a general boundary
point below, we may extend the marked data smoothly along the boundary
near this point. Indeed, adjoin the directions and kernel bases as
coordinates, separating real and imaginary parts for complex data.
Stratify by the relevant ranks and intersection dimensions, refining
the stratification so that the projection to $M$ has constant rank
on each stratum. After removing the closures of the images of
strata of deficient rank, every remaining marked point lies on a
stratum projecting submersively to $M$. Finitely many such operations
still leave a nonempty open subset.

For a nonzero row direction $x$ write
\[
 P=P_x,\qquad F=P^\perp,\qquad C=\{b:xb\in W\},\qquad t=\dim C .
\]
Flatness gives $T(A,C)\subset F$. Differentiate $T(x,b)=0$ and
pair with $e\in F$ to get
\begin{equation}\label{int:slice}
 \Phi(xb\otimes e)(u)=-G(T(\partial_u x,b),e),\qquad b\in C .
\end{equation}
The same argument applies to columns.

\begin{lemma}\label{int:real}
For real $x$, the space $F$ is nondegenerate if $t\ge1$ and negative
definite if $t\ge2$. If $c\le1$, every complex direction $[x]$ with
$t\ge2$ is a real projective point.
\end{lemma}
\begin{proof}
For real $x$, suppose $0\ne e\in F\cap F^\perp$ and take
$0\ne b\in C$. Since $T(A,C)\subset F$, equation \eqref{int:slice}
puts $xb\otimes e$ in $\ker\Phi$. This nonzero tensor is isotropic,
contradicting Lemma~\ref{int:negative}. For $t\ge2$ choose a basis
$b_i$ of $C$ with the $xb_i$ orthonormal. By \eqref{int:slice} the
kernel in Lemma~\ref{int:wedge} for $T:A\times C\to F$ embeds into
$\ker\Phi$ via $(v_i)\mapsto\sum_i xb_i\otimes v_i$. It follows
that $F$ is negative definite.

For a complex direction, take independent $b,d\in C$. By
\eqref{int:slice} and flatness,
\[
 xb\otimes T(\bar x,d)-xd\otimes T(\bar x,b)\in\ker\Phi_{\C}.
\]
Both right factors lie in $F\cap\bar P$, on which the Hermitian
pairing vanishes identically. Negative definiteness on the
complexification of the kernel in Lemma~\ref{int:negative} forces
the displayed tensor to vanish. Thus $T(\bar x,C)=0$.
If $x,\bar x$ are independent, let $U,L$ be the real forms of
$\spanv(x,\bar x)$ and $C+\bar C$, respectively. Then $T(U,L)=0$.
If $C=\bar C$, we have $U\otimes L\subset W$, and a $2\times2$
rectangle contradicts $\I(W)=0$. Otherwise $\dim L\ge3$.
Since $\dim\Hom(U,K/W)\le2$, some nonzero real $b\in L$ satisfies
$Ub\subset W$. Also $\dim(aL\cap W)\ge2$ for each nonzero real
$a\in U$. Hence both $P_a^\perp$ and $S_b^\perp$ are negative
definite. As $P_a\perp S_b$, this contradicts the indefiniteness of $G$.
\end{proof}

\subsection{Excluding normal ranks at most seven}

Let $U,L$ be the spaces of inactive row and column directions,
defined by $P_x=0$ and $S_y=0$, respectively. Put $u=\dim U$,
$v=\dim L$, $a=5-u$ and $b=5-v$. If $q\ge5$, then $c\le3$.
Any inactive real row would give $t\ge5-c\ge2$, so
Lemma~\ref{int:real} would make $G$ negative definite. Thus $a=b=5$
in this range. For every $q$, each nonzero slice on the quotient
spaces has rank at least two. Indeed, if $T(x,y)=e\gamma(y)$, choose
$\gamma(d)=1$. Then
$G(e,T(z,y))=\gamma(y)G(e,T(z,d))$ gives a nonzero rank-one pairing.

\begin{lemma}\label{int:full}
On the quotient spaces $A/U,B/L$, a general column slice
$T_y=T(-,y)$ and a general row slice are injective, and $a,b<q$.
\end{lemma}
\begin{proof}
Take a general real $y$ and write $s=\dim S_y$,
$R_0=S_y\cap S_y^\perp$ and $r=\dim R_0$. We have $r<s$.
Otherwise every column image would be totally isotropic, and
polarization in the column variable together with flatness would
give $G=0$. If $s<a$, then for each nonzero $x$ in the kernel on
$A/U$ we have
\[
 0\ne P_x\subset R_0 .
\]
To see the inclusion in $S_y$, extend $x$ as $y$ varies on the
open set of maximal rank and differentiate $T(x,y)=0$.
Orthogonality follows from flatness. Thus $r\ge2$.
Represent $A/U$ by a fixed complement in $A$. Since $P_x$ is
degenerate, Lemma~\ref{int:real} forces $xB\cap W=0$.
Choose $J:V\to\R^c$ whose restriction to $K$ has kernel $W$. Then
\begin{equation}\label{int:odd}
 B\longrightarrow R_0\oplus\R^c,\qquad d\mapsto(T(x,d),J(xd))
\end{equation}
is injective. The inequalities $r\ge5-c=q-3$ and
$2r+1\le r+s\le q$ leave only $q=5,r=2,s=3$. Hence $a=5$
and $x$ varies in a two-dimensional space. The determinant in
\eqref{int:odd} is a real homogeneous quintic in $x$ and therefore
has a zero on any semicircle joining antipodal points.
This contradicts injectivity. Interchanging the factors proves the
other assertion on slices.

If $a=q$, use a general column to identify the row quotient with
$E$. By flatness the other columns become commuting $G$-self-adjoint
operators. Pairing with a common eigenvector over $\C$ gives a nonzero
rank-one form, a contradiction. The same argument excludes $b=q$.
\end{proof}

If $q\le4$, then $u,v\ge6-q$. For $w\in U\otimes L$,
extend the two inactive spaces locally and differentiate to obtain
$(\partial_s T)w=0$. By Lemma~\ref{int:negative},
$W\cap(U\otimes L)=0$, since otherwise we could tensor a nonzero
element of this intersection with a positive direction. Thus $uv\le c$,
leaving only $q=4,u=v=2$. Fix $0\ne x\in U$. Then
\[
 \dim\big(W\cap(xB+U\otimes L)\big)\ge b+uv-c=3.
\]
Take an orthonormal basis $z_i=xb_i+w_i$ of the intersection, where
$w_i\in U\otimes L$. The $b_i$ are independent modulo $L$ since
$W\cap(U\otimes L)=0$. Extend $x$ in the inactive row space,
keep the $b_i$ fixed and differentiate $T(x,b_i)=0$. As
$(\partial_s T)w_i=0$, for every $e\in E$ we obtain
\[
 \Phi(z_i\otimes e)(s)=G((\partial_s T)z_i,e)=-G(T(\partial_s x,b_i),e).
\]
Applying Lemma~\ref{int:wedge} to $T:A\times\spanv\{b_i\}\to E$
makes $G$ negative definite. Rank $q=5$ is also impossible by
Lemma~\ref{int:full} and $a=5$.

\begin{lemma}\label{int:six}
We have $q\ne6$.
\end{lemma}
\begin{proof}
Suppose $q=6$. A general column image is a hyperplane.
If some such image is nondegenerate, choose orthonormal coordinates
over $\C$ and write this column and the other four as
\[
 T_0=\binom I0,\quad T_i=\binom{M_i}{f_i^\top},\quad
 M_i=M_i^\top,\qquad [M_i,M_j]=f_j f_i^\top-f_i f_j^\top .
\]
The last two identities follow from flatness. If the $f_i$ span at
most a line, the $M_i$ commute. A common eigenvector extended by a
zero coordinate then gives a rank-one pairing.
Suppose some nontrivial linear combination of $T_1,\ldots,T_4$ has
$f=0$. Its upper block $M$ commutes with all the $M_i$. Commuting
$M$ with the right side of the commutator identity gives
$(Mf_j)\odot f_i=(Mf_i)\odot f_j$. For independent $f_i,f_j$,
comparison of coefficients yields $Mf_i=\lambda f_i$ and
$Mf_j=\lambda f_j$. Pairing the remaining vectors with these shows
that the same $\lambda$ works for all the $f_i$.
The space $\im(M-\lambda I)$ is therefore invariant under the
$M_i$ and orthogonal to all $f_i$, and the restrictions of the
$M_i$ to it commute. A nonzero image again yields a common
eigenvector. A zero image gives an inactive column after subtraction
of $\lambda T_0$. Thus the four $f_i$ are independent.

Put $g_{ij}=M_i f_j-M_j f_i$. The Jacobi identity gives
\[
 g_{ij}\odot f_k+g_{jk}\odot f_i+g_{ki}\odot f_j=0 .
\]
Complete the four vectors to a basis. The components outside their
span and the coefficients of $f_k^2$ give
$g_{ij}\in\spanv(f_i,f_j)$. The coefficients of $f_j\odot f_k$
then give $g_{ij}=t_i f_j-t_j f_i$. Thus the symmetric matrices
$\left(\begin{smallmatrix}M_i&f_i\\ f_i^\top&t_i\end{smallmatrix}\right)$
commute. The first five coordinates of a common eigenvector cannot all
vanish. Pairing it with the $T_i$ and $T_0$ again gives a rank-one form.

It remains to consider the case in which a general real column image
is degenerate. On a small open ball take a real analytic section
$e(y)=T_y x(y)$ spanning $S_y^\perp$. Differentiate along $y+td$.
Flatness gives $e'+T_d x\in\R e$. Multiplying both $e$ and $x$ by
a nonvanishing analytic function along the line removes this multiple,
so we can arrange
\[
 e'=-T_d x,\qquad T_y x'=-2T_d x ,
\]
where $y$ now denotes the moving column. Differentiate $G(e,e)=0$
twice and use $G(e,T_d x')=G(T_d x,T_y x')$ to obtain
$G(T_d x,T_d x)=0$. Put $C_{ij}=G(T_d x^{(i)},T_d x^{(j)})$.
Since $T_y x^{(i+1)}=-(i+2)T_d x^{(i)}$, flatness gives
\[
 (i+2)C_{ij}=(j+1)C_{i+1,j-1}\qquad(j\ge1).
\]
For fixed $i+j$ the entries are positive rational multiples of one
another. Successive differentiation of $C_{00}=0$ gives
$C_{ij}=0$ for every $i,j$. Thus the positive-order derivatives of
$e$ are mutually orthogonal, including self-pairings.
The Taylor series shows that $e(t)-e(0)$ is isotropic, so the
endpoints are orthogonal. Analytic continuation along the segment
and restoration of the original scale show that the radical lines
over the ball span a totally isotropic subspace $P_0$ of dimension
at most three.

Let $D_0$ be spanned by the $x(y)$ on this ball. The derivative
formula gives $T(D_0,B)\subset P_0$. If $D_0$ were a line, its
generator $z$ would satisfy $G(T_y z,T_y a)=0$ for all $a$.
Polarization in $y$ and flatness would make $z$ an inactive row.
Hence $\dim D_0\ge2$. For every nonzero real $z\in D_0$ the image
$P_z$ is nonzero and totally isotropic. Lemma~\ref{int:real} gives
$zB\cap W=0$. As $c=2$, replacing $R_0$ by $P_0$ in
\eqref{int:odd} gives the same contradiction by dimension and the
odd degree of the determinant.
\end{proof}

\begin{lemma}\label{int:two}
For $q=7,8$ there is no complex slice of rank two. Moreover, $q\ne7$.
\end{lemma}
\begin{proof}
Suppose a row $x$ has rank two. Then $H=\ker T(x,-)$ has dimension
three and $t\ge3-c\ge2$. By Lemma~\ref{int:real} we can take $x$
real, and $P_x^\perp$ is negative definite. Put
$W_H=W\cap(A\otimes H)$. Since $T(A,H)\subset P_x^\perp$,
$\dim W_H\ge15-(q-2)-c=9$.
Fix a nonzero $v\in P_x$ and extend it along the boundary within the
moving image. For $w=\sum_i a_i b_i\in W_H$, extend only the $b_i$
within the moving $H$. Differentiating $\sum_i G(T(a_i,b_i),v)=0$
and using $Tw=0$ gives
\[
 \Phi(w\otimes v)(s)=-\sum_i G(T(a_i,(\partial_s H)b_i),v).
\]
Here $\partial_s H$ takes values in the quotient. Changing a
representative adds an element of $H$, whose image pairs to zero
with $v$. The expression thus factors through
$\partial_s H\in\Hom(H,B/H)$. On $W_H\otimes\R v$ the rank of
$\Phi$ is at most six. Its kernel is nonzero, forcing $G(v,v)<0$.
Hence $P_x$ is also negative definite, a contradiction.

Suppose $q=7$. By the projective dimension theorem
$\mathbb P K_{\C}$ meets $\mathbb P A_{\C}\times\mathbb P B_{\C}$
in $\mathbb P^{24}$. Take a zero $(x,y)$. Since $P_x\perp S_y$,
we may interchange the factors to arrange $\dim P_x=3$.
Now $H=\ker T(x,-)$ has dimension two and $F_0=\spanv T(A,H)$ has
dimension at most four. For $d\in H$ the column slice induces a map
$A/\C x\to F_0$. If $\dim F_0=4$, take a projective zero of the
binary determinant. Otherwise take any nonzero $d\in H$.
In either case we get a column of rank three with a kernel vector
$u$ independent of $x$. Complete $d$ to a basis $d,b$ of $H$.
If $e=T(u,b)\ne0$, then
\[
 G(e,T(z,w))=G(T(u,w),T(z,b))
\]
depends on $z$ only through $F_0/S_d$, since $T(u,w)\perp S_d$.
This gives a nonzero rank-one pairing. Thus $T(\spanv(x,u),H)=0$.
Every nonzero $d\in H$ induces a column of rank three on the
three-dimensional quotient. Hence $\dim F_0=4$, since a square
pencil of order three over $\C$ has a singular member.
But the rows in $\spanv(x,u)$ give another pencil of order three,
from $B/H$ to $F_0^\perp$, with every nonzero combination invertible.
This is again impossible.
\end{proof}

\subsection{The dimension of the family of rank-eight normals}

We now have $q=8$ and $K=W$. Let $D=\sum_i h_i\otimes h_i$ be the
Gram matrix of the chosen representation of $p$. If a tangent vector
annihilates the differential of $[Q]$, then $\dot Q$ is a multiple
of $Q$. Differentiating $QD=0$ gives $Q\dot D=0$. Thus
$\dot D\in\Sym^2 W$ and the tangent vector itself is $\mu(\dot D)$.
The differential of the projective normal map therefore has rank at
least $224-153=71$.

For fixed $G$, the differentials of the $100$ flatness equations in
the $200$ entries of $T$ are independent. A dependence given by
$R\in I$ would imply $RT^\top G=0$, hence $\im R\subset W$ and
$R=0$ by $\I(W)=0$. The flat maps thus form a smooth space of
dimension $100$ near $T$, with tangent annihilator as in the
proposition. For a given $Q$, the surjections $T$ form a single
free orbit of the isometry group of the target, of dimension $28$.
The local smooth factorization using an invertible principal block
shows that the corresponding space of $Q$ has dimension $72$, or
$71$ after projectivization. The two bounds agree, so the projective
normal map on the boundary is a submersion. Restoring positive
scalings and target isometries gives a smooth real open subset of
the flatness locus. Intersecting this locus with a sufficiently
small ball, we may take the open subset to be semialgebraic.
The complex equations also have independent differentials there.
We may thus discard algebraic exceptional sets of complex dimension
less than $100$. Indeed, the local holomorphic coordinates may be
chosen over $\R$, and a real open set in these coordinates is a set
of uniqueness for holomorphic functions.

The dual of the cokernel of $R\mapsto TRT^\top$ consists of the
symmetric forms $G'$ for which $T^\top G'T\in\im\mu^*$. By
\eqref{int:tangent} this space has dimension one, so the rank is
$36-1=35$. If $R\in I$ and $TRT^\top=0$, then $RT^\top$ has image
in $W$, and for every $u\in T_pM$,
\[
 \Phi(RT^\top)(u)=\tr\big((\partial_uT)RT^\top G\big)
 =\tfrac12\partial_u\tr(T^\top GTR)=0.
\]
Thus $\mathcal K\subset\ker\Phi$. Moreover, $\Phi^\top(u)=0$ if
and only if $\partial_uQ$ vanishes on $W\times V$. Since
$\partial_uQ\in\im\mu^*$, this is equivalent by \eqref{int:tangent}
to $\partial_u Q\in\R Q$, or to vanishing of the differential of the
projective normal map on $u$. Hence $\rank\Phi=71$. Both spaces in
the inclusion have dimension $100-35=17\cdot8-71=65$, so they
coincide. Lemma~\ref{int:negative} proves the second assertion of
the proposition. These properties are preserved by scaling and
target isometries.

\subsection{The pencil associated with a row of rank three}

Suppose that a complex row $x$ has rank three. Then $t=2$, and by
Lemma~\ref{int:real} we may take $x$ real. Moreover, $P=P_x$ is
nondegenerate and $F=P^\perp$ is negative definite. Put
$H=\ker T(x,-)$ and choose $A=\R x\oplus D$. For nonzero
$y\in H_{\C}$ we have $S_y\subset F_{\C}$, and the column has rank
at most four since its kernel contains $x$. If its rank were three,
$[y]$ would also be real and $S_y^\perp$ would be negative definite.
As it contains $P$, this would contradict the indefiniteness of $G$.
Thus
\begin{equation}\label{int:pencil}
 S_h:D\longrightarrow F,\qquad u\longmapsto T(u,h)
 \quad\text{has rank four for every }0\ne h\in H_{\C}
\end{equation}
after complexification. In this and the following dimension counts
we work over $\C$ and suppress complexification in the notation.
In \eqref{int:pencil} we use $S_h$ also for the slice map with the
specified column image.

\begin{lemma}\label{int:shift}
Given a basis of $H$, the two slices $S_1,S_2$ take the form
\[
 S_1 u=(u,0),\qquad S_2 u=(0,u)
\]
in suitable bases of $D,F$. For a fixed nondegenerate form $G_F$
on $F$, the family of such pencils satisfying flatness has dimension
at most $34$. The spaces
\[
 \mathcal Z=\{Z:D\to F:S_i^\top G_F Z\text{ is symmetric},\ i=1,2\},
 \qquad V_6=\mathcal Z/\spanv(S_1,S_2)
\]
have dimensions eight and six, respectively.
\end{lemma}
\begin{proof}
The signed maximal minors of $S_1+tS_2$ give a left kernel vector
$f(t)$ whose entries have no common factor. Its degree is four since
$S_2$ has full rank. The five coefficient vectors are independent.
Otherwise, restricting the left kernel equation to their span of
dimension $r<5$ would still give a one-dimensional kernel over
$\C(t)$. The signed maximal minors of $r-1$ independent equations
would give a nonzero polynomial solution of degree at most $r-1$.
Such a solution is a rational multiple of $f$. The reduced denominator
divides every entry of $f$, so the multiple is polynomial, contrary
to $\deg f=4$. In the basis dual to these coefficients,
$f(t)S_1=-tf(t)S_2$ says that $S_2$ has zero last row and four
independent initial rows, while $S_1$ is obtained by shifting the
rows down one place and changing sign. A change of basis in $D$,
with the appropriate ordering and signs of the basis vectors in $F$,
gives the stated form.

Flatness requires $S_1^\top G_F S_2$ to be symmetric. For fixed
$S_1$ of full rank this imposes six independent linear conditions
on $S_2$, leaving at most $40-6=34$ parameters. A dependence among
the twelve equations on $Z$ would yield skew-symmetric matrices
$R_1,R_2$ with $S_1R_1+S_2R_2=0$. In the displayed bases the first
row, and hence the first column, of $R_1$ vanishes. The same then
holds for the first column and row of $R_2$. Repeating this argument
gives $R_1=R_2=0$. Thus $\dim\mathcal Z=20-12=8$. Both slices belong
to $\mathcal Z$, giving the assertion about $V_6$.
\end{proof}

Use $T(x,-)$ to choose an orthonormal basis of $B/H\simeq P$ and
fix lifts to $B$. For $u\in D$, the $P$-components of the three
remaining columns form a $3\times3$ matrix, symmetric by flatness
with the row $x$. Write $M:D\to\mathcal V=\Sym^2_0\C^3$ for its
traceless part. The trace accounts for four further parameters.
The matrices in $M(D)$ have no common eigenvector, since pairing
such a vector with $T$ would give a nonzero rank-one form.
The $F$-components $Z_1,Z_2,Z_3$ of the columns lie in $\mathcal Z$.
On $V_6$ put
\[
 b_{uv}(Z,Z')=G_F(Zu,Z'v)-G_F(Zv,Z'u).
\]
By the definition of $\mathcal Z$, these alternating forms descend
to the quotient. The remaining flatness equations are
\begin{equation}\label{int:comm}
 [M(u),M(v)]_{ij}=-b_{uv}(Z_i,Z_j).
\end{equation}

\subsection{The dimension of a family with prescribed commutators}

\begin{lemma}\label{int:commdim}
Fix the right-hand side of \eqref{int:comm} and suppose that $M(D)$
has no common eigenvector. Then $s=\rank M$ is $4,3$ or $2$.
The corresponding families of $M$ have dimension at most $3,6$ and
$7$, respectively.
\end{lemma}
\begin{proof}
For a nonzero skew-symmetric matrix $J$ of order three, put
$\omega_J(U,V)=\tr(J[U,V])$. The radical of this alternating form
on the five-dimensional space $\mathcal V$ consists of the traceless
symmetric matrices commuting with $J$, and is spanned by $(J^2)_0$.
Indeed, writing $J$ as the cross-product matrix of $j$ gives
$J^2=jj^\top-(j^\top j)I$. The minimal polynomial has degree three,
so every matrix commuting with $J$ is a polynomial in $J$. Thus
$\omega_J$ has rank four. Under the identification of
$\Lambda^4\mathcal V^*$ with $\mathcal V$ given by a volume form,
$\omega_J\wedge\omega_J$ is a fixed nonzero multiple of $(J^2)_0$.
These two quadratic vector polynomials are pointwise proportional,
and the coordinates of the latter have no common factor, as is seen
from the three off-diagonal entries $j_i j_k$.

Suppose $s=4$. The prescribed commutators determine the Pfaffians
of all $M^*\omega_J$. As a quadratic function of $J$, this Pfaffian
is the value at $(J^2)_0$ of a nonzero functional annihilating
$M(D)$. Since the matrices $(J^2)_0$ span $\mathcal V$, the
hyperplane $M(D)$ is uniquely determined. The restrictions of the
three forms corresponding to a basis of skew-symmetric matrices
are independent, since a rank-four alternating form on $\mathcal V$
has no four-dimensional totally isotropic subspace. A change of
basis preserving all three restricted forms preserves a nonzero
Pfaffian and therefore has determinant one. The differential of
the action of $\mathfrak{sl}_4$ on the six-dimensional second
exterior power gives all skew-adjoint endomorphisms for the wedge
pairing. Indeed, the action on the basis bivectors shows that the
kernel is zero, and both dimensions are fifteen. Endomorphisms of
this kind annihilating three independent vectors correspond to
alternating forms on a three-dimensional quotient. Hence the
stabilizer has dimension three.

Suppose $s=3$. No nonzero matrix in $M(D)$ commutes with the entire
image. Such a matrix would be nonscalar and would either have a
one-dimensional eigenspace or, after subtraction of its sole
eigenvalue times the identity, have a power with one-dimensional
image. Either line would be a common eigenline. It follows that
the common radical of the prescribed commutators is precisely
$\ker M$. The commutators span a space of dimension at least two,
since a single alternating form in dimension three has a nonzero
radical. If they span a three-dimensional space, the choice of
image takes $\dim\operatorname{Gr}(3,5)=6$ parameters. The changes
of basis on the quotient preserving three independent alternating
forms form a finite group. If the span has dimension two, the image
is totally isotropic for a fixed $\omega_J$ with $J\ne0$. It
contains the radical and induces a Lagrangian plane in the
four-dimensional symplectic quotient, a choice of dimension three.
The group of changes of basis preserving two independent alternating
forms in dimension three also has dimension three, since the
exterior power representation $A\mapsto\det(A)A^{-\top}$ is
surjective with finite kernel. The total dimension is again at
most six.

Suppose $s=2$. Two independent matrices in the image cannot commute,
since they would have a common eigenvector. The nonzero commutator
determines the common kernel. On the two-dimensional quotient we
must choose matrices $U,V$ with prescribed $[U,V]$. The differential
of this equation is surjective. Otherwise, some nonzero $J$ would
commute with both $U$ and $V$, forcing them to be proportional.
The dimension is thus at most $10-3=7$. For $s\le1$ there is
always a common eigenvector.
\end{proof}

\subsection{Alternating forms on the six-dimensional quotient}

In the bases of Lemma~\ref{int:shift}, identify $D$ and $F$ with
the spaces of binary cubics and quartics, respectively. The two
maps $S_1,S_2$ are multiplication by the two variables. For
independent $u,v$ put $L=\spanv(u,v)$ and $F_L=S_1 L+S_2 L$.

\begin{lemma}\label{int:pf}
The form $b_{uv}$ is nondegenerate if and only if $u,v$ have no
common projective root. For every independent pair $u,v$ we have
$b_{uv}\ne0$.
\end{lemma}
\begin{proof}
Under evaluation $Z\mapsto(Zu,Zv)$ on $\mathcal Z$, the symplectic
form on $F^2$ given by the cross pairing with $G_F$ pulls back to
$b_{uv}$. An element of the evaluation kernel is a map
$D/L\to F_L^\perp$ subject to two alternating conditions, one for
each slice on the two-dimensional quotient. These conditions are
dependent exactly when $\im S_h\subset F_L$ for some $h\ne0$.
Indeed, before imposing the conditions, the images of two basis
vectors of the quotient may be chosen arbitrarily in $F_L^\perp$.
A linear combination vanishes identically precisely when the
corresponding slice takes both basis lifts into $F_L$.

We have $\dim F_L=3$ or $4$, since multiplying $u$ and $v$ by
all linear forms gives two distinct planes. In dimension three
there is a relation $l_1u+l_2v=0$ with linear coefficients. Thus
$u,v$ have a common factor, and the evaluation kernel has dimension
$2\cdot2-2=2$. In dimension four evaluation is injective precisely
when $F_L$ differs from every $\im S_h$, $h\ne0$. Such images are
the spaces of quartics divisible by a prescribed linear form, so
injectivity is equivalent to coprimality of $u,v$.

When evaluation is injective, its eight-dimensional image is the
symplectic orthogonal complement of the plane spanned by the
evaluations of $S_1,S_2$. The quotient by this plane is
nondegenerate. Otherwise the evaluation kernel survives in the
quotient, since every nonzero $S_h$ is injective, and the form is
degenerate. Finally the evaluation image has dimension at least six
and cannot be totally isotropic in a ten-dimensional symplectic
space. Hence $b_{uv}\ne0$.
\end{proof}

\begin{lemma}\label{int:lag}
The following incidence bound holds.
\[
 \dim\{([u],L')\in\mathbb P D\times\operatorname{Gr}(3,V_6):
 b_{uv}|_{L'}=0\ \text{for all }v\in D\}\le6 .
\]
\end{lemma}
\begin{proof}
Fix $u\ne0$ and take $v$ coprime to $u$, giving a symplectic form
$\omega$. By Lemma~\ref{int:pf} the map $v\bmod u\mapsto b_{uv}$
is injective, so we can choose a second form $\eta$ independent of
$\omega$. Write $\eta(z,w)=\omega(A'z,w)$. The two conditions
alone force $L'$ to be an $A'$-invariant Lagrangian subspace, since
$\eta|_{L'}=0$ gives $A'L'\subset (L')^{\perp_\omega}=L'$.
If $A'$ has at least two distinct eigenvalues, its generalized eigenspaces are
pairwise orthogonal and nondegenerate by self-adjointness for
$\omega$. Each invariant Lagrangian subspace splits into Lagrangian
subspaces in these blocks, a choice of dimension at most $1+3=4$.
Here the Lagrangian Grassmannian of a symplectic space of dimension
$2d$ has local charts given by graphs of symmetric matrices and
hence dimension $d(d+1)/2$.

If $A'$ has only one eigenvalue, subtract its scalar part and let
$N$ be the last nonzero power of the resulting nilpotent operator.
Then $N^2=0$, its image is totally isotropic and its rank is even
because $\omega(N-,-)$ is alternating. Thus its rank is two.
Every invariant Lagrangian $L'$ meets $\im N$ nontrivially.
Otherwise $NL'=0$, and $\ker N=(\im N)^\perp$ would again imply
$\im N\subset L'$. Choosing a line of intersection takes one
parameter and a Lagrangian containing that line takes three.
The dimension is again at most four.

If $u$ has three simple roots, the Pfaffian of $b_{uv}$ is a
nonzero cubic in $v\bmod u$. By Lemma~\ref{int:pf} its projective
zero set is the union of three distinct lines, each given by
vanishing of $v$ at a root of $u$. Choose a projective line meeting
these lines in three distinct points and take a basis $\omega,\eta$
of the corresponding pencil with $\omega$ nondegenerate. Since
$\det(\eta-t\omega)=\det(\omega)\det(A'-tI)$ and the left side
is the square of the Pfaffian, $A'$ has three distinct eigenvalues
with blocks of dimension two. We now have at most $1+1+1=3$
parameters. The locus of $[u]$ with a multiple root has dimension
at most two, giving the total bound $\max(3+3,2+4)=6$.
\end{proof}

\begin{proof}[Completion of the proof of Proposition~\ref{int:normal}]
For a fixed pencil the three $Z_i$ initially contribute $24$
parameters. If $s=4$, they contribute at most $27$ together with
$M$. If their classes in $V_6$ are dependent, the rank bound of two
on a $6\times3$ matrix lowers the dimension by four. Even the
largest bound of seven in Lemma~\ref{int:commdim} then suffices.
Suppose that $s<4$ and the classes are independent, with span $L'$.
For each $[u]\in\mathbb P(\ker M)$, equation \eqref{int:comm}
places $([u],L')$ in the incidence set of Lemma~\ref{int:lag}.
The family of such $L'$ has dimension at most six for $s=3$, and
at most five for $s=2$ since in the latter case each projection
fiber contains a projective line. Compared with
$\dim\operatorname{Gr}(3,6)=9$, this saves three or four parameters,
respectively. Adding the six or seven parameters for $M$ gives at
most $27$ in either case.

Marking $[x]$ takes four parameters, choosing $H$ takes six, and
an injection $B/H\to E$ takes $24$ and determines $P,F$.
Including the pencil, the $Z_i$, the map $M$ and the trace gives
\[
 4+6+24+34+27+4=99<100 .
\]
All the bases used in this count can be chosen locally and add no
parameters. The conditions are algebraic equations and rank
conditions, so the Zariski closure of the projection still has
dimension at most $99$. A general member of our open subset
therefore has no row of rank three. The column argument is the
same. Lemma~\ref{int:full} gives rank five for a general slice.

Suppose two independent columns $c,d$ have joint image of dimension
at most five. If their pencil contains a column of rank five, take
it as $T_c$ and write $T_d=T_c M_0$. Each eigenspace of $M_0$ has
dimension at most one, since otherwise a column would have rank at
most three. Flatness makes $N_b=T_c^\top G T_b$ symmetric and gives
$N_bM_0=M_0^\top N_b$. For an eigenvector $v$ all $N_bv$ belong to
the corresponding left eigenline. Thus pairing $T$ with $T_cv\ne0$
gives a rank-one form, a contradiction. If the pencil has constant
rank four, take $0\ne u\in\ker T_c$. We have $T(u,d)\ne0$, since
otherwise the row would have rank at most three. But
$G(T(u,d),T(z,b))=G(T(u,b),T(z,d))$ depends on $z$ only through
the joint image modulo $S_c$, of dimension at most one. This gives
the same contradiction. The argument for rows is identical.

At a zero, $P_x\perp S_y$, so both spaces have dimension four and
each is the orthogonal complement of the other. Smoothly extending
the marked zero and differentiating gives
$xy\otimes(P_x\cap S_y)\subset\ker\Phi_{\C}$. At a real zero the
intersection is totally isotropic and hence trivial by strict
negative definiteness. If the complex intersection $R_0$ had
dimension four, the induced Hermitian form would be negative
definite on it. Since $G(v,v)=0$ for $v\in R_0$, we have
$G(\Re v,\Re v)=G(v,\bar v)/2$. Taking real parts would therefore
give an injective real-linear map from $R_0$ to the real
eight-dimensional space $E$. Equality of dimensions would make it
surjective and force $G$ to be negative definite, a contradiction.
\end{proof}

\section{Curves of zeros of flat maps with eight-dimensional target}\label{cv:zeros}

Suppose that the smooth real open subset of
Proposition~\ref{int:normal} exists. With $G$ fixed, the family
of maps $T:A\otimes B\to E$ has real dimension $100$. In this
section and the next we first take a general real $T$ in this
family and then complexify the spaces and maps. Conjugation always
refers to this real structure. Unless otherwise stated, varieties
are reduced, and dimensions and general points are taken over
$\C$. Locally in this section $U,V$ denote row and column
subspaces, and $T(U,V)$ means $T(U\otimes V)$. We also write a
generator in place of a one-dimensional space. Put
\[
 \begin{gathered}
 P_x=T(x,B),\qquad S_y=T(A,y),\qquad
 Z_0=\{([x],[y])\in\mathbb P A\times\mathbb P B:T(x,y)=0\},\\
 B_\ell(a,b)=\ell(T(a,b)),\qquad U_\ell=\ker B_\ell^\top,\quad V_\ell=\ker B_\ell
 \quad(\ell\in E^*).
 \end{gathered}
\]
We view $B_\ell$ as a matrix $B\to A^*$. Recall the flatness identity
\begin{equation}\label{cv:flat}
 G(T(a,b),T(c,d))=G(T(a,d),T(c,b)).
\end{equation}
Write $e=G^{-1}\ell$. Over $\C$ we distinguish $G(e,e)$ from
$G(e,\bar e)$.

\begin{lemma}\label{cv:sign}
After shrinking the smooth real open subset, we have, for every
nonzero complex covector $\ell$,
\[
 W\cap (U_\ell\otimes V_\ell)\ne0,\quad W=\ker T
 \quad\Longrightarrow\quad G(e,\bar e)<0 .
\]
The hypothesis is automatic if $\rank B_\ell=2$, or if
$\rank B_\ell=3$ and $\dim T(U_\ell,V_\ell)\le 3$.
\end{lemma}
\begin{proof}
Stratify the pairs $(T,[\ell])$ by the matrix rank and the dimension
of the indicated intersection, separating real and imaginary parts.
Take a finite smooth semialgebraic refinement \cite{BCR} on which the
projection to $T$ has constant rank on each stratum. The closures of
the images of strata of deficient rank have smaller dimension.
After deleting them, we may extend each remaining $[\ell]$ smoothly
and locally as $T$ varies. Choose smooth local bases of the left
and right kernels along this extension. Differentiating their pairing
under $B_\ell$, we see that both terms from differentiating the
basis vectors vanish. Thus $\dot B_\ell$ annihilates
$U_\ell\otimes V_\ell$. For nonzero $w$ in the intersection we get
$\ell(\dot T w)=0$ for every tangent vector $\dot T$ to the
flatness locus.

By the formula for the tangent annihilator in
Proposition~\ref{int:normal}, $w\otimes e=RT^\top$ for some
$R\in I_{\C}$, and hence $TRT^\top=0$. Passing to the Hermitian
extension of the negative definite form in that proposition gives
$X(w,\bar w)G(e,\bar e)<0$, where $X$ is positive definite on $W$.
Finally, the tensor product of the two kernels has dimension
$9>8$ in rank two and $4>3$ in rank three.
\end{proof}

\begin{proposition}\label{cv:curve}
For general $T$, we have $\dim Z_0\le 1$. Both projections of each
irreducible curve component are isomorphisms onto their images,
and the two images have the same degree. No such component is
contained in a product of two projective planes.
\end{proposition}

\subsection{Dimension, degree and plane cubics}

We use basic facts about projective varieties, exact sequences and
intersection numbers as in \cite{Hart,Fulton}. Both slices have
rank four on $Z_0$. Their kernel lines are given locally by
invertible minors of order four, so each projection has a regular
inverse on its image. At a real zero $z=([x],[y])$ the spaces
$P_x,S_y$ are complementary by Proposition~\ref{int:normal}. Hence
in affine projective charts the differential of the defining equations,
$(\dot x,\dot y)\mapsto T(\dot x,y)+T(x,\dot y)$, is an isomorphism
between eight-dimensional spaces. A real zero is therefore isolated
even in the complex zero set. All the curves of zeros considered
below have no real points. We need no conjugation invariance of an
individual irreducible component.

Let $L_1,L_2$ denote the two hyperplane line bundles and
$\mathcal P,\mathcal S$ the image bundles. At a zero,
\eqref{cv:flat} gives $P_x=S_y^{\perp_G}$. We obtain exact sequences
\[
\begin{gathered}
 0\to (L_1 L_2)^{-1}\to (L_1^{-1})^{\oplus5}\to \mathcal P\to0,\qquad
 0\to (L_1 L_2)^{-1}\to (L_2^{-1})^{\oplus5}\to \mathcal S\to0,\\
 0\to\mathcal P\to\mathcal O^{\oplus8}\to\mathcal S^*\to0 .
\end{gathered}
\]
Taking determinants gives $L_1^5\simeq L_2^5$, so the two projected
curves have equal degree. If a component has dimension at least two,
take an irreducible surface in a linear section and restrict these
sequences to it. Put $p(u,v)=\chi(L_1^uL_2^v)$, where $\chi$ is
the sheaf Euler characteristic. This is a polynomial of total
degree at most two. Indeed, both line bundles are very ample since
each projection is an isomorphism onto its image. The first backward
difference in either variable gives the same Euler characteristic
on a general hyperplane section for that variable. Three successive
general sections have empty intersection, so all mixed differences
of total order three vanish. Also $p(u+5,v-5)=p(u,v)$, whence
$p(u,v)=q(u+v)$. The quadratic coefficient of $q$ is strictly
positive, since its second difference is the length of the
intersection of two general hyperplane sections for $L_1$.
On the other hand, tensoring the first and third sequences and
the dual of the second with $L_1^n$ and taking Euler characteristics
gives
\[
 5q(n-1)-q(n-2)+5q(n+1)-q(n+2)=8q(n).
\]
The left side minus the right side equals twice the quadratic
coefficient, a contradiction.

Suppose an irreducible curve lies in a product of two planes. On
this product take three general linear combinations of the
coordinates of $T$. The base locus has dimension at most one,
so at each step we may avoid containing any component of greater
dimension. The resulting complete intersection is purely
one-dimensional and contains the given curve as a component.
With $h_1,h_2$ the two hyperplane classes, its degree on either
side is $\int h_1(h_1+h_2)^3=3$. It remains to exclude degrees
one, two and three.

First suppose both images are plane cubics spanning
$\mathbb P U,\mathbb P V$. If $L_1\simeq L_2$ on the curve, the
isomorphism of the two cubics would be induced by a projective
linear transformation. Indeed, $h^0(L_i)=3$ on each side since
the ideal sheaf of a plane cubic is $\mathcal O_{\mathbb P^2}(-3)$.
On the graph of the linear transformation, $T$ would give quadrics
vanishing on the cubic. All would vanish identically, contrary to
the dimension bound. Thus $L_1 L_2^{-1}$ is a nontrivial line
bundle of order five. Two linear sections of $L_1$ without a common
zero give
\[
 0\to L_2 L_1^{-1}\to L_2^{\oplus2}\to L_1L_2\to0.
\]
A nontrivial degree-zero line bundle has no nonzero section. Hence
multiplication of global sections has rank at least six. The
tensors $x\otimes y$ on the graph span a space of dimension at
least six, so $P=T(U,V)$ has dimension at most three. If the
dimension were smaller, every $[x]\in\mathbb P U$ would occur in
a zero, again contrary to the dimension bound.

Along the cubic, $T(U,y)$ is a rank-two image bundle in $P$ with
source $(L_2^{-1})^{\oplus3}$ and kernel $(L_1 L_2)^{-1}$.
Its annihilator in $P^*$ is therefore $L_1L_2^{-2}$. For fixed
$h\in B$, equation \eqref{cv:flat} shows that
$G(T(x,h),-)|_P$ defines a morphism $L_1^{-1}\to L_1 L_2^{-2}$.
It vanishes since $L_1^2L_2^{-2}$ is nontrivial of degree zero.
Interchanging the two factors and using the fact that the cubics
span their planes, we obtain $P\perp T(U,B)+T(A,V)$. Consequently
$e\mapsto B_{G(e,-)}$ injects $P$ into a space of $2\times2$
matrices. Its three-dimensional image contains a nonzero singular
matrix, contradicting the rank bound for nonzero $B_\ell$.

We exclude the two remaining cases by dimension counts. Since an
irreducible complex plane conic is smooth, we need only consider
graphs of isomorphisms between lines and between smooth conics.
We fix the graph first and bound the dimension of the family of
maps $T$ vanishing on it. Bases and parametrizations adapted to
a fixed graph add no parameters to these fiberwise bounds.
A pair of parametrizations gives a graph, and simultaneous changes
of coordinates on the source $\mathbb P^1$ account for exactly
three parameters giving the same graph. The incidence conditions
are algebraic equations and rank conditions, so projection and
closure cannot increase dimension. For fixed $G$ the differentials
of the flatness equations are independent on our real open subset.
It is therefore Zariski dense in the corresponding complex component
of dimension $100$. A construction of complex dimension less than
$100$ cannot contain a general member of the real family.

\subsection{The dimension count for lines}

Suppose that both projections are lines. Write $A=U\oplus D$ and
$B=V\oplus H$, with $\dim U=\dim V=2$. Identify $U,V$ by the
graph correspondence. Then $T(u,v)=[u,v]e$, where the brackets
denote the determinant of order two and $e\ne0$. Flatness gives
$G(e,e)=0$ and puts both mixed blocks $T(U,H),T(D,V)$ in
$e^\perp$. Denote their projections to the nondegenerate
six-dimensional quotient $F=e^\perp/\C e$ by
$X:U\otimes H\to F$ and $Y:V\otimes D\to F$, respectively.
With $M(d,h)=G(e,T(d,h))$ we have
\[
 G_F(X(u,h),Y(v,d))=[u,v]M(d,h).
\]
The form $B_{G(e,-)}$ is supported on this remaining block, so
$\rank M\ge2$. The kernel of $X$ contains no nonzero decomposable
tensor, since otherwise some row slice would have rank at most
three. The same holds for $Y$. If $\rank M=2$, the inclusion
$\ker X\subset U\otimes\ker M$ would force $X$ to be invertible,
since every nonzero tensor on the right is decomposable. Likewise
$Y$ would be invertible, whereas the pairing has rank only four.
Thus $M,X,Y$ are all invertible.

In the chosen bases of $U,V$, flatness requires
\[
 H_X=X^\top G_F X=\begin{pmatrix}A_1&B_1\\ B_1&C_1\end{pmatrix},\qquad
 K=X^\top G_F Y=\begin{pmatrix}0&M^\top\\-M^\top&0\end{pmatrix},
\]
with $A_1,B_1,C_1$ symmetric of order three. The off-diagonal
block of $Y^\top G_FY=K^\top H_X^{-1}K$ is symmetric as well.
Hence $(H_X^{-1})_{12}$ is symmetric. This is a nontrivial
additional constraint. Indeed, take
\[
 A_1=I_3,\quad B_1=\diag(1,0,0),\quad C_1=B_1^2+
 S,\qquad S=\begin{pmatrix}1&1&0\\1&2&0\\0&0&1\end{pmatrix}.
\]
Then $(H_X^{-1})_{12}=-B_1S^{-1}$ fails to be symmetric. Clearing
denominators thus bounds the dimension of the family of $H_X$ by
$17$ in the ambient space of dimension $18$. For fixed $H_X$ the
choices of $X$ differ by an orthogonal transformation in dimension
six, giving $15$ parameters. Once $M$ is also fixed, $Y$ is unique.

Choose $f$ with $G(e,f)=1$ and $G(f,f)=0$. Realize $F$ as
$\langle e,f\rangle^\perp$ and write
\[
 T(d,h)=M(d,h)f+Z(d,h)+N(d,h)e,\qquad Z(d,h)\in F.
\]
The flatness equations involving one mixed block give $36$ affine
linear conditions on $Z$ with homogeneous parts
\[
\begin{aligned}
 G_F(X(u,h),Z(d,k))&=G_F(X(u,k),Z(d,h)),\\
 G_F(Y(v,d),Z(a,h))&=G_F(Y(v,a),Z(d,h)).
\end{aligned}
\]
Each group consists of $2\cdot3\cdot3=18$ equations. A dependence
is represented by tensors $R\in U\otimes D\otimes\Lambda^2 H$ and
$S'\in V\otimes H\otimes\Lambda^2 D$. Contracting one slot each
against $\delta\in D^*$ and $\eta\in H^*$ and comparing the
coefficients of $Z$, we obtain the equivalent condition
$XR(\delta,\eta)+YS'(\delta,\eta)=0$. Thus $R$ determines $S'$,
and alternation gives
\[
 R(\delta,\eta)\in K_\delta=X^{-1}Y(V\otimes\ker\delta).
\]
For general $\delta$, the four-dimensional space $K_\delta$
contains no $\ell\otimes H$ with $\ell$ a line in $U$. Indeed,
each fixed $\ell$ admits at most one such $[\delta]$, since two
distinct spaces $V\otimes\ker\delta$ intersect in dimension two,
and $\mathbb P U$ has dimension one.

Write two independent equations defining $K_\delta$ as
$\alpha=(\alpha_1,\alpha_2)$ and $\beta=(\beta_1,\beta_2)$, with
components in $H^*$. A volume form identifies the two alternating
components of $R(\delta,-)$ with $r,s\in H^*$. They must satisfy
\[
 \alpha_1\wedge r+\alpha_2\wedge s=0,\qquad
 \beta_1\wedge r+\beta_2\wedge s=0.
\]
If we can take $\alpha_1,\alpha_2$ independent, the first equation
gives three independent conditions and the second adds at least
one. Otherwise the second equation would hold on the three
solutions of the first given by
\[
 (r,s)=(\alpha_1,0),\quad(0,\alpha_2),\quad(\alpha_2,\alpha_1).
\]
The first two give $\beta_i\in\C\alpha_i$ and the third makes
$\beta$ proportional to $\alpha$. If every member of the pencil
of equations has rank at most one, the equations share a factor,
since a sum of decomposable tensors with independent factors on
both sides has rank two. The common factor cannot be in $U^*$,
as $K_\delta$ would then contain $\ell\otimes H$. Hence $r,s$
both lie on the same fixed line in $H^*$. In either case the
solution space has dimension at most two.

Taking three general $\delta$ as a basis bounds the dimension of
the space of dependences by six. Hence $Z$ contributes at most
$54-36+6=24$ parameters. In the flatness equations internal to
the remaining block, the linear part in $N$ is the differential
of all minors of order two at $M$. Reducing $M$ to the identity,
the corresponding differential of the adjugate is
$N\mapsto(\tr N)I_3-N$, which is invertible. Thus $N$ is unique.

The two lines and their projective correspondence contribute
$6+6+3$ parameters, the nonzero isotropic vector $e$ contributes
seven, and the lifts of the mixed blocks along $e$ contribute
twelve. The total is at most
\[
 (6+6+3)+7+(17+15)+9+12+24=99 .
\]

\subsection{The dimension count for conics}

Suppose that both projections are plane conics. We now take
$\dim U=\dim V=3$ and $\dim D=\dim H=2$. Use a common parameter
$t$ in a two-dimensional space $C$ for the quadratic
parametrizations $x(t),y(t)$. The two planes, the conics in them
and the projective correspondence account for $6+6+5+5+3=25$
parameters. Vanishing on the diagonal gives a unique linear map
$L:C\otimes C\to E$ such that
\[
 T(x(t),y(s))=[t,s]L(t,s).
\]
If $L(t,-)$ had rank at most one for some nonzero $t$, the
corresponding row slice would have rank at most three. Hence
$\ker L$ contains no nonzero decomposable tensor. Since every
two-dimensional space of $2\times2$ matrices contains a nonzero
singular matrix, $\rank L\ge3$. By \eqref{cv:flat} the expression
$[t,s][u,v]G(L(t,s),L(u,v))$ is invariant under interchange of
$s,v$. The pairing is therefore divisible by $[t,v][u,s]$, and
comparison of degrees gives
\[
 G(L(t,s),L(u,v))=c[t,v][u,s].
\]
Write $P=\im L$. For $c\ne0$ the space $P$ is nondegenerate of
dimension four. For $c=0$ it is totally isotropic.

Set $V_h(t)=T(x(t),h)$, $W_d(s)=T(d,y(s))$ and $Z_{dh}=T(d,h)$.
The mixed flatness equations give
\begin{equation}\label{cv:conic}
\begin{aligned}
 G(V_h(t),L(u,v))&=[t,v]A_h(t,u),\\
 G(W_d(s),L(u,v))&=[u,s]B_d(s,v),\\
 G(V_h(t),W_d(s))&=[t,s]G(L(t,s),Z_{dh}).
\end{aligned}
\end{equation}
For instance, the left side of the first identity multiplied by
$[u,v]$ is symmetric in $t,u$, so the left side itself contains
the factor $[t,v]$. Dividing gives a symmetric bilinear form
$A_h$ on $C$. The second identity is similar. Choose bases of
$H,D$ and denote the corresponding values by $V_i,W_j,Z_{ji}$,
and so on. In particular,
\begin{equation}\label{cv:diag}
 G(V_i(t),W_j(t))=0\quad(1\le i,j\le2).
\end{equation}
We also require symmetry of $G(V_1(t),V_2(u))$ in $t,u$ and the
analogous symmetry for $W$, together with
\begin{equation}\label{cv:rest}
 G(V_1(t),Z_{j2})=G(V_2(t),Z_{j1}),\qquad
 G(W_1(t),Z_{2i})=G(W_2(t),Z_{1i}).
\end{equation}

\paragraph{Nondegenerate image}
The map $L$ contributes $32-10+1=23$ parameters, since the Gram
map has surjective differential at an injection. Adding $y(s)$
to $h$ changes $A_h$ by $c[t,s][u,s]$. These increments span all
symmetric binary forms. Thus $V\to\Sym^2 C^*$, $h\mapsto A_h$,
is an isomorphism, and likewise on the other side. Adding a
unique vector of the corresponding principal subspace to each
basis vector of the two complements makes $A_h,B_d$ vanish on
the new complements. To recover the original coordinates we count
$4\cdot3=12$ parameters for these four vectors.

Now $V_i,W_j$ take values in the nondegenerate four-dimensional
space $P^\perp$. As linear maps on $U$, the two maps $V_1,V_2$
have no common nonzero kernel vector, since the corresponding row
would have rank at most three. Symmetry of $V_1^\top G V_2$ gives
three independent conditions. A dependence among their differentials
would yield a nonzero skew-symmetric matrix $R$ of order three
with $V_1R=V_2R=0$. Thus the $V_i$ contribute at most $24-3=21$
parameters. For each $[t]$, the vectors $V_i(t)$ span a plane,
as do the $W_j(t)$, since the corresponding slice has rank four
and the principal block has image of dimension two. By
\eqref{cv:diag} these planes are orthogonal complements in
$P^\perp$. Thus the $V_i$ determine the image bundle of the $W_j$,
and its identifications with $\mathcal O(-2)^{\oplus2}$ differ
only by a constant invertible matrix. The $W_j$ therefore
contribute at most four parameters.

Equation \eqref{cv:conic} determines the $P$-components of the
$Z_{ji}$. Of the remaining $16$ parameters, the first identity
of \eqref{cv:rest} eliminates three for each $j$, since $V_1,V_2$
have no common kernel. The dimension bound is
$25+23+12+21+4+16-6=95$.

\paragraph{Conditions common to the totally isotropic cases}
Given $L,A_h,B_d$, the first two equations of \eqref{cv:conic}
determine $V_i,W_j$ modulo $P^\perp$. Given $V_i,W_j$, the last
equation determines $Z_{ji}$ modulo $P^\perp$. Once the classes
modulo $P$ are fixed, total isotropy of $P$ makes \eqref{cv:diag}
and both pairing symmetries affine linear conditions on the lifts
along $P$. If the three quadratic coefficients of $V_1$ are
independent modulo $P^\perp$, varying $W_j$ along $P$ changes the
corresponding left side of \eqref{cv:diag} by an arbitrary quartic,
since products of quadratics span all quartics. In the final choice
of $Z$, the first identity of \eqref{cv:rest} alone then eliminates
six more parameters. If the three coefficients span a plane,
this last step still eliminates four. The same arguments apply
with the factors interchanged.

\paragraph{Totally isotropic image of dimension four}
Here $P=P^\perp$. Let $a,b$ be the dimensions of the spans of
the families $A_h,B_d$, respectively. The rank-$j$ maps from a
two-dimensional to a three-dimensional space have dimension
$n(j)=j(5-j)$. If $j=1$ and the generator is a singular binary
form, this dimension drops by one. The choice of $L$ contributes
$32-10=22$ parameters, the lifts of $V_i,W_j$ along $P$ contribute
$48$, and those of $Z_{ji}$ contribute $16$. The preliminary
bound is therefore
\[
 25+22+n(a)+n(b)+48+16=111+n(a)+n(b).
\]
If $a=0,b\le1$, take $B_2=0$ and choose $0\ne e\in P$ orthogonal
to $Z_{21},Z_{22}$. Then $B_{G(e,-)}$ can be nonzero only in
the first row of $D$, a contradiction. The same holds with the
two factors interchanged.

By symmetry assume $a\le b$. We choose bases of $H,D$ adapted
to the two families of binary forms only after fixing the families.
First let $b=2$. For fixed $i$, vary $V_i(t)$ along
$P\simeq C\otimes C$. Contraction of the first factor with $[u,t]$
gives an arbitrary pair of cubics, which are then paired with
$B_1(t,-),B_2(t,-)$. This last operation is injective on polynomial
pairs. Indeed, singular symmetric binary forms constitute a smooth
projective conic, so the pencil contains an invertible member. If
the evaluations of the two forms were dependent at every $t$,
normalizing by the invertible member would leave a second matrix
preserving every line, contrary to independence. Thus we have
eight independent conditions for each $i$, eliminating $16$
parameters by \eqref{cv:diag}. Take a basis with $B_1$ invertible.
Then $W_1(t)$ modulo $P$ corresponds to
$[-,t]\otimes B_1(t,-)$, obtained from $t\otimes t$ by invertible
linear maps on the two factors. Its three quadratic coefficients
are independent, so the second identity of \eqref{cv:rest}
eliminates six parameters from $Z$. For $a\le1$ the bound is
$111+4+6-16-6=99$.

If $a=b=2$, consider four further independent variations
\[
 \delta V_i(t)=\alpha_i L(t,t),\qquad \delta W_j(t)=\beta_j L(t,t).
\]
They preserve \eqref{cv:diag}, since the right sides of the first
two identities in \eqref{cv:conic} vanish on the diagonal.
The differences of $G(V_1(t),V_2(u))$ and $G(W_1(t),W_2(u))$
from their values with $t,u$ interchanged change by
\[
 2[t,u](\alpha_2 A_1(t,u)-\alpha_1 A_2(t,u)),\qquad
 2[t,u](\beta_1 B_2(t,u)-\beta_2 B_1(t,u)),
\]
respectively. We thus eliminate two further parameters on each
side, giving $123-16-4-6=97$.

It remains to consider $a=b=1$. Take $A_2=B_2=0$. If $A_1$ is
invertible, varying $W_j$ along $P$ gives five independent
conditions in the $(1,j)$ equation of \eqref{cv:diag}. If $A_1$
is singular, the variation gives a fixed linear factor times an
arbitrary cubic, yielding four conditions. The same applies to
$B_1$. Varying $W_2,V_2$ and either $V_1$ or $W_1$ separately
treats the equations $(1,2),(2,1),(1,1)$ independently. If at
least one form is invertible, we obtain at least $14$ conditions
and the bound $119-14-6=99$.

If both forms are singular, the bound so far is $117-12-4=101$.
The coefficients of $V_1,W_1$ modulo $P$ span distinct planes
$\alpha\otimes C^*$ and $C^*\otimes\beta$ in $P^*$. Choose
$v\in P$ annihilating the latter but not the former, and set
$\delta V_2(u)=g(u)v$ for an arbitrary quadratic $g$. This
variation preserves \eqref{cv:diag}. To preserve symmetry of
$G(V_1(t),V_2(u))$, however, $g$ must be proportional to the
nonzero quadratic $G(V_1(t),v)$. This removes two more parameters
and gives $99$.

\paragraph{Totally isotropic image of dimension three}
The kernel of $L$ is spanned by an invertible $2\times2$ matrix
$J$. The kernel line and a totally isotropic injection of the
quotient contribute $3+24-6=21$ parameters. Write
$[t,v]=t^\top\epsilon v$. The right side of the first identity in
\eqref{cv:conic} vanishes on $J$, so
$t^\top A_h J\epsilon^\top t=0$. Hence $A_h J\epsilon^\top$ is
skew-symmetric. The admissible $A_h$ span at most a line and
every nonzero one is invertible. The same holds for $B_d$. If
one family vanishes, the other spans at most a line, and we can
again choose $0\ne e\in P$ orthogonal to two remaining entries
since $\dim P=3$. This gives the same rank-one contradiction.
We may therefore take $A_2=B_2=0$ and $A_1,B_1$ invertible. Each
of $V_1,W_1$ has three independent coefficients modulo $P^\perp$.
Since $\dim P^\perp=5$, the preliminary bound is
$25+21+4+60+20=130$.

Consider first the $(2,2)$ equation of \eqref{cv:diag}. In the
nondegenerate two-dimensional quotient $P^\perp/P$, it requires
two pairs of quadratics to satisfy $pr+qs=0$. If $(p,q)=0$, the
dimension is at most six. Otherwise write $(p,q)=h(p_0,q_0)$
where $h$ is a greatest common divisor of degree $d$. Then
$(r,s)=k(-q_0,p_0)$ with $k$ also of degree $d$. Allowing for
common scaling gives dimension at most
$2(3-d)+2(d+1)-1=7$, eliminating five of the twelve parameters.
Now fix the classes of $V_i,W_j$ modulo $P$ and vary $V_1,W_2,V_2$
separately along $P$. Since both $V_2,W_2$ pair trivially with
$P$, each variation affects only the corresponding equation among
$(1,1),(1,2),(2,1)$ of \eqref{cv:diag}. Each gives an arbitrary
quartic, so together with $(2,2)$ we eliminate twenty parameters.

Put $m(t)=(t_1^2,t_1t_2,t_2^2)^\top$. Independence of the
coefficients of $W_1$ modulo $P^\perp$ allows us, for any
skew-symmetric matrix $R$ of order three, to vary $V_2$ along
$P$ so that $G(W_1(t),\delta V_2(u))=m(t)^\top Rm(u)$. This
preserves \eqref{cv:diag}. Replacing $W_1$ by $V_1$ changes
the matrix on the right to $C_0R$ for a fixed invertible $C_0$.
For some $R$, the matrix $C_0R$ must fail to be symmetric.
Otherwise, for each $z\ne0$ take a skew-symmetric matrix with
kernel $\C z$. Symmetry of $C_0R$ and equality of kernels would
force $C_0$ to preserve every hyperplane $z^\perp$. Then $C_0$
would be scalar, a contradiction. Symmetry of the pairing on the
$V$ side therefore eliminates at least one additional parameter.
Exchanging the two factors eliminates one more independently.

Finally, on the lifts of $Z$ along $P$, the two identities in
\eqref{cv:rest} constrain $Z_{12},Z_{22}$ and $Z_{21},Z_{22}$,
respectively. Since $V_2,W_2$ pair trivially with $P$, whereas
$V_1,W_1$ each give three independent coefficients, the three
distinct blocks lose nine parameters in all. The bound is
$130-20-2-9=99$. This completes the proof of
Proposition~\ref{cv:curve}.

\section{Rank-two relations and cyclic self-adjoint operators}\label{cv:pencil}

We work with a general $T$ as in Propositions~\ref{int:normal} and~\ref{cv:curve}.
A general pair $([a],[b])$ determines a rank-two relation in $\ker T$ and,
through a matrix pencil, a self-adjoint operator on $E$.
Its eigenvalues are determined by the pairs $([x],[y])$ on the relation for which $P_x+S_y\ne E$.
We first study this locus, allowing $Z_0$ to contain curves.

\subsection{Low-rank matrix spaces and annihilators}

\begin{lemma}\label{cv:small}
Let $\mathcal D\subset\Hom(D,F)$ be a linear space of maps of rank at most two.
Suppose that their images span $F$ and that $\dim F\ge4$.
Then either all the maps vanish on a common subspace of codimension at most two,
or they all map a fixed hyperplane into a fixed line.
\end{lemma}
\begin{proof}
A linear space of maps of rank at most one has either a common image line or a
common kernel hyperplane,
as one sees by taking the sum of two simple tensors.
We may therefore assume that $\mathcal D$ contains a map $M_0$ of rank two.
Choose bases in which $M_0$ has $I_2$ in the upper left corner and zeros elsewhere.
For $M\in\mathcal D$, comparison of coefficients in the vanishing Schur
complement of the leading block of $M_0+tM$ gives
\[
 M=\begin{pmatrix}D_1&D_2\\D_3&0\end{pmatrix},\qquad
 D_3D_2=0,\qquad D_3D_1D_2=0.
\]
If some $D_3$ has full column rank, then $D_2=0$ for general $M$, hence for all $M$.
Otherwise the blocks $D_3$ form a space of maps of rank at most one whose
images together span a space of dimension at least two.
They have a common kernel line $L$. Thus $\im D_2\subset L$ for general $M$ and hence for all $M$.
If $D_2$ does not vanish identically, the last identity gives $D_1 L\subset
L$, again first for general $M$.
The direct sum of $L$ and the remaining coordinate space in $D$ is the required hyperplane.
\end{proof}

For any pair $z=([x],[y])$ put $N_z=\operatorname{ann}(P_x+S_y)$.
When $z\in Z_0$, the space $G^{-1}N_z=P_x\cap S_y$ is totally isotropic of dimension at most three.
We call $[\ell]$ a direction of rank $r$ if $\rank B_\ell=r$.

\begin{lemma}\label{cv:iso}
For $z\in Z_0$ the locus of rank-two directions in $\mathbb P N_z$ has dimension at most one.
\end{lemma}
\begin{proof}
Since $\rank B_\ell\ge2$ for $\ell\ne0$, it suffices to rule out the case in which $\dim N_z=3$
and the rank is two throughout the projective plane.
Let $e_1,e_2,e_3$ be a basis of $J=G^{-1}N_z$ and choose lifts $T(u_i,y)=T(x,v_i)=e_i$.
Complete $x,u_1,u_2,u_3$ and $y,v_1,v_2,v_3$ to bases by adjoining $u_4$ and $v_4$, respectively.
Put $p=T(x,v_4)$ and $q=T(u_4,y)$. These vectors are orthogonal, and each is nonisotropic
since $J$ is the radical of both $P_x$ and $S_y$.
For $e=\sum t_i e_i$, delete the zero row and column of $B_{G(e,-)}$ corresponding to $x$ and $y$.
The resulting $4\times4$ matrix is
\[
 \begin{pmatrix}H_t&S t\\ (D t)^\top&l(t)\end{pmatrix},
 \qquad (H_t)_{ij}=\sum_k t_k G(e_k,T(u_i,v_j)).
\]
By~\eqref{cv:flat} the tensor $H_{kij}=G(e_k,T(u_i,v_j))$ is fully symmetric,
and $S,D$ are symmetric as well.

Suppose first that a general $H_t$ has rank one.
The common factor of a space of rank-one matrices and the symmetry of $H$ give
$H_t=(c^\top t)cc^\top$ after rescaling $c$.
If neither $St$ nor $Dt$ lies identically in $\C c$, the full matrix has a
nonzero $3\times3$ minor for general $t$.
Thus at least one of $S,D$ has image in $\C c$.
By symmetry that block vanishes on $c^\top t=0$, where the full matrix then has rank at most one.

Suppose next that a general $H_t$ has rank two.
Choose $a$ with $\rank H_a=2$ and $a^\top H_a a\ne0$. The latter condition is
possible because $H$ is nonzero and fully symmetric.
In a basis with $H_a=\diag(1,1,0)$, the linear and quadratic coefficients of
$\det(H_a+sH_t)=0$ give
$(H_t)_{33}=0$ and $(H_t)_{13}^2+(H_t)_{23}^2=0$.
Put $k=(0,0,1)^\top$. Since $H_kt=H_tk$, the image of $H_k$ lies in a fixed
isotropic line in the first two coordinates.
If $H_k\ne0$, it is a multiple of the symmetric square of a generator of this line.
Then $H_ka=H_ak=0$ forces $a_1^2+a_2^2=0$, a contradiction.
Hence $H_k=0$ and $k$ is a common kernel vector.
For general $t$, the rank of the full matrix forces both $St$ and $Dt$ to lie in $\im H_t$.
By symmetry $Sk=Dk=0$. Taking $t=k$ now gives a contradiction.

It remains to consider $H=0$. Both $S$ and $D$ must be invertible, for a
nonzero vector in either kernel would give rank at most one.
Set $U_0=\spanv(x,u_1,u_2,u_3)$ and $V_0=\spanv(y,v_1,v_2,v_3)$.
Then $T(U_0,V_0)\subset J^\perp=J+\spanv(p,q)$, and~\eqref{cv:flat} gives
\[
 G(T(u_i,v_j),p)=S_{ij},\qquad
 G(T(u_i,v_j),q)=D_{ij}\qquad (i,j\le3).
\]
Apply flatness once more to these vectors. The components in $J$ contribute
nothing to the pairings, so
$\Lambda^2 S/G(p,p)+\Lambda^2 D/G(q,q)=0$.
Two invertible $3\times3$ matrices with proportional exterior squares are proportional.
Thus the image of $T(U_0,V_0)$ modulo $J$ has dimension at most one.
At most four equations on $\mathbb P^3\times\mathbb P^3$ then cut out a zero
locus of dimension at least two,
contrary to Proposition~\ref{cv:curve}.
\end{proof}

\begin{lemma}\label{cv:inc}
The incidence variety
\[
 \mathcal N=\{(z,[\ell]):[\ell]\in\mathbb P N_z\}
\]
has dimension at most six. The rank-two directions form a locus of dimension at most two,
and every such direction satisfies $\dim T(U_\ell,V_\ell)\ge4$.
Consider a six-dimensional component of $\mathcal N$.
If $\mathbb P U_\ell\times\mathbb P V_\ell$ meets $Z_0$ for a general $[\ell]$ in its image,
then the general rank is two.
Otherwise, writing $r$ for the general rank, the image in $\mathbb P E^*$ has dimension $2r-2$,
and for general $[\ell]$ we have
\begin{equation}\label{cv:finite}
 \begin{gathered}
 \dim T(U_\ell,V_\ell)=9-2r,\\
 \mathbb P U_\ell\times\mathbb P V_\ell\longrightarrow\mathbb P T(U_\ell,V_\ell),
 \qquad ([x],[y])\longmapsto[T(x,y)]
 \end{gathered}
\end{equation}
with the indicated map finite and surjective.
\end{lemma}
\begin{proof}
Over a fixed $[\ell]$ the fiber is the product of the projectivized kernels,
of dimension $8-2r$, where $r=2,3,4$.
Let the directions vary in an irreducible family of dimension $a$ and constant rank.
At a general point, differentiating $B_\ell(u,v)=0$ with $u,v$ in the moving left and right kernels
shows that the $(a+1)$-dimensional tangent space to the affine cone annihilates $T(U_\ell,V_\ell)$.
It follows that
\begin{equation}\label{cv:cut}
 \dim T(U_\ell,V_\ell)\le7-a.
\end{equation}
If the product of the projectivized kernels contains no zero of $T$, the
projective dimension theorem
bounds the left side below by $9-2r$. Hence $a\le2r-2$ and the incidence has dimension at most six.
In the case of equality, the map in~\eqref{cv:finite} pulls the hyperplane
bundle back to the very ample bundle $\mathcal O(1,1)$.
It therefore has no positive-dimensional fibers. It is finite and surjective
since the source is projective
and has the same dimension as the target. In characteristic zero its
differential is an isomorphism at a general point.

If the product contains a zero, then $[\ell]\in\mathbb P N_z$ for some $z\in Z_0$.
These directions form a locus of dimension at most $1+2=3$.
For $r=3,4$ the resulting incidence has dimension strictly less than six.
For $r=2$, Lemma~\ref{cv:iso} bounds the dimension of the directions by two, as required.
Finally, if $\dim T(U_\ell,V_\ell)<4$ for a rank-two direction, at most three
equations on the product
of two projective planes would give a curve of zeros, contrary to Proposition~\ref{cv:curve}.
\end{proof}

\subsection{The pencil of a general rank-two relation}

By Lemma~\ref{cv:inc}, for a general pair $([a],[b])$ we have $P_a+S_b=E$.
The two spaces have dimension five, so their intersection has dimension two.
Choose a common value $T(c,b)=T(a,d)$ independent of $T(a,b)$. This gives a
relation and a curve of pairs
\[
 w=a\otimes d-c\otimes b\in W,\qquad
 \big([c-\lambda a],[d-\lambda b]\big),\quad \lambda\in\mathbb P^1 .
\]
The pair $([a],[b])$ determines $[w]$ uniquely. Conversely, the rank-two tensor $[w]$ determines
two projective lines, its supports, and a projectivity between them.
Indeed, applying the same change of basis on the two supports multiplies the
alternating expression for $w$
by the determinant of the change of basis. For a point on the first line,
contraction of $w$ with a linear form
vanishing at that point on the support gives the corresponding point on the second.
Thus the general pairs giving the same $[w]$ form an open subset of the displayed curve.
The closure $\mathcal W_2$ of the resulting $[w]$ is irreducible of dimension $8-1=7$.
The rational map from pairs to relations is defined over $\R$, so the
relations coming from real pairs are
Zariski dense in $\mathcal W_2$. For a general real pair we take $c,d$ and all
basis extensions to be real.

\begin{lemma}\label{cv:avoid}
For a general $[w]\in\mathcal W_2$, every slice on either of its two complex
support lines has rank five.
\end{lemma}
\begin{proof}
The rank-four row directions $[x]$ form the first projection of $Z_0$, of dimension at most one.
Fix such an $x$. The maps $T(a,-)$ modulo $P_x$, as $a$ varies, form a linear
space of matrices whose images span the four-dimensional quotient.
If their general rank were at most two, Lemma~\ref{cv:small} would give either
a three-dimensional column subspace
whose image under $T$ lies in $P_x$, or a four-dimensional column subspace
whose image has dimension at most five.
Both conclusions contradict the fact that the images of two independent
columns together span at least six dimensions.
Thus $\dim(P_x+P_a)\ge7$ for general $a$.

We also need to avoid $P_x\subset P_a$ simultaneously for all such $x$.
For fixed $x$, this inclusion requires the quotient matrix to have rank at most one.
If the rank condition contains a divisor, an irreducible equation for one of
its divisorial components
divides every $2\times2$ minor and hence has degree one or two.
In degree two all the minors are constant multiples of a single quadratic.
A general matrix has rank at least three and is determined up to a scalar by its exterior square.
Indeed, the exterior square determines the kernel and image. For two
isomorphisms from the quotient by the kernel
to the image with proportional exterior squares, their relative automorphism
preserves every two-plane and hence every line.
The quotient matrices would therefore span only one dimension, so a row
subspace of dimension at least four would map into $P_x$,
a contradiction.
In degree one the quotient matrices have rank at most one on a four-dimensional row subspace $A_0$.
If their images together span at most one dimension, then $\dim T(A_0,B)\le5$, again impossible.
Otherwise they have a common kernel hyperplane $B_0$, so $T(A_0,B_0)\subset P_x$.
This gives at least a two-dimensional locus of zeros in $\mathbb
P^3\times\mathbb P^3$, also impossible.
For each $x$ the inclusion thus holds on a locus of $[a]$ of dimension at most two.
Allowing $[x]$ to vary raises the bound to three.

Choose a general $[a]$ avoiding all these inclusions. We may also assume that
$\dim(P_x\cap P_a)\le2$
for all but finitely many of the rank-four directions $[x]$, by the first paragraph.
If the row support line passes through $[x]$, then $T(x,b)\in P_a$.
When the intersection has dimension at most two, the possible $[b]$ have dimension at most two,
since $\ker T(x,-)$ is a line. Together with $[x]$ they account for at most three dimensions.
For each of the finitely many remaining $[x]$, the absence of an inclusion
gives the same bound of three for $[b]$.
Hence a general pair avoids all rank-four rows. Interchanging the factors
gives the assertion for columns.
\end{proof}

Extend $b,d$ to a basis $b,d,v_1,v_2,v_3$ of $B$ and use a fixed basis of $A$
for the first block below.
Set
\begin{equation}\label{cv:pencildef}
 \begin{gathered}
 x=c-\lambda a,\qquad y=d-\lambda b,\\
 S_1-\lambda S_0=[\,T(A,y),T(x,v_1),T(x,v_2),T(x,v_3)\,],
 \qquad M=S_1S_0^{-1}.
 \end{gathered}
\end{equation}
Since $T(x,b)=T(a,y)$ and $T(x,d)=T(c,y)$, the image of the pencil is $P_x+S_y$.
In particular $S_0$ is invertible by the choice of $a,b$.
Flatness and $T(c,b)=T(a,d)$ imply that $S_0^\top G S_1$ is symmetric, so $M$
is self-adjoint with respect to $G$.
For the mixed entries the identity is
\[
 G(T(u,b),T(c,v))=G(T(u,v),T(c,b))=G(T(u,d),T(a,v)).
\]

\begin{lemma}\label{cv:general}
At each point $z=([x],[y])$ where the pencil of a general $[w]$ drops rank,
write $N=N_z$, $h=\dim N$, and put
\[
 H_z=\{(u,v)\in A\oplus B:T(u,y)=T(x,v)\}/\C(x,y).
\]
Then $\dim H_z=h+1$. For general $[\ell]\in\mathbb P N$, the product $\mathbb
P U_\ell\times\mathbb P V_\ell$
contains no zero of $T$, and the differential of the map in~\eqref{cv:finite}
at $z$ is an isomorphism.
If the general rank of $B_\ell$ on $\mathbb P N$ is at most three and the
initial pair is general and real,
the corresponding root of the pencil is real.
\end{lemma}
\begin{proof}
Consider the incidence of pairs $([w],z)$ where the pencil drops rank at $z$.
Fix an irreducible component dominating $\mathcal W_2$, and let $Y$ be the
closure of its image in the space of pairs $z$.
Since the pencil drops rank at only finitely many points of a general
relation, the component has dimension seven.
Choose representatives $x,y$ locally. Rank-nullity gives $\dim H_z=h+1$.
For fixed $z$, the relations $[x\otimes v-u\otimes y]$ are parametrized
injectively by $\mathbb P H_z$
via a projective linear map. On the other hand, $\mathbb P N_z$ is the fiber
of the incidence in Lemma~\ref{cv:inc}.
Consequently
\[
 7\le\dim Y+h,\qquad \dim Y+h-1\le6.
\]
Both inequalities are equalities.
Restrict $Y$ to a smooth open subset where $h$ is constant and both slices are injective.
On a chart with fixed representatives the spaces $H_z,N_z$ are fibers of vector bundles.
The chosen incidence component is dense in the total space of the projective
bundle with fibers $\mathbb P H_z$,
since this space is irreducible of dimension seven.
Its map to $\mathcal W_2$ is therefore dominant and generically finite, with
injective differential at a general point in characteristic zero.
Likewise the bundle with fibers $\mathbb P N_z$ is dense in a six-dimensional
component of $\mathcal N$.
An open condition holding at a general $(z,[\ell])$ of this component holds
for general $z$ and general $[\ell]$ over $z$.
Pulling the exceptional set of $z$ back to the seven-dimensional bundle gives
a set of dimension less than seven,
and its image in $\mathcal W_2$ still has dimension less than seven.
There are only finitely many dominating components. Thus the generality
conditions on $z$ may be imposed
at every point of a general relation where the pencil drops rank.

Suppose that for a general direction of this six-dimensional component the
product of the projectivized kernels
contains a zero. By Lemma~\ref{cv:inc} the general rank is two.
Also $G(e,e)=0$ for $e=G^{-1}\ell$, since $[\ell]$ is normal at a zero.
Take a general real initial pair, allowing the point $z$ at which the rank drops to be complex.
By~\eqref{cv:pencildef}, $\ell$ is a left eigenvector of $M$ and $Me=\lambda e$.
Lemma~\ref{cv:sign} gives $G(e,\bar e)<0$, whereas real self-adjointness gives
$(\lambda-\bar\lambda)G(e,\bar e)=0$. Hence $\lambda$ is real.
It follows that $N$ is defined over $\R$. The identity $G(e,e)=0$ for general $e\in G^{-1}N$
then holds throughout that space, and polarization contradicts $G(e,\bar e)<0$.

We can now apply~\eqref{cv:finite}. For general $[\ell]$ the product of the
projectivized kernels has dimension $8-2r$,
equal to the dimension of the general fiber of the six-dimensional component.
The fiber is therefore dense in that product, so $z$ is a point where the
differential is an isomorphism.
For $r=3$, equation~\eqref{cv:finite} gives $\dim T(U_\ell,V_\ell)=3$.
The same argument with Lemma~\ref{cv:sign} proves reality of the root for $r=3$ and for $r=2$.
\end{proof}

\subsection{Alternating forms and simple roots}

Continue on any of the dominating components in the proof of
Lemma~\ref{cv:general}, and write $H=H_z$.
For $\ell\in N$ define
\[
 F_\ell:T_z(\mathbb P A\times\mathbb P B)\to H^*,\qquad
 F_\ell(\dot x,\dot y)(u,v)=B_\ell(\dot x,v)-B_\ell(u,\dot y).
\]
The expression is independent of the lifts of the tangent vectors and of the
representative of the class in $H$,
since $\ell$ annihilates both slices.
Extend $(u,v)$ locally along $Y$ as a solution of the constant-rank linear system $T(u,y)=T(x,v)$.
On differentiating and pairing with $\ell$, the terms in $\dot u,\dot v$
vanish. Thus $T_zY\subset\ker F_\ell$.
For general $\ell$, if $F_\ell$ were not surjective, a nonzero element in the
kernel of its transpose
would have a representative with $u\in U_\ell$ and $v\in V_\ell$.
Then $(u,-v)$ would belong to the kernel of the differential in~\eqref{cv:finite} at $z$.
If both projective tangent vectors vanished, $T(x,y)\ne0$ would force $(u,v)$
to be a scalar multiple of $(x,y)$,
also impossible. Hence $F_\ell$ is surjective, and dimensions give $\ker F_\ell=T_zY$.

Fix such an $\ell_0$. Since $\ker F_{\ell_0}\subset\ker F_\ell$ for all $\ell\in N$,
there is a unique operator $R_\ell:H\to H$, linear in $\ell$, such that
$F_\ell=R_\ell^\top F_{\ell_0}$.
Represent a basis of $H$ by $(u_i,v_i)$, and put
$D_\ell=(B_\ell(u_i,v_j))_{ij}$ and $A_\ell=D_\ell-D_\ell^\top$.
Evaluation on $(u_i,0)$ and $(0,v_i)$ gives
\[
 D_\ell=D_{\ell_0}R_\ell=R_\ell^\top D_{\ell_0},\qquad
 A_\ell=A_{\ell_0}R_\ell=R_\ell^\top A_{\ell_0}.
\]
We claim that $A_{\ell_0}\ne0$. Otherwise a general $(u,v)\in H$ would satisfy $F_{\ell_0}(u,v)=0$,
so $(u,v)$ would be tangent to $Y$. With $s^2=0$, deform the pair to $([x+su],[y+sv])$.
Keeping $u,v$ fixed in these representatives gives
\[
 \begin{aligned}
 T(u,y+sv)&=T(x+su,v),\\
 (x+su)\otimes v-u\otimes(y+sv)&=x\otimes v-u\otimes y .
 \end{aligned}
\]
The first identity and tangency to $Y$ give a tangent vector to the total
space of the projective bundle with fibers $\mathbb P H_z$.
Its projection to the base is nonzero. Indeed, if $u,v$ were proportional to $x,y$, respectively,
then $T(x,y)\ne0$ would force the two scalars to agree, giving the zero class in $H$.
By the second identity this tangent vector maps to zero in the tangent space to $\mathcal W_2$,
contrary to injectivity of the differential at a general point.

\begin{lemma}\label{cv:equal}
Fix a rank-two direction $[\ell]$ and write $U=U_\ell$, $V=V_\ell$.
On the open set where both slices are injective, the locus of pairs satisfying
\[
 ([x],[y])\in\mathbb P U\times\mathbb P V,\qquad
 L_x=T(x,V)=T(U,y)=R_y
\]
has dimension at most two.
\end{lemma}
\begin{proof}
Both families consist of three-dimensional subspaces.
The fiber of either family over a fixed subspace is open in a projective
linear subspace, since containment is a linear condition.
This linear subspace cannot be the whole plane, by $\dim T(U,V)\ge4$.
If the locus of pairs had a component of dimension at least three, the
component would project densely to both planes,
with a one-dimensional family of $y$ over a general $x$ and conversely.
Thus the images of the two families $L_x,R_y$ would have the same irreducible
curve as their closure.
For a general member of that curve, the closures of the two fibers would be lines.

On the first side, two distinct general fiber lines meet in a point $[u]$ with $\dim T(u,V)\le2$,
since this image is contained in the intersection of two distinct three-dimensional spaces.
There are only finitely many such points. Otherwise a curve of zeros would lie
in the product of the two planes,
contrary to Proposition~\ref{cv:curve}.
Fixing one general line and varying the other, irreducibility shows that a
fixed point $[u]$ lies on a general line.
Thus all general members of the curve contain $T(u,V)$, which has dimension at
least two since $\rank T(u,-)\ge4$.
Any two distinct general members therefore intersect in this fixed two-dimensional space.
For independently chosen general $x,y$ we have $L_x\ne R_y$, and $T(x,y)$
belongs to their intersection.
This implies $\dim T(U,V)\le2$, a contradiction.
\end{proof}

Suppose $h\ge2$. The operator $R_\ell$ preserves $\ker A_{\ell_0}$.
The quotient has positive dimension and $\bar R_{\ell_0}=I$ on it, so the zero
locus of $\det\bar R_\ell$
in $\mathbb P N$ has dimension $h-2$.
For each direction in this locus, $\bar A_{\ell_0}\bar R_\ell$ is alternating and singular,
with $\bar A_{\ell_0}$ nondegenerate. Since an alternating matrix has even
rank, the cokernel of $\bar R_\ell$
has dimension at least two.
The cokernel of $R_\ell$ surjects onto this cokernel, so $\dim\ker R_\ell\ge2$
and hence $\dim\ker F_\ell^\top\ge2$.
Restoring the line $\C(x,y)$ in the definition of $H$ and using injectivity of both slices gives
\[
 \dim\big(T(x,V_\ell)\cap T(U_\ell,y)\big)\ge3.
\]
Thus $r=2$ and the two images coincide in a three-dimensional space.
The triples $([x],[y],[\ell])$ so obtained have dimension at least $(7-h)+(h-2)=5$,
whereas Lemmas~\ref{cv:inc} and~\ref{cv:equal} together give an upper bound of four.
Consequently $h=1$.

Now $\dim H=2$, and $A_\ell$ is a nondegenerate alternating form for $0\ne\ell\in N$.
Parametrize the pairs on the given relation near the root by $(x+su,y+sv)$, taking $(u,v)=(a,b)$.
After reversing the signs of the last three columns of the pencil, a nonzero right kernel vector
corresponds to $T(a',y)=T(x,b')$ with $b'\in\spanv(v_1,v_2,v_3)$.
We have $b'\ne0$ by injectivity of the slice, and $b'\notin\spanv(y,v)$.
Thus $(a',b')$ and $(u,v)$ are independent in $H$.
Pairing the derivative on the right kernel vector with the left kernel vector $\ell$ gives
\[
 B_\ell(a',v)-B_\ell(u,b')\ne0,
\]
the value of the alternating form on these two independent classes.
The adjugate of a square matrix of corank one is a nonzero multiple of the
outer product of its right and left kernel vectors.
Hence the determinant has nonzero derivative. This applies to every dominating component,
so the general pencil has eight distinct roots.

\subsection{Failure of cyclicity and the second fundamental form}

Put $e_0=T(a,b)$. Since the spectrum is simple, the Vandermonde determinant
shows that $e_0$ is cyclic for $M$
if and only if $\ell(e_0)\ne0$ for every left eigendirection $[\ell]$.
At a point $z$ where the pencil drops rank, the initial pair can be
represented by the class $(u,v)\in H$ giving the relation.
Adding a multiple of $(x,y)$ or scaling both entries by the same nonzero
scalar preserves the vanishing of $B_\ell(u,v)$.
For a fixed relation and a fixed $z$, the initial pair can vary along the
graph of the projectivity.
With compatible representatives all initial pairs other than $z$ arise by
these additions and scalings.
Thus the vanishing condition depends only on the relation and the point $z$.

Suppose that cyclicity fails for a general relation.
Then $B_\ell(u,v)=0$ at a general point of some dominating component.
Since a general direction in $\mathbb P H$ occurs, this quadratic form
vanishes identically and $D_\ell$ is alternating.
Consequently $F_\ell(u,-v)=0$ for every $(u,v)\in H$, so all these directions are tangent to $Y$.

Write $\tau(z)=[T(x,y)]$ and $Z=\overline{\tau(Y)}\subset\mathbb P E$.
At a general point of $Y$ the space $P_x+S_y$ has dimension seven.
The differential of $\tau$ on the ambient product therefore has rank six,
and its kernel is precisely the two-dimensional space of directions $(u,-v)$ above.
Since $\dim Y=6$, the differential of $\tau|_Y$ has rank four, so $\dim Z=4$.
At a general smooth point $t\in Z$ put
\[
 D_t=\operatorname{ann}(\widehat T_t Z),\qquad \Pi_t=\mathbb P D_t ,
\]
where $\widehat T_t Z$ denotes the five-dimensional tangent space to the
affine cone at a nonzero representative of $t$.
Thus $\Pi_t$ is a projective plane.
For $t=\tau(z)$ we have $[\ell]\in\Pi_t$ since $\ell$ annihilates $P_x+S_y$.
Let $\mathcal X$ be the closure of the image of these directions $[\ell]$ and
$r$ their general rank.
Then $\dim\mathcal X=2r-2$.
By~\eqref{cv:finite}, fixing a general $[\ell]$ and $t$ leaves only finitely many pairs.
Thus the image of $z\mapsto(t,[\ell])$ has dimension six and is dense in the
irreducible six-dimensional projectivized conormal bundle of the smooth locus
of $Z$.

Choose local coordinates $u_1,\ldots,u_4$ near $t$ and a lift $\zeta(u)$
normalized to have one coordinate equal to one.
With subscripts denoting partial derivatives, set
\[
 Q_t(\ell)=(\ell(\zeta_{ij}))_{1\le i,j\le4}.
\]
This is the scalar second fundamental form in the normal direction $\ell$,
linear in $\ell$ in the chosen coordinates.
The kernel of the differential of the projection of the projectivized conormal bundle to $[\ell]$
consists of tangent vectors fixing $[\ell]$.
After normalization we can set $\dot\ell=0$. Differentiating
$\ell(\zeta)=\ell(\zeta_i)=0$ then gives precisely
$Q_t(\ell)\dot u=0$. At a general $(t,[\ell])$ we obtain
\begin{equation}\label{cv:second}
 2r-2=6-(4-\rank Q_t(\ell)),\qquad \rank Q_t(\ell)=2r-4 .
\end{equation}

\begin{lemma}\label{cv:limit}
Under the assumption that cyclicity fails, for general $t$ there are
infinitely many directions in $\Pi_t$ satisfying
\[
 \rank Q_t(\ell)\le1,\qquad G(G^{-1}\ell,G^{-1}\ell)=0.
\]
For a dense set of $t$, infinitely many such directions arise as limits of
normals along a single fixed curve in $Z_0$,
in the sense of the graph closure below.
\end{lemma}
\begin{proof}
Restrict $Y$ to the open set where the preceding generality conditions hold.
Let $F_t$ be the closure in $\mathbb P A\times\mathbb P B$ of a
two-dimensional irreducible component of $\tau^{-1}(t)$
in this open set.
Every $T(x,y)$ on $F_t$ belongs to the line represented by $t$.
Composing $T$ with a linear form nonzero at $t$ gives a nontrivial Segre
hyperplane section of $F_t$.
It cuts out a curve, necessarily contained in $Z_0$.
In $F_t\times\Pi_t$ take the closure of the graph assigning to a pair its unique normal direction.
The projection to $F_t$ is closed and therefore surjective. Thus at every $z$ on the curve we have
\begin{equation}\label{cv:inter}
 D_t\cap N_z\ne0 .
\end{equation}
Since $\dim Z_0\le1$ and there are only finitely many irreducible curve components,
one of them, say $\Gamma$, occurs in this construction for a dense set of $t$.
For fixed $z\in\Gamma$, condition~\eqref{cv:inter} is a closed rank condition
and hence holds on the entire smooth locus of $Z$.

Fix $z$ and project the affine cone over $Z$ linearly to $N_z^*$.
By~\eqref{cv:inter} the differential has rank at most $\dim N_z-1\le2$.
At a general $(t,z)$, each $0\ne\ell\in D_t\cap N_z$ annihilates the tangent
space to the local image of this projection.
To make the order of the choices precise, choose a local frame for $N_z$ on an
open subset of $\Gamma$.
In the product with the cone take the open set on which the differential in
the cone variable has maximal rank.
With $z$ fixed, the constant rank theorem applies in that variable.
If the projection vanishes identically, $Q_t(\ell)=0$.
Otherwise, near a general nonzero image point, the image is a smooth part of a
cone of dimension at most two.
Taking a nonzero coordinate as scale $\rho$, write the projection of $\zeta(u)$ as $\rho(u)v(s(u))$
with at most one parameter $s$. Since $\ell$ annihilates $v$ and $v'$, the
only term left in the second differential is
\[
 Q_t(\ell)=\rho\,\ell(v'')\,ds\otimes ds .
\]
For a line the right side is zero. Thus $\rank Q_t(\ell)\le1$.
Also $G^{-1}\ell$ is isotropic since it lies in $G^{-1}N_z$.

Now fix a general $t$ and let $z$ vary in an open subset of $\Gamma$.
If only finitely many directions occurred, one of them would annihilate
$P_x+S_y$ along all of $\Gamma$.
Then $\Gamma\subset\mathbb P U_\ell\times\mathbb P V_\ell$, with both factors
of dimension at most two,
contrary to Proposition~\ref{cv:curve}.
For the dense set of $t$ for which $\Gamma$ occurs, we may instead take a component over $\Gamma$
of the graph closure above that dominates $\Gamma$.
The same argument shows that its image in $\Pi_t$ is not a point, and both
closed conditions hold on the closure of this image.
\end{proof}

\runin{General rank four}
Take $t$ in the dense set associated with $\Gamma$ in Lemma~\ref{cv:limit},
imposing also the preceding open conditions.
For general $[\ell]\in\Pi_t$ both kernel lines are unique.
The graph closure over $F_t$ is also the closure of the graph of the rational
map from $\Pi_t$ given by these two kernel lines.
Indeed, at a general pair of the surface the matrix $B_\ell$ has rank four.
The map to $\Pi_t$ is injective there, so its image is dense.
In the three homogeneous coordinates of $\Pi_t$, the entries of
$\operatorname{adj} B_\ell$ are quartics,
and the matrix has rank one at a general point. Unique factorization gives
\[
 \operatorname{adj} B_\ell=g(\ell)Y(\ell)X(\ell)^\top,\qquad
 \deg X+\deg Y\le4,
\]
where each of the two polynomial vectors $X,Y$ has relatively prime entries.
They represent the left and right kernel lines, respectively.
Indeed, divide a nonzero column by the greatest common divisor of its entries.
Every other column is a polynomial multiple of this vector, and one can then
extract the common factor of the multipliers.
The base loci of $X$ and $Y$ are therefore finite.

If the component dominating $\Gamma$ in Lemma~\ref{cv:limit} had a line as its image in $\Pi_t$,
both vectors would be defined at a general point of the line and the graph
closure would give just the unique pair there.
Restricting the two vectors to this line shows that the sum of the degrees of
the two projected curves is at most four.
By Proposition~\ref{cv:curve} the degrees are equal, so both are at most two.
Both projections would lie in planes, a contradiction.
The directions therefore span $\Pi_t$. Choose three linearly independent representatives.
Their second fundamental forms have rank at most one, so by linearity every
$Q_t(\ell)$ has rank at most three,
contrary to~\eqref{cv:second}.

\runin{General rank three}
First we show that $t$ can be chosen real and general.
For a general real relation, Lemma~\ref{cv:general} shows that the
corresponding roots on the component under consideration are real.
The pairs and their unique normal directions are then real as well.
Since the map to the space of relations is dominant and generically finite,
such points are dense in the component.
Their images in $Y$ and $Z$ are dense too.
In particular $Z$ is defined over $\R$, and we can take a smooth real point
$t$ satisfying all the open conditions.
The same reasoning applies in the case of general rank two.

Throughout $\Pi_t$ the rank of $B_\ell$ is at most three.
On the rank-three locus, $\dim T(U_\ell,V_\ell)\le3$ is a closed rank
condition that holds on a dense open set by~\eqref{cv:finite}.
At rank two Lemma~\ref{cv:sign} applies automatically.
Thus the real form of $G^{-1}D_t$ is a negative definite three-dimensional space,
and $g(\ell)=G(G^{-1}\ell,G^{-1}\ell)$ defines a smooth irreducible conic in
the complex projective plane.
By Lemma~\ref{cv:limit}, all $2\times2$ minors of $Q_t(\ell)$ have infinitely
many common zeros on this conic,
so they vanish along the entire conic.

Choose real local coordinates and a real normalization near the smooth real point $t$.
Then $Q_t$ is a real linear family of symmetric matrices, of general rank two by~\eqref{cv:second}.
Choose a real direction giving rank two and let $L$ be the real plane spanned
by eigenvectors for its two nonzero eigenvalues.
The polynomial $\det(Q_t(\ell)|_L)$ is nonzero and has the same degree as $g$.
It vanishes on the conic and must therefore equal $c g(\ell)$ for some $c\in\R\setminus\{0\}$.
Consider the real linear map $\ell\mapsto Q_t(\ell)|_L$ between three-dimensional spaces.
If it has a nontrivial kernel, the determinant has a nonzero real zero.
If it is injective, it is surjective, and the preimage of a rank-one matrix
again gives a nonzero real zero.
Both alternatives contradict definiteness of $c g$.

\runin{General rank two}
Here $\dim\mathcal X=2$, so $\Pi_t=\mathcal X$ for general real $t$.
The rank is two everywhere on the plane. Lemma~\ref{cv:sign} gives negative
definiteness on the real form of $G^{-1}D_t$,
so $F=(G^{-1}D_t)^{\perp_G}$ is nondegenerate of dimension five.
If the images of the maps $B_\ell:B\to A^*$ together spanned at most three dimensions,
the images under $T$ of two independent rows would lie in $F$, contradicting
the lower bound of six.
A common kernel subspace of codimension at most two gives the same
contradiction with the factors interchanged.
By Lemma~\ref{cv:small} there are therefore four-dimensional subspaces
$A_0\subset A$, $B_0\subset B$
such that $T(A_0,B_0)\subset F$.
At most five equations on $\mathbb P^3\times\mathbb P^3$ have a common complex zero $([x],[y])$.
Then $T(x,B_0)$ and $T(A_0,y)$ each have dimension at least three and are
mutually orthogonal by flatness.
This is impossible in the nondegenerate five-dimensional space $F$.

\begin{proposition}\label{cv:spectrum}
Let $T$ be general and real, and let $w=x_0\otimes y_1-x_1\otimes y_0$ be the
rank-two relation given by a general real pair.
Take $(a,b,c,d)=(x_0,y_0,x_1,y_1)$ in~\eqref{cv:pencildef}.
Then $S_0$ is invertible, $M$ is self-adjoint with respect to $G$ and has
eight distinct eigenvalues over $\C$,
and $e_0=T(x_0,y_0)$ is a cyclic vector.
For each left eigendirection $[\ell]$, the product $\mathbb P
U_\ell\times\mathbb P V_\ell$ contains no zero of $T$.
At least one such direction satisfies $\rank B_\ell=4$.
\end{proposition}
\begin{proof}
The three cases above exclude failure of cyclicity.
The assertion on simple roots and Lemma~\ref{cv:general} give all but the last claim.
If all eight directions had rank at most three, then by~\eqref{cv:finite} and Lemma~\ref{cv:sign}
all eight eigenvalues would be real and their real eigenlines would be negative.
Eigenvectors for distinct eigenvalues are mutually $G$-orthogonal, so $G$
would be negative definite,
contrary to its indefiniteness.
\end{proof}

\section{Cyclic coordinates and bounds on the cofactor rank}\label{pa:section}
\begingroup
\def\paRes{\operatorname{res}}
\def\paAdj{\operatorname{adj}}
\def\paCof{\operatorname{cof}}
\def\paP{\mathbb P}
\def\paGL{\operatorname{GL}}

\subsection{Coordinates for a fixed relation of rank two}

We use $S_0,S_1,e_0$ from Proposition~\ref{cv:spectrum}. Fix
$w=x_0\otimes y_1-x_1\otimes y_0$ and write $T$ in bases extending
$x_0,x_1$ and $y_0,y_1$. Let $f$ be the monic characteristic polynomial
of $M=S_1S_0^{-1}$. The map $p\mapsto p(M)e_0$ identifies $E_\C$
with $\C[t]/(f)$. Write $\paRes$ for the coefficient of $t^{-1}$ in
the Laurent expansion at infinity. Then $\paRes(pq/f)$ is the
coefficient of $t^7$ in the remainder of $pq$ modulo $f$. This pairing
is nondegenerate, since any nonzero remainder can be multiplied by a
power of $t$ to give a polynomial of degree seven. Self-adjointness of
$M$ gives $G(p,q)=G(1,pq)$. Representing $G(1,\cdot)$ by the residue
pairing, we obtain
\[
 G(p,q)=\paRes(h^{-1}pq/f)
\]
for a unique unit $h$. Indeed, the element representing the functional
acts by an invertible multiplication operator because $G$ is nondegenerate.

The multiplication rules for the first two rows and columns give
\begin{equation}\label{pa:T}
 T=\begin{pmatrix}
 1&t&\mathbf b^\top\\
 t&t^2&t\mathbf b^\top\\
 \mathbf a&t\mathbf a&\mathbf a\mathbf b^\top+hD
 \end{pmatrix}\quad\bmod f .
\end{equation}
The rectangle equations with opposite corners in the upper left and
lower right blocks give $\paRes(t^jD/f)=0$ for $j=0,1,2$. Thus
$D=\sum_{i=0}^4D_it^i$. Evaluation at a root $\tau$ of $f$ is a left
eigenfunctional of $M$. Row and column operations give
$\rank T(\tau)=1+\rank D(\tau)$, since $h(\tau)\ne0$.
Proposition~\ref{cv:spectrum} gives rank four at some root, so
$\det D\not\equiv0$. We allow multiple roots of this homogeneous
determinant of degree twelve.

Put $a_i=\paRes(t^i\mathbf a/f)$ and $b_i=\paRes(t^i\mathbf b/f)$.
Let $c$ have rows $(a_i^\top,b_i^\top)$ for $0\le i\le5$, and set
\[
 \alpha=\sum_{i=0}^5 a_it^{-1-i},\qquad
 \beta=\sum_{i=0}^5 b_it^{-1-i}.
\]
Subscripts $+$ and $-$ denote the polynomial part and the strictly
negative part, respectively. Since $\mathbf a/f-\alpha=O(t^{-7})$,
we have $\mathbf a=(f\alpha)_++a^{(0)}+t a^{(1)}$, with
$a^{(0)},a^{(1)}\in\C^3$ arbitrary. The same holds for $\mathbf b$.
These twelve free coefficients correspond to adding multiples of the
first two rows to the last three rows and of the first two columns to
the last three columns. These operations leave $D$ unchanged. The six
moments give coordinates modulo $\langle 1,t\rangle$, so $c$ is
invertible if and only if $S_0$ is invertible.

Set $K(v)_{ij}=\sum_l\varepsilon_{ijl}v_l$, $X=K(\alpha)$ and
$Y=K(\beta)$. Use the rectangles formed by two of the last three rows,
one of the first two columns and one of the last three columns. Including
the transposed choice gives the following $36$ linear equations in $D$,
which we call the moment equations.
\begin{equation}\label{pa:moment}
 M_c(D)=0\quad\Longleftrightarrow\quad
 \sum_{i=0}^4 K(a_{i+j})D_i=0,\qquad
 \sum_{i=0}^4D_iK(b_{i+j})=0,\qquad j=0,1 .
\end{equation}
They express the vanishing of the coefficients of $t^{-1}$ and $t^{-2}$
in $XD$ and $DY$. The equations involving both of the first two rows
or both of the first two columns follow from the multiplication rules.

Write $\paCof D=(\paAdj D)^\top$. Denote the maps $H\mapsto THT^\top$
and $H\mapsto HT^\top$ on $\ker\mu$ by $C_T,L_T$, respectively.
We use $C,L$ without subscripts for the following matrices of order nine.
We read each $3\times3$
coefficient matrix as a row vector in row order.
\begin{equation}\label{pa:U}
\begin{aligned}
 S&=XDY-(XD)_+Y-X(DY)_+,\qquad U=\binom CL,\\
 C_{i,:}&=[t^i]\paCof D,\qquad L_{i,:}=[t^{-i-1}]S,\qquad 0\le i\le8 .
\end{aligned}
\end{equation}
Let $\mathbf f=(f_0,\ldots,f_7,1)^\top$ and
$m_i=\paRes(t^ih/f)$ for $0\le i\le8$. Equip $\C^9\oplus\C^9$ with
the pairing $[(u,v),(u',v')]=u^\top v'+v^\top u'$ and put
$z=(\mathbf f,-m)$.

\begin{lemma}\label{pa:iso}
The remaining nine rectangle equations and the compatibility condition
on the moments can be written as
\begin{equation}\label{pa:z}
 C^\top m=L^\top\mathbf f,\quad m^\top\mathbf f=0
 \quad\Longleftrightarrow\quad z\perp\im U,\quad [z,z]=0 .
\end{equation}
Under \eqref{pa:moment} we have $C^\top L+L^\top C=0$. On the open
set specified above, $c,D,[z]$ and the twelve free coefficients give
algebraic coordinates, with algebraic inverse, for flat matrices $Q$ of
rank eight with the relation $Tw=0$. The correspondence also holds for
first-order infinitesimal deformations.
\end{lemma}
\begin{proof}
The cofactor matrix of the lower right block of \eqref{pa:T}, multiplied
by $h^{-1}$, is $h\paCof D-K(\mathbf a)DK(\mathbf b)$.
Dividing by $f$ and taking residues gives $C^\top m$ from the first
term. We may set the twelve free coefficients equal to zero. Substitute
$K(\mathbf a)=fX-(fX)_-$ and $K(\mathbf b)=fY-(fY)_-$.
The product of the two negative parts with $D/f$ has degree at most
$-6$, and $\paRes (fX)_-DY=\paRes fX(DY)_+$, with the analogous
identity for the other cross term. Thus
\[
 \paRes\big(K(\mathbf a)DK(\mathbf b)/f\big)
       =\paRes(fS)=L^\top\mathbf f .
\]
The rectangle equations therefore read $C^\top m-L^\top\mathbf f=0$. The first
eight moments determine $h$ by nondegeneracy
of the pairing. The ninth is fixed by $m^\top\mathbf f=0$.

For total isotropy it suffices to prove
\[
 \paRes\big(\langle\paCof D,B\rangle_F\langle S,B\rangle_F\big)=0
\]
for every constant matrix $B$, where the brackets denote the bilinear
Frobenius pairing. The change
$(D,\alpha,\beta)\mapsto(PDR^\top,P\alpha,R\beta)$ preserves
\eqref{pa:moment}. By $K(Pu)P=\det(P)P^{-\top}K(u)$, both
$\paCof D$ and $S$ transform by
$Z\mapsto\det(PR)P^{-\top}ZR^{-1}$. It therefore suffices to take
$B=I$, since invertible matrices are dense. Write
\[
 v(Z)=(Z_{23}-Z_{32},Z_{31}-Z_{13},Z_{12}-Z_{21})^\top,\quad
 F(R,Z)=\tr(D^\top RZ)-v(Z)^\top Dv(R).
\]
For $\sigma=\tr(\paCof D)$ we have
\[
 F(R,DK(b))=\sigma\tr(RK(b)),\qquad
 F(K(a)D,Z)=\sigma\tr(K(a)Z).
\]
The first identity follows by substituting
$v(DK(b))=(\tr(D)I-D^\top)b$, $DK(b)D^\top=K((\paCof D)b)$
and $\paAdj D+\tr(D)D-D^2=\sigma I$. Transposition gives the second.
Bilinearity now yields
\[
 \sigma\tr S=F((XD)_-,(DY)_-)-F((XD)_+,(DY)_+).
\]
The first term on the right has degree at most $4-3-3=-2$ by
\eqref{pa:moment}, and the second is a polynomial. Both residues vanish.

On the chart where the last entry of $\mathbf f$ is nonzero, normalize
$f$ to be monic. Equation~\eqref{pa:T} and the pairing recover
$Q=T^\top GT$. Conversely, take the eight columns of $S_0$ as a
basis and write $Q$ in the corresponding block form
$\left(\begin{smallmatrix}G_0&H\\ H^\top&Q'\end{smallmatrix}\right)$.
On $\det G_0\ne0$, the vanishing of the minors of order nine is
equivalent to $Q'=H^\top G_0^{-1}H$. Indeed, adjoining one row and
one column to $G_0$ gives its determinant times the corresponding entry
of the Schur complement. Thus $G_0$ represents the pairing,
$T=[I_8,G_0^{-1}H]$ and $Qw=0$ is equivalent to $Tw=0$.
Constructing $M$, passing to the cyclic basis and recovering the moments
require only division by monic polynomials and inversion of nonsingular
matrices. All these equivalences hold over $\C[\epsilon]/(\epsilon^2)$,
so the parameter equations compute the tangent space of the original
equations.
\end{proof}

\begin{lemma}[Two consecutive symmetric moments]\label{tool:mom}
Let $V$ be a finite-dimensional vector space over $\mathbb K$. Let
$R:V\to\mathbb K[t]_{\le d}$ be linear and
$J:\mathbb K[t]_{\le d+1}\to V^*$ be an injective linear map.
If $JR$ and $J(tR)$ are symmetric, then $R=0$.
\end{lemma}
\begin{proof}
Both maps have kernel $\ker R$. The image of a symmetric map is the
annihilator of its kernel, so the images coincide. Injectivity gives
$\im R=t\im R$. A nonzero image would contain a polynomial of highest
degree as well as its product with $t$, a contradiction.
\end{proof}

\begin{lemma}\label{pa:primitive}
If $c$ is invertible, $\det D\not\equiv0$ and \eqref{pa:moment}
holds, the entries of the homogeneous quartic matrix $D$ have no
nonconstant common factor.
\end{lemma}
\begin{proof}
Define vector-valued linear maps by $a(t^i)=a_i$ and $b(t^i)=b_i$.
Then $(a,b)$ is an isomorphism on the space of polynomials of degree at
most five. Suppose $D=gE'$ for a linear factor $g$ and $\deg E'\le3$,
taking $g=1$ in the affine chart for a factor at infinity. Put
$A(p)=a(gp)$ and $B(p)=b(gp)$. Then $J=(A,B)$ is injective on the
five-dimensional space of polynomials of degree at most four. Its image
has a nonzero annihilator, so there are $x,y$, not both zero, with
$x^\top A=y^\top B=\gamma$. Form the row $R$ of the six entries of
$E'y$ and $E'^\top x$, in that order. Applying $J$ to each entry of
$t^jR$ gives a symmetric matrix for $j=0,1$. Indeed, the skew parts of
the diagonal blocks vanish by \eqref{pa:moment}, and the off-diagonal
blocks agree after transposition because
\[
 A_i(t^j(E'^\top x)_l)=\gamma(t^jE'_{il})=B_l(t^j(E'y)_i).
\]
Regard $R$ as a map from the six-dimensional coefficient space to
polynomials of degree at most three. Lemma~\ref{tool:mom} gives $R=0$,
contrary to $\det E'\not\equiv0$ and $(x,y)\ne0$.
\end{proof}

\subsection{Dimension estimates and finite rank calculations}

By Proposition~\ref{int:normal}, the locus of flat matrices of rank eight is smooth
of dimension $72$ at the chosen point. Infinitesimal changes of the row
and column bases vary $w$ in every position in the first two rows or
the first two columns. The images of these variations under $T$ contain
the eight columns of $S_0$. Thus $Tw=0$ imposes eight further independent
conditions. Strict negative definiteness, the open rank conditions and
the validity of our coordinates persist in a real neighborhood of the
smooth point. This neighborhood is Zariski dense in its complex
irreducible component. Fix this component of dimension $64$ and write,
at a general point,
\[
 s=\rank C,\quad r=\rank U,\quad d=9-r,\quad\delta=36-\rank M_c .
\]
Let $Z$ be the closure of the image in $c$-space, $k=\codim Z$ in
that space of dimension $36$, and $q$ the codimension in $\ker M_c$
of the closure of the image in $D$-space for general $c\in Z$.
All these numbers refer to the same component.

If $r=9$, the totally isotropic space $\im U$ is its own orthogonal
complement. Hence $[z]$ ranges over an open subset of $\paP(\im U)$.
The base $(c,D)$ has $81$ variables and $36$ equations, so its local
dimension is at least $45$. This gives total dimension at least
$45+8+12=65$, a contradiction. If $r<9$, the pairing on
$(\im U)^\perp$ has radical $\im U$ and rank $2d$, so $[z]$
contributes at most $16-r$ parameters. It follows that
\begin{equation}\label{pa:dimension}
 36+r\le\dim\{(D,c)\}=(36-k)+(9+\delta-q),\qquad k+q\le d+\delta .
\end{equation}

\begin{proposition}\label{pa:params}
At a general point of the component,
\[
 4\le s\le r\le5,\qquad k\ge3,\qquad \delta>0\ \Longrightarrow\ k\ge\delta+4 .
\]
\end{proposition}

We prove Proposition~\ref{pa:params} in several steps. We record two
observations used in the proof. First, $q$ is an affine codimension.
Each minor of $U$ is homogeneous in $D$, since rows of $C$ are
quadratic and rows of $L$ are linear. Thus $\rank U\le r$ defines a
cone. If its projectivization misses a projective $j$-plane in
$\paP(\ker M_c)$, the projective dimension theorem gives codimension at
least $j+1$ for the cone, hence $q\ge j+1$. The image of our component
in $D$-space need not itself be a cone.

Second, except in the enumeration of rational canonical forms, we give
finite rank calculations over $\mathbb F_{1009}$. To pass to
characteristic zero, work in the integral coordinate ring of the free
parameters and auxiliary evaluation points, localized at the pivot minors
nonzero at the indicated specialization modulo $1009$. The kernel bases,
linear sections and evaluation matrices are defined over this ring.
Any minor nonzero modulo $1009$ gives a lower bound for the rank at a
general point of the irreducible family in characteristic zero. For a
special subfamily this argument is applied in its own parameters. Where
a rank drops, identities supply the corresponding upper bound. The rank
of an evaluation matrix of homogeneous forms is at most the dimension
of their span. In particular, if the rank equals the dimension of the
full space of forms of that degree, the forms have no common projective
zero.

For the calculations below the matrix obtained by reshaping row $i$ of
$L$ is, by \eqref{pa:U},
\[
 \sum_{x+y+1-k=i}
 (1-\mathbf 1_{x\ge i}-\mathbf 1_{y\ge i})\,
 K(a_x)D_k K(b_y),\qquad 0\le x,y\le5,\quad 0\le k\le4 .
\]
Indeed, $(XD)_+Y$ selects $k\ge x+1$, or equivalently $y\ge i$,
and the other subtraction gives $x\ge i$.

We specify the conventions for two calculations with linear sections.
Throughout this section a polynomial matrix is ordered by increasing
powers of $t$, then by rows within each coefficient. For a kernel basis
we use the free columns in increasing order after row reduction, setting
the free coordinates in turn equal to the standard basis vectors.
For an $m$-dimensional kernel with this basis $B_1,\ldots,B_m$, take
the section
\begin{equation}\label{pa:sampleplane}
 D(x)=\sum_{i=1}^m B_i\sum_{j=0}^{l-1}i^jx_j .
\end{equation}
It has projective dimension $l-1$ by the Vandermonde determinant.
For a list of minors of degree $h$ we give the determinant of an
$N\times N$ evaluation matrix. Its rows are indexed by the first $N$
weakly increasing $h$-tuples in $\{0,\ldots,l-1\}$ in lexicographic
order. Set $x_0=1$ and take $x_j$ for $j>0$ to be the multiplicity of
$j$ in the tuple. Order the minors lexicographically by their increasing
row and column sets, with the column set varying faster. If there are
$A$ minors in the list, use the columns numbered $137i\bmod A$ for
$0\le i<N$, numbering from zero. For mixed minors use the row order
$\binom{L}{C}$. These choices specify the small sections and the
particular nonzero minors used to bound the ranks. Further
specializations for the subsequent dimension estimates are given in
Appendix~\ref{app:data}.

\subsection{Codimension of the rank drop in the moment equations}

\begin{lemma}\label{pa:defect}
If $\delta>0$, then $k\ge\delta+3$. If also $3\le d\le5$, then
$k\ge\delta+4$.
\end{lemma}
\begin{proof}
Consider a nonzero relation among the rows of \eqref{pa:moment}, up to
scale. Pair the left and right equations at each of the two shifts
with matrices. Absorbing signs and transposes into these matrices gives
two pairs $(X_i,Y_i)$ of order three. Write
\[
 H_i=H(X_i,Y_i),\qquad H(X,Y)(a,b)=K(a)X^\top+YK(b).
\]
If $c_j$ denotes the transpose of row $j$ of $c$, the relation reads
\[
             H_0 c_j+H_1 c_{j+1}=0,\qquad 0\le j\le4 .
\]
For example, pairing $K(a)D_k$ with $-X^\top$ gives coefficient
$K(a)X^\top$ for $D_k$. The map $(X,Y)\mapsto H(X,Y)$ is injective.

Put $\rho=\dim(\im H_0+\im H_1)$. We may write $-H_1c_j=v_j$ and
$H_0c_j=v_{j+1}$ for $0\le j\le5$, so $\rho\le7$.
If $\rho\le6$, a general linear combination $H_0+\lambda H_1$ has
rank $\rho$. Indeed, in a seven-dimensional space the vectors
$e_{j+1}-\lambda e_j$ span the hyperplane with normal
$(1,\lambda,\ldots,\lambda^6)$. For general $\lambda$ this hyperplane
does not contain the nonzero kernel of the projection $e_j\mapsto v_j$.

One of seven fixed distinct values of $\lambda$ therefore suffices.
The corresponding change of basis preserves the form of the relation
and costs no parameters. To see this, identify the basis of the
six-dimensional space with the binary monomials of degree five. The
two maps with images $v_j$ and $v_{j+1}$ are multiplication by the
two variables followed by the projection from binary sextics. An
invertible change of binary variables changes both maps and the basis
of the six-dimensional space simultaneously. Thus we may suppose
that $H_0$ maps onto the common image space $\im H_0+\im H_1$.

For $\rho\le6$, let $a$ be the dimension of the family of pairs
containing $(X_0,Y_0)$ of the canonical type specified below, and put
\[
 b=\dim\{(X,Y):\im H(X,Y)\subseteq\im H_0\}.
\]
Once both maps are fixed, solve for $c_4,\ldots,c_0$ successively
starting with $c_5$. At each step there are exactly $\rho$ independent
equations. Including the projective relation, the dimension is at most
$36-5\rho+a+b-1$. We give the calculation of $a+b-5\rho$.

Regard $X,Y$ as maps in opposite directions between two spaces of
dimension three. A change of bases acts by
\[
          (X,Y)\longmapsto(QXP^{-1},PYQ^{-1}).
\]
The transformation law for $K$ shows that $\im H$ changes only by
invertible left and right multiplications. Decompose
$\left(\begin{smallmatrix}0&Y\\X&0\end{smallmatrix}\right)$
using the image and kernel of a sufficiently high power. On the
invertible part take $X=I,\ Y=J$ with $J$ in invertible Jordan form.
The nilpotent part consists of chains alternating between the two
spaces. Indeed, for the nilpotent operator $N$ one can choose
representatives on one side or the other for a basis of each
$\ker N^j/(\ker N^{j-1}+N\ker N^{j+1})$. The chains starting from
these representatives form a Jordan basis.

Order the chains by length and initial side. A chain of length $u$
uses $\lceil u/2\rceil$ dimensions on its initial side and
$\lfloor u/2\rfloor$ on the other. The totals on both sides must be
$3-\dim J$. On the invertible part group the Jordan blocks by equal
eigenvalues. Omitting the zero pair gives $51$ types. For each type,
$a$ is the rank of the orbit differential
\[
             (P,Q)\longmapsto(PY-YQ,QX-XP)
\]
plus the number of distinct nonzero eigenvalues. To find $b$, apply
the annihilator of $\im H_0$ to the six columns of a variable $H$
and take the nullity of the resulting system.

Under the matrix pairing the annihilator is
\[
 \mathcal N(X,Y)=\{B: BX\text{ is symmetric},\
                          B^\top Y\text{ is symmetric}\}.
\]
Thus $\mathcal N$ determines both $\rho$ and $b$. If there is just
one nonzero eigenvalue, rescale $Y$ to normalize it. This preserves
$\mathcal N$ and the orbit dimension, and the nilpotent chains can be
rescaled.

If $X$ is invertible, take $X=I$ and $Y$ in Jordan form. Then $B$
is symmetric and $BY=Y^\top B$. Blocks between distinct eigenvalues
vanish, since the operator on each such block is a nonzero scalar
plus a nilpotent operator. Within an eigenvalue the equations depend
only on the nilpotent part. The same argument applies to the
stabilizer, which is the centralizer of $Y$. Interchanging the two
spaces and transposing the image space covers invertible $Y$.

For two distinct nonzero eigenvalues with both matrices singular the
only possibility is $X=\diag(1,1,0)$, $Y=\diag(\lambda,\mu,0)$,
where $\lambda\mu\ne0$ and $\lambda\ne\mu$. The annihilator consists
precisely of diagonal matrices. There are no intertwiners between the
invertible and nilpotent parts, so the stabilizer dimension is again
independent of the eigenvalues.

Consequently we may use $1,2,3$ for the distinct nonzero eigenvalues.
The table gives, for each $\dim J$ and $\rho$, the number of types
and the maximum of $a+b-5\rho$ as an ordered pair. The entries follow
by the two linear systems above over $\mathbb Q$.
\begin{center}\small
\begin{tabular}{crrrrr}
\toprule
$\dim J\ \backslash\ \rho$ & 2&3&4&5&6\\
\midrule
0 & $(2,-4)$ & $(7,-4)$ & $(4,-5)$ & $(9,-8)$ & $(4,-9)$\\
1 & & & $(1,-8)$ & $(5,-7)$ & $(4,-8)$\\
2 & & & & $(3,-7)$ & $(6,-7)$\\
3 & & $(1,-3)$ & & $(2,-6)$ & $(3,-6)$\\
\midrule
$\max(a+b-5\rho)$ & $-4$ & $-3$ & $-5$ & $-6$ & $-6$\\
\bottomrule
\end{tabular}
\end{center}
A nonzero $X$ or $Y$ alone contributes an image of dimension at least
two. This rules out $\rho=1$, and rank zero corresponds to the
excluded zero relation.

For $\rho=7$ the vectors $v_0,\ldots,v_6$ are independent. Both
maps are injective. With $H_0,H_1$ fixed, an invertible solution $c$
is unique up to scale. Indeed, take the six vectors of one solution
as a basis. In any other solution the coordinates of vector $j+1$
are those of vector $j$ shifted down one place, with zero inserted
at the top, and the last coordinate of vector $j$ must vanish. Five
such shifts leave only the first coordinate of the initial vector
free.

There are at most $18$ parameters for $H_0$ and two for a common
annihilator plane $\Pi$ in its three-dimensional annihilator.
Symmetry of $BX_1,B^\top Y_1$ for all $B\in\Pi$ gives at least seven
independent conditions. If all matrices in $\Pi$ have rank at most
one, they share a left or right factor. For example, write
$B=uv^\top$ with $u$ fixed and $v$ varying in a plane. Requiring
$v^\top X_1$ to be a multiple of $u^\top$ gives four conditions, and
$u^\top Y_1=0$ gives three more. Otherwise reduce a matrix $B$ of
rank at least two to $I$ or $\diag(1,1,0)$. This already gives six
conditions. Symmetry of $B'X_1$ for an independent $B'\in\Pi$ adds
at least one. In the first case only a scalar matrix takes every
symmetric matrix to a symmetric matrix by left multiplication. In
the second case the last row of $X_1$ is arbitrary and the first
two rows consist of a symmetric block of order two followed by a
zero column. Varying the last row forces the last column of $B'$ to
vanish, and testing the symmetric block forces $B'$ to be a multiple
of $B$ if no condition is added. The dimension for $\rho=7$ is
therefore at most $18+2+(18-7)-1+1=31$.

For fixed $c$, the projective space of relations is
$\paP^{\delta-1}$. Combining the estimates gives
$36-k+\delta-1\le32$, or $k\ge\delta+3$.
Only the type with $\rho=3$ and $a+b-5\rho=-3$ can attain dimension
$32$. It is
\[
            X_0=I,\qquad Y_0=\lambda I,\qquad\lambda\ne0 .
\]
Here $\im H_0$ consists of the skew-symmetric matrices, so $X_1,Y_1$
are scalar as well. The two rows of scalar coefficients are independent.
Otherwise the six images of the $c_i$ under $H_0$ would span at most
one dimension. Hence after a change of bases every solution has the form
\[
 \binom{a_i}{b_i}= (M\otimes I_3)\binom{v_i}{v_{i+1}},\qquad
                   M\in\paGL_2,\quad v_0,\ldots,v_6\in\C^3.
\]
In fact, write $H_jc_i=K(\ell_j(a_i,b_i))$, where $\ell_j$ is a
scalar linear combination of the two vectors. Set
$v_i=-\ell_1(a_i,b_i)$ and $v_{i+1}=\ell_0(a_i,b_i)$. The consistency
of the two prescriptions for $v_{i+1}$ is precisely the relation
$H_0c_i+H_1c_{i+1}=0$.

Allow the left and right changes of bases, the change of binary
variables, $M$ and the seven vectors to vary. The resulting incidence
has irreducible closure. Its dimension is at most $32$, since the
parameters always give a projective row relation. If $k=\delta+3$,
the relations over the dense open subset of $Z$ where $\delta$ is
constant form a projective bundle with irreducible total space of
dimension $32$. Every other stratum has dimension at most $31$.
Thus the two closures coincide, and we can test general properties
on this parametrized family.

For this purpose take the following specialization modulo $1009$.
\[
 M=\begin{pmatrix}786&418\\103&190\end{pmatrix},\qquad
 (v_0,\ldots,v_6)=
 \begin{pmatrix}
 305&950&841&124&705&948&807\\
 6&690&987&118&824&530&126\\
 93&66&45&103&839&535&684
 \end{pmatrix}.
\]
Row reduction gives $\rank c=6$ and $\rank M_c=35$. Hence the
general defect is one, and a nonzero minor of order $35$ selects a
kernel basis. Use \eqref{pa:sampleplane} with $m=10$, $l=d-2$ and
the minors of $L$ of order $h=10-d$. For $d=3,4,5$ the dimensions
$N$ of the spaces of forms of degree $h$ are $1,7,21$, respectively.
The evaluation determinants specified above are $225,474,680$,
respectively, modulo $1009$. The minors span all these forms. Thus
$q\ge d-2$, whereas \eqref{pa:dimension} gives $q\le d-3$ in the
equality case. This proves the stronger estimate.
\end{proof}

\subsection{Excluding components that dominate the moment parameters}

\begin{lemma}\label{pa:dominant}
The component containing the chosen real open set satisfies $k>0$.
\end{lemma}
\begin{proof}
Suppose $k=0$. For this proof we use the cyclic chart without imposing
$\det D\not\equiv0$. The coordinate correspondence of
Lemma~\ref{pa:iso} needs no such restriction. The condition
$\rank C_T=35$ still excludes $D=0$. Indeed, in that case
\eqref{pa:T} is an outer product over the quotient algebra. Applying
any linear functional on the algebra to the product of two elements
gives a flat pairing, leaving eight independent pairings where there
can be only one.

For general $c$ we have $\delta=0$ by Lemma~\ref{pa:defect}, so
$\paP(\ker M_c)=\paP^8$. For $2\le d\le8$ put
\[
       Z_d=\{[D]\in\paP^8:\rank U\le9-d\}.
\]
A projective $d$-plane disjoint from $Z_d$ would give $q\ge d+1$,
contradicting \eqref{pa:dimension}. We use the specialization
\begin{equation}\label{pa:cstar}
 c_*=\begin{pmatrix}
 789&418&564&128&448&518\\
 621&299&735&603&685&435\\
 867&311&105&358&438&89\\
 167&920&543&225&355&12\\
 761&824&767&861&680&977\\
 441&725&455&341&833&380
 \end{pmatrix}\pmod {1009}.
\end{equation}
Here $c_*$ has rank six and $M_{c_*}$ has rank $36$.
The table gives the evaluation determinants for \eqref{pa:sampleplane}
with $m=9$. In each row we use the indicated minors of order
$10-d$, with degree $h$ and evaluation matrix of order $N$.
\begin{center}\small
\begin{tabular}{rrrrrrl}
\toprule
$d$ & $l-1$ & $10-d$ & $h$ & $N$ & $\det\bmod 1009$ & Rows of the minors\\
\midrule
2 & 2 & 8 & 9 & 55 & 470 & seven of $L$, one of $C$\\
3 & 3 & 7 & 7 & 120 & 834 & all from $L$\\
4 & 4 & 6 & 6 & 210 & 257 & all from $L$\\
5 & 5 & 5 & 5 & 252 & 471 & all from $L$\\
6 & 8 & 4 & 4 & 460 & 308 & all from $L$\\
7 & 7 & 3 & 3 & 120 & 43 & all from $L$\\
8 & 8 & 2 & 2 & 45 & 98 & all from $L$\\
\bottomrule
\end{tabular}
\end{center}
Except for $d=6$, $N$ equals the number of monomials of degree $h$
in $l$ variables. The minors therefore have no common projective zero
on the indicated plane. In particular $Z_8$ is empty, which also
excludes rank zero.

\runin{The surface of rank three}

Consider polynomial matrices $P$ of order three and degree at most
two subject to
\[
    u=P\alpha,\quad v=P^\top\beta,\qquad
    [t^{-j}]u=[t^{-j}]v=0\quad(1\le j\le4).
\]
At $c_*$ these $24$ conditions are independent. In the kernel basis
of the three-dimensional solution space $N$, the point $P_0$ with
coordinates $(858,642,515)$ has $\det P_0(0)=74$ modulo $1009$.
Thus for general $c$ we have $\dim N=3$, with $P(0)$ invertible for
general $P\in N$. Take $D=\paAdj P$. The identities
\[
        XD=P^\top K(u),\qquad DY=K(v)P^\top
\]
and $\deg P\le2$ give \eqref{pa:moment}. Also
$\paCof D=\det(P)P^\top$. Expanding $S$ in \eqref{pa:U} by
$K(a)K(b)=ba^\top-a^\top b I$ gives
\[
 \begin{aligned}
 S&=v u^\top-v u_+^\top-v_+u^\top+\gamma(t)P^\top\\
  &=v_-u_-^\top-v_+u_+^\top+\gamma(t)P^\top
 \end{aligned}
\]
for a scalar Laurent polynomial $\gamma$. The first term in the
second line has degree at most $-10$ and the second has no negative
powers. Thus the row space of $U$ lies in the span of the three
coefficient matrices of $P^\top$.

Temporarily let $p,q$ denote nonzero vector polynomials of degree at
most one such that the first five negative coefficients of
$q^\top\alpha$ and $p^\top\beta$ vanish. In each case there are only
five homogeneous equations in six unknowns. Then $p q^\top\in N$
and its adjugate is zero. At $c_*$, if $P_1,P_2,P_3$ are the kernel
basis vectors, the six coefficient vectors of
$\paAdj(P_i+P_j)$ for $1\le i\le j\le3$ have rank five. The
coordinates of $\paAdj:N\to\ker M_c$ are quadrics through the common
point $[pq^\top]$. Since the space of such quadrics has dimension
five, they span it for general $c$. After a choice of coordinates
the projective image has parametrization
\[
             [x^2:xy:y^2:xz:yz:0:0:0:0] .
\]
The first five coordinates $(a,b,c',d',e')$ satisfy the minors of
order two of
$\left(\begin{smallmatrix}a&b&d'\\b&c'&e'\end{smallmatrix}\right)$.
Conversely, if the first three coordinates do not all vanish, the
ratios recover the parameters. Their simultaneous vanishing gives
the line obtained by taking limits at $[0:0:1]$. Thus these quadrics
and the last four linear coordinates cut out the surface set-theoretically.

The degree-four part of its coordinate ring has dimension
$\sum_{i=0}^4(9-i)=35$. Indeed, for each exponent $i$ of $z$, every
monomial of degree $8-i$ in $x,y$ occurs. The $460$ independent
quartics in the table therefore span all $\binom{12}{4}-35=460$
quartics vanishing on the surface. These quartics already cut out
the surface, since one can multiply the lower-degree equations by
monomials to reach degree four. It follows that $Z_6$ is precisely
this surface. Its codimension is six, so we need a tangent space
argument.

At a general point of the surface, $r=3$ (this holds at
$D=\paAdj P_0$ above). Put $I=\im U$ and $F=I^\perp/I$, so
$\dim F=12$. With $c$ fixed, consider the bilinear map
\[
  \Phi(n,b)=(\partial_n U)b\bmod I,\qquad
               n\in\ker M_c,\quad b\in\ker U .
\]
Differentiating the isotropy identity gives
$(\partial_n U)b\in I^\perp$. The coefficient of $\lambda^2$ in the
self-pairing of $U(D+\lambda n)b$ shows that every $\Phi(n,b)$
lies on the null cone of $F$.

At $c_*$ and $D=\paAdj P_0$, use the kernel bases above and take
\[
 n=(272,310,41,75,16,176,820,655,920)^\top,\qquad
 b=(508,612,979,736,637,548)^\top .
\]
Let $Z_0$ have as columns the basis of $\ker U^\top$, so $Z_0^\top$
represents the quotient by $I$. The differential in these coordinates is
\[
 (n',b')\longmapsto Z_0^\top\big((\partial_{n'}U)b+
                                      (\partial_nU)b'\big).
\]
The top eleven rows, with the first six $n'$-columns and the first
five $b'$-columns, have determinant $343$ modulo $1009$. Thus the
Jacobian has rank at least eleven at a general point of this family.
This is the dimension of the irreducible null cone of the nondegenerate
space $F$, so the image of $\Phi$ is dense in that cone.

For $z$ satisfying \eqref{pa:z}, write $z$ also for its class in $F$.
The six differentials of the orthogonality equations corresponding to
$b'\in\ker U$ are $n'\mapsto[z,\Phi(n',b')]$. If $z=\Phi(n,b)$
with $b\ne0$, the differential for $b'=b$ vanishes identically by
polarization in $n$. Rank drop is a closed condition. Density therefore
makes the six differentials dependent for every admissible $z$.
They vanish on variations of $[z]$ itself, since $Ub'=0$. Thus at
fixed $c$ the nine orthogonality equations cannot have independent
differentials.

For $d=6$, \eqref{pa:dimension} requires $q\le6$, so the image in
$D$-space is dense in the affine cone over the irreducible surface.
The differential calculation therefore applies at a general point.
If a smooth component dominated $c$-space, its projection would have
surjective differential at a general point in characteristic zero.
The tangent space with $c$ fixed would have dimension $64-36=28$.
But $D$ contributes nine tangent parameters, the free coefficients
contribute twelve and $[z]$ contributes sixteen on the smooth quadric
in $\paP^{17}$. The differentials of the nine orthogonality equations
impose at most eight conditions. Lemma~\ref{pa:iso} gives tangent
dimension at least $9+12+16-8=29$, a contradiction.

\runin{The divisor of rank eight}

For general $c$, use nine linear coordinates on $\ker M_c$. If $d=1$,
\eqref{pa:dimension} gives $q\le1$. The determinant of $L$ is a
nonzero form of degree nine by the specialization below. Hence $q=1$,
and the equation of any such divisor divides every maximal minor of $U$.

At $c_*$ use the line whose vector of kernel coordinates is
\[
 (1,q)\begin{pmatrix}
 783&964&266&209&799&835&519&150&840\\
 517&154&137&414&695&407&849&8&429
 \end{pmatrix},
\]
where $q$ temporarily denotes the affine coordinate. On this line
$\det L$ reduces modulo $1009$ to
\[
 \begin{split}
 -198(q-294)^2\,(&q^7-185q^6-312q^5-231q^4\\
                 &-283q^3-481q^2+385q+269).
 \end{split}
\]
The septic factor $H$ is irreducible. Indeed, reduction of powers
modulo $H$ gives $q^{1009^7}\equiv q$ and
$\gcd(H,q^{1009}-q)=1$, which suffices since seven is prime.
At $q=294$, row reduction gives $\rank L=7$ but $\rank U=9$.
Thus on the line the only possible nonconstant common factor of the
maximal minors is the septic, with multiplicity one.

To justify specialization, localize $\mathbb Z[c]$ at the pivot
minors used for the kernel basis of \eqref{pa:moment} and then at
the sample point modulo $1009$. The result is a unique factorization
domain with fraction field $\mathbb Q(c)$. By Gauss's lemma a common
factor over the fraction field can be chosen homogeneous and
primitive, dividing each minor over this ring. Since $\det L$ still
has degree nine on the line, every factor retains its degree and
has nonzero leading coefficient there.

Over $\mathbb Q(c)$ there is consequently at most one irreducible
common factor, of degree seven and multiplicity one. This factor may
split over $\C$. The geometric divisors dominating $c$-space form a
single orbit under the action of
$\operatorname{Gal}(\overline{\mathbb Q}/\mathbb Q)$ on the coefficients. Indeed, clearing
denominators and taking the primitive part in the $D$-variables gives
an irreducible polynomial in $\mathbb Q[c,D]$. Its absolutely
irreducible factors form a single orbit, since otherwise the product
over a proper orbit, normalized to have leading coefficient one,
would descend to $\mathbb Q$. Conversely, a geometric common factor
dominating $c$-space gives a common factor over $\mathbb Q$ by taking
the product over its conjugates.

These divisors are in the total space of $(c,D)$, using the nine
kernel coordinates of $D$ over general $c$. The section for $d=2$
shows that $\rank U\le7$ has codimension at least three in a general
fiber, so it cannot contain such a divisor. At a general point of
each divisor, $I=\im U$ has dimension eight and $I^\perp/I$ is a
nondegenerate plane. The null cone of this plane consists of two
lines. Thus $[z]$ in \eqref{pa:z} lies in the union of two copies of
$\paP^8$ meeting in $\paP I$. Their intersection is one dimension
too small to supply the required parameters.

In the local discrete valuation ring at the generic point of the
divisor, let $\pi$ be a uniformizer. Eight columns remain independent
over the residue field. Use a unit minor of order eight to subtract
a linear combination of these columns from the ninth, so that the
latter vanishes in the eight pivot positions. Divide it by the largest
common power of $\pi$ in its entries. The resulting nine columns are
independent in the residue field. They span a totally isotropic space
containing $I$, defined over the function field of the divisor, which
is the limit of the column space on the full rank locus.

Every $[z]$ in the projectivization of this space is a limit from
the full rank locus. At a point of the coordinate chart, its closure
would give local dimension at least $65$, contrary to smoothness of
dimension $64$. The other isotropic line in $I^\perp/I$ is also
defined over the function field, since a binary quadratic with one
rational isotropic line splits there.

Over a dense open subset of the divisor the second projective space
therefore gives a projective bundle. Including the twelve free
parameters gives an irreducible family of dimension
$(36+9-1)+8+12=64$. Any smooth component of dimension $64$ dominating
that divisor must coincide in the chart with the closure of this
family. The first choice is intrinsic as the limit of full rank
column spaces. Hence conjugation of the constants preserves the
distinction between the two choices.

\runin{The component through the real point}

Take distinct $t_i$, matrices $M_i\in\paGL_2$ for $0\le i\le7$,
and $P,R\in\paGL_5$. Put
\[
 V(t)=\begin{pmatrix}1&0\\t&0\\0&1\\0&t\\0&t^2\end{pmatrix},\qquad
 F_i=PV(t_i)M_i V(t_i)^\top R^\top,\qquad
 g_i=\frac{-7!}{\det M_i\prod_{j\ne i}(t_i-t_j)} .
\]
Use the eight matrices $F_i$, read in row order, as the rows of $T$
and take $G=\diag(g_i)$. By Cauchy--Binet, each minor of order two
of $F_i$, divided by $\det M_i$, is the value at $t_i$ of a polynomial
of degree at most six, since the minors of $V(t)$ have degree at most
three. Lagrange interpolation gives flatness. The closure $\mathcal Z$
of this family of $Q$ is irreducible, defined over $\mathbb Q$ and
invariant under changes of row and column bases.

Take $t_i=i$, $P=R=I$, and the following $M_i$ in order, writing
their entries by rows.
\[
 \begin{array}{c|rrrrrrrr}
 i&0&1&2&3&4&5&6&7\\ \hline
 (M_i)_{11}&1&9&6&2&5&1&6&9\\
 (M_i)_{12}&3&8&2&2&4&2&7&5\\
 (M_i)_{21}&7&6&0&1&7&8&3&3\\
 (M_i)_{22}&2&7&9&5&8&3&2&4
 \end{array}
\]
For the differential
of the parametrization use
\[
 \begin{aligned}
 \dot Q&=\dot T^\top GT+T^\top G\dot T+T^\top\dot G T,\\
 \dot g_i/g_i&=-\tr(M_i^{-1}\dot M_i)
              -\sum_{j\ne i}\frac{\dot t_i-\dot t_j}{t_i-t_j}.
 \end{aligned}
\]
Taking the $90$ coordinate directions in $P,R,(M_i),(t_i)$ and
reducing modulo $1009$ gives
\[
 (\rank T,\rank L_T,\rank C_T,\rank dQ)=(8,100,35,72).
\]
Here $\rank L_T=100$ gives smoothness for fixed $G$ and dimension
$200-100=100$. Passing to $Q$ removes the $28$ dimensions of the
orthogonal group. Thus $\mathcal Z$ is an entire component of the flat
rank-eight locus before imposing $Tw=0$.

There are $100$ minors of order three of $\sum_i z_iF_i$. Multiply
each by the $36$ monomials of degree two. At the same specialization
the matrix of quintic coefficients has rank $784$ modulo $1009$.
For clarity, the row for index sets $A,B$ of size three and monomial
$z_jz_k$ is the coefficient vector of
\[
 z_jz_k\sum_{\pi\in\mathfrak S_3}\operatorname{sgn}(\pi)
       \prod_{\nu=1}^3
       \left(\sum_{i=0}^7 z_i(F_i)_{A_\nu B_{\pi(\nu)}}\right).
\]
The eight pure fifth powers are absent because each $F_i$ has rank
two. Deleting their columns leaves a $3600\times784$ matrix $W_5$
with $\det(W_5^\top W_5)\equiv-6\pmod{1009}$. Thus the row space
is the full span of the mixed quintic monomials. In particular the monomials
$z_i^4z_j$ for $i\ne j$
show that the projective scheme of directions of rank at most two
consists of the eight reduced coordinate points. At a general point
of $\mathcal Z$ the corresponding eight directions, identified with
vectors by $G^{-1}$, are pairwise $G$-orthogonal and form a basis.
They extend locally, for instance by taking a local section of the
parametrization where its differential has full rank.

To impose $Tw=0$, keep $t_i,M_i$ and use the following changes of
bases modulo $1009$.
\[
 \begin{aligned}
 P&=\begin{pmatrix}
 135&606&405&130&876\\
 129&718&936&761&372\\
 804&28&552&956&147\\
 503&489&71&988&515\\
 595&149&547&627&447
 \end{pmatrix},
 &R&=\begin{pmatrix}
 49&185&917&144&733\\
 527&219&11&1&2\\
 277&249&824&136&487\\
 863&676&846&206&992\\
 139&463&554&311&356
 \end{pmatrix}.
 \end{aligned}
\]
For this $P$ the eight equations $(F_i)_{12}=(F_i)_{21}$, with
indices starting at one, have rank eight in the ten entries of the
first two rows of $R$. Thus the specialization lifts to characteristic
zero while preserving the relation. Both $S_0$ and the cyclic basis
matrix $B=(e_0,Me_0,\ldots,M^7e_0)$ are invertible. The polynomial
\[
 f=t^8+77t^7-110t^6+336t^5+301t^4-174t^3+184t^2-373t+311
 \pmod{1009}
\]
is relatively prime to its derivative. The ranks of $L_T,C_T$ remain
$100,35$.

For fixed $G$ the differential of flatness together with $Tw=0$
has rank $108$. Its rows on $\dot T$ are given by
$\tr(\dot T^\top GTH)$ for the rectangle basis $H$ of $\ker\mu$,
and the eight entries of $\dot T w$. On their common kernel the
differential of $c$ has rank $36$. Explicitly, let $V_0$ consist of
the last six columns of $S_0$ and let $\eta$ be the last row of
$B^{-1}$. The coefficient of $t^7$ in a remainder gives
$c_j^\top=\eta M^jV_0$ for $0\le j\le5$, using $c_j$ for the
transpose of row $j$. The rows of the differential are obtained from
\[
 \begin{aligned}
 \dot M&=(\dot S_1-M\dot S_0)S_0^{-1},\qquad
 \dot\eta=-\eta\dot B B^{-1},\\
 \dot c_j^\top&=\dot\eta M^jV_0+\eta M^j\dot V_0+
       \sum_{u=0}^{j-1}\eta M^u\dot M M^{j-1-u}V_0 .
 \end{aligned}
\]
These ranks give a smooth component dominating $c$-space inside
$\mathcal Z$, since the point is smooth even before imposing the
relation. By uniqueness over each divisor and transitivity of
the Galois action, every such component lies in $\mathcal Z$.

The original point thus lies in $\mathcal Z$. It is smooth on the
unrestricted rank-eight locus, so $\mathcal Z$ is the unique component
of that locus through the point. Take a general real point in this
smooth neighborhood, now without fixing the relation. The strict sign
conditions persist there. Complex conjugation permutes the eight rank-two directions.
A nonreal direction is orthogonal to its conjugate, contradicting
the strict inequality in Lemma~\ref{cv:sign}. If all eight are real,
that lemma makes the orthogonal basis negative, so $G$ is negative
definite. This also contradicts Proposition~\ref{int:normal}.
\end{proof}

\subsection{Excluding cofactor ranks at most three}
\begin{lemma}\label{pa:low}
At a general point of the chosen component we have $s\ge4$.
\end{lemma}
\begin{proof}
We first treat the case in which all the values of $D$ belong, after
normalization, to an algebra generated by a single matrix. This disposes of
$s\le2$ and will also be used when $s=3$.

\runin{The algebra generated by one matrix}
Choose $t_*$ with $D(t_*)$ invertible and normalize $D(t_*)=I$ by the changes
of bases in Lemma~\ref{pa:iso}.
If $s\le2$, all the inverses $D(t)^{-1}$, where defined, lie in a space
$\spanv(I,J)$. It follows that $D(t)$ takes values in $\mathcal A=\C[J]$. In
dimension one we take $J=0$. The following argument also applies when $s=3$
and $D$ takes values in a three-dimensional algebra generated by one matrix.
Write $m_J$ for the degree of the minimal polynomial of $J$ and put
\[
 D(t)=\sum_{i=0}^{m_J-1}p_i(t)J^i,\qquad
 F_j(\xi)=\sum_{i=0}^{m_J-1}\bigl(\xi^\top a(t^jp_i)\bigr)(J^\top)^i,\qquad j=0,1.
\]
Pairing the symmetry relation for each column alternately with $\xi$ and $\eta$ gives
\[
 F_j(\xi)\eta=F_j(\eta)\xi\qquad\text{for all }\xi,\eta.
\]
These identities, together with their counterparts for $b,J$ in place of
$a,J^\top$, are equivalent to \eqref{pa:moment}.

Choose $\eta$ with $\dim\mathcal A^\top\eta=m_J$. If $m_J=1$, the image of the
scalar matrix $F_j(\eta)$ lies in the line $\mathcal A^\top\eta$. Thus
$F_j(\eta)=0$ and $F_j$ vanishes identically. The same holds on the other
side, contradicting the invertibility of $c$.

If $m_J=2$, an affine change of $J$ makes it either a rank-one projection or a
nonzero square-zero matrix of rank one. In the former case take $\eta$ with
both eigencomponents nonzero, and in the latter take $J^\top\eta\ne0$. For
every $\xi$ the identity $F_j(\xi)\eta'=F_j(\eta')\xi$ puts the image of
$F_j(\xi)$ in $\mathcal A^\top\xi$. For general $\xi$ the only matrices in
$\mathcal A^\top$ with this property are multiples of $J^\top$. Indeed, in the
projection case the plane $\mathcal A^\top\xi$ does not contain the
two-dimensional eigenspace, and in the square-zero case every element with
nonzero constant term is invertible. The constant term of $F_j(\xi)$ therefore
vanishes identically. Applying this on both sides gives $a(p_0)=b(p_0)=0$.
Since $p_0(t_*)=1$, this again contradicts invertibility of $c$.

Suppose $m_J=3$. Both $J$ and $J^\top$ admit cyclic vectors. For a cyclic
vector $\eta$ of $J^\top$, the map $\mathcal A^\top\to\C^3$, $Z\mapsto Z\eta$,
is an isomorphism. Under this identification $\xi\mapsto F_j(\xi)$ is a module
homomorphism determined by $F_j(\eta)$. Indeed, if $\xi=P(J^\top)\eta$, then
\[
 F_j(\xi)\eta=F_j(\eta)P(J^\top)\eta,\qquad
 F_j(\xi)=P(J^\top)F_j(\eta).
\]
The same argument applies to $J$. Thus the two pairs of maps together involve
at most twelve parameters.

Equip $\mathcal A^*$ with the dual of the multiplication action and consider
\[
 \Theta:(\mathcal A^*)^2\longrightarrow\C[t]_{\le5},\qquad
 (\nu_0,\nu_1)\longmapsto \nu_0(D(t))+t\nu_1(D(t)).
\]
Composing $\Theta$ with $(a,b)$ gives on each side the sum of the duals of the
two module homomorphisms just described. Here we identify $P(J^\top)$ and
$P(J)$ with the same element of the abstract algebra. Since $(a,b)$ is
invertible, $\ker\Theta$ is invariant under the dual action of $J$.

A nonzero kernel would contain an eigenvector. The algebra $\mathcal A$ is the
quotient of a univariate polynomial ring by the cubic minimal polynomial. For
each eigenvalue $\lambda$, the corresponding eigenspace in $\mathcal A^*$ is
spanned by evaluation at $\lambda$. We would therefore have
\[
 (d_0+d_1t)\sum_i\lambda^i p_i(t)=0
\]
for constants $d_0,d_1$ not both zero. The second factor takes the value one
at $t_*$. This contradiction proves that $\Theta$ is an isomorphism. Hence the
six polynomials $p_i,tp_i$ are independent, so the twelve parameters above
determine all of $c$.

We return to $s\le2$ and count the parameters of $D$. Since $\deg\det D\le12$,
we may choose $t_*$ from thirteen fixed values. Undoing the normalization
costs nine parameters. The two-dimensional spaces of matrices containing $I$
form a seven-dimensional family, parametrized by lines in the quotient of the
nine-dimensional matrix space by $\C I$. Choose a representative $J$ on each
chart.

Homogenize $D$ to degree four. The projective class of its inverse has a
representative $pI+qJ$, where $p,q$ are relatively prime binary forms of the
same degree $l$. As $J$ has a cyclic vector, every nonzero linear combination
of $I,J$ has rank at least two. Thus the entries of $\paAdj(pI+qJ)$ have no
common factor. Unique factorization gives, for the normalized matrix,
\[
 D=H\,\paAdj(pI+qJ),\qquad \deg H=4-2l .
\]
The pair $[p:q]$ contributes at most $2l+1$ parameters and $H$ at most $5-2l$.
This bounds the dimension of the family of $D$ by $9+7+6=22$ and that of
$(c,D)$ by $34$, contrary to \eqref{pa:dimension}.

It remains to exclude $s=3$. Now $\dim\{(D,c)\}\ge39$, with equality possible
only for $r=3$. By Lemma~\ref{pa:primitive} the entries of $D$ are relatively
prime. Removing any common factor of the entries of its adjugate, write
\[
 \paAdj D=\zeta P,\qquad \paAdj P=gD,\qquad
 P=\sum_{i=1}^3p_iR_i,\quad N=\spanv(R_1,R_2,R_3).
\]
The entries of $P$ are relatively prime as well, and the second identity
follows by unique factorization. The $R_i$ form a basis for the coefficient
space of $P$. The $p_i$ are independent binary forms of degree $l\ge2$, and
$\deg g=2l-4$.

\runin{Adjugates of quadratic matrices}
If $l=2$, we may absorb a constant and write $D=\paAdj P$, where
$P=P_0+tP_1+t^2P_2$ has independent coefficients. At every point $\rank
P\ge2$, since otherwise all the entries of $D$ would vanish there.

Set $u_j=[t^{-j-1}]P\alpha$ and $v_j=[t^{-j-1}]P^\top\beta$ for $0\le j\le3$.
The adjugate identity used above transforms \eqref{pa:moment} into
\[
 \sum_{i=0}^2K(u_{i+j})P_i=0,\qquad
 \sum_{i=0}^2K(v_{i+j})P_i^\top=0,\qquad j=0,1.
\]
The map from $a$ to $(u_0,\ldots,u_3)$ is surjective. Its dual is
multiplication of three-component polynomial vectors by $P^\top$, which is
injective since $\det P\not\equiv0$. The same holds for $b$. If the two
systems have solution spaces of dimensions $e_1,e_2$, the choice of $c$ for
fixed $P$ thus requires at most $12+e_1+e_2$ parameters.

The locus on which all the $u_j,v_j$ vanish is a vector bundle of rank twelve
over the open set of generically invertible quadratic matrices. It is
irreducible of dimension $39$. To see that it dominates the space of $c$, take
$c=c_*$ in \eqref{pa:cstar}. In the $24\times27$ matrix of the map
\[
 (P_0,P_1,P_2)\longmapsto (u_0,\ldots,u_3,v_0,\ldots,v_3),
\]
with each $P_i$ read in row order, the first $24$ columns have determinant
$993$ modulo $1009$. Setting the last three entries of the unknown vector to
$(1,0,0)$ gives a kernel element with $\det P(0)=453$ modulo $1009$. Thus for
general $c$ the kernel has dimension three and contains a matrix with $P(0)$
invertible. By Lemma~\ref{pa:dominant} the chosen component does not dominate
the space of $c$. Hence imposing $c\in Z$ on this locus leaves dimension at
most $38$.

We may now assume $e_1\ge e_2$ and $e_1>0$, after interchanging the two sides.
We first show that $e_1,e_2\le4$. In the first system, a linear change of the
binary variables makes $P_2$ invertible without affecting the dimension of the
solution space. Indeed, regard $u$ as a vector-valued functional on binary
cubics, with values $u_j$ on the monomials ordered by the exponent of the
second variable. The equations multiply the quadratic by a linear form, then
contract with $u$ and alternate. Simultaneous changes of bases in these
degrees therefore induce isomorphisms of the solution spaces.

The equation for $j=1$ now determines $u_3$. Put
$N_0=\spanv(P_0^\top,P_1^\top,P_2^\top)$. The equation for $j=0$ is the
symmetry condition
\[
 F(\xi)=\sum_i(\xi^\top u_i)P_i^\top,\qquad
 F(\xi)\eta=F(\eta)\xi .
\]
Choose $\eta$ with $\dim N_0\eta\ge2$. Such an $\eta$ exists since $N_0$
contains an invertible matrix and another matrix independent of it. There are
at most three parameters for $F(\eta)$. If $F(\eta)=0$, then every $F(\xi)$
belongs to the subspace of $N_0$ annihilating $\eta$, of dimension at most
one. Thus $F(\xi)=\lambda(\xi)R$ for a fixed matrix $R$. For a nonzero
solution the symmetry condition forces $R$ to have rank one and its row factor
to be proportional to $\lambda$. This leaves at most one more parameter. The
bound on the second side follows by transposition.

Stratify the space of $P$ by $(e_1,e_2)$. On a stratum with $e_1>0$, adjoining
an arbitrary nonzero solution $u$ of the first system adds exactly $e_1$ to
the dimension, even if the original moments gave the zero solution. Let $q'$
be the number of independent conditions on each column of $P$ for fixed $u$.
Then $6-q'$ is the dimension of the solution space of
\[
 \lambda\times u_i+\mu\times u_{i+1}=0,\qquad 0\le i\le2.
\]
The dimension of the family of $(P,u)$ is at most that of the corresponding
family of $u$ plus $27-3q'$.

If the four $u_i$ span a three-dimensional space, then $q'=6$. Indeed,
independent $\lambda,\mu$ would put every $u_i$ in their span. A dependent
pair, not both zero, would give a first-order recurrence putting every $u_i$
in the span of an initial vector and a fixed direction. Both conclusions are
impossible. The dimension in this case is at most $12+9=21$.

If the $u_i$ span a plane, take it to be the first two coordinate directions.
The conditions on the third coordinates of $\lambda,\mu$ have rank two, since
otherwise the $u_i$ would form a geometric progression. The rank of the
conditions on the first two coordinates is the dimension of the span of the
three pairs $(u_i,u_{i+1})$. If these pairs are independent, then $q'=5$ and
the bound is $2(3+4-2)+12=22$. If the $u_i$ span a line, write $u_i=c_i'v$.
When the triples $(c_0',c_1',c_2')$ and $(c_1',c_2',c_3')$ are independent, we
have $q'=4$ and the bound is $6+15=21$.

The remaining sequences are geometric or satisfy a homogeneous recurrence of
order two. As a vector-valued functional on binary cubics, $u$ annihilates all
linear multiples of some nonzero quadratic. If the quadratic has distinct
roots, $u$ is a vector linear combination of the two evaluations. Linear forms
separating the roots then give $K(v)P(\tau)=0$ for each nonzero vector
coefficient $v$ at the corresponding root $\tau$, contradicting $\rank
P(\tau)\ge2$. In the double-root case, move the root to zero. Then
$u=(v,w',0,0)$ and
\[
 K(w')P_0=0,\qquad K(v)P_0+K(w')P_1=0,
\]
so $v=w'=0$. This includes evaluation at a single point. Thus $(P,u)$ varies
in dimension at most $22$. Adding $e_2\le4$ and the twelve parameters for
recovering the two sets of moments gives
\[
 \dim\{(D,c)\}\le22+4+12=38.
\]

\runin{The plane of inverse matrices}
Assume henceforth that $l\ge3$. Write $b_*=\dim\spanv\{\paAdj R:R\in N\}$.
Equivalently, $b_*$ is the dimension of the space of quadrics spanned by the
minors of order two on $\paP N$.

For fixed $D$ let $h_1,h_2$ be the dimensions of the solution spaces of
\eqref{pa:moment} in $a$ and $b$, respectively. Each system has a square
matrix of order eighteen, so we can compute its nullity using the transpose.
Pair the first two matrix equations with $X_0,X_1$ and collect the
coefficients of each $a_j$. The result is the condition
\[
 D(t)X(t)^\top\ \text{is symmetric},\qquad X(t)=X_0+tX_1 .
\]
Equivalently, $P(t)X(t)$ is symmetric. For the other system replace $P$ by
$P^\top$. This formulation removes all common scalar factors.

Put
\[
 \begin{aligned}
 \kappa_1&=\dim\{X:ZX\text{ is symmetric for every }Z\in N\},\\
 \kappa_2&=\dim\{X:Z^\top X\text{ is symmetric for every }Z\in N\}.
 \end{aligned}
\]
If the $p_i$ have no linear syzygy, then $h_j=2\kappa_j$. Since $l\ge3$, there
is at most one independent linear syzygy. Indeed, the cross product of two
rows of linear forms would give a projective representative of degree at most
two if it were nonzero. If it vanished, the rows would be proportional over
the function field. As no row has a common linear factor, the proportionality
would be constant.

Write a linear syzygy, if present, as $s_0\lambda+s_1\mu$ for independent
$\lambda,\mu\in N^*$ and homogeneous variables $s_0,s_1$. With
$\operatorname{alt} B=B-B^\top$, any solution of the first system must satisfy
\[
 \operatorname{alt}(Z X_0)=\lambda(Z)K,\qquad
 \operatorname{alt}(Z X_1)=\mu(Z)K\quad(Z\in N)
\]
for a single alternating matrix $K$ of order three. Thus $h_j\le2\kappa_j+3$
on either side. If $N$ contains two independent rank-one matrices, at least
one lies outside $\ker\lambda\cap\ker\mu$. For that matrix $Z$, the space of
alternating parts of $ZX$ has dimension at most two. The bound therefore
improves to $2\kappa_j+2$ on both sides.

Suppose first that $b_*\le3$. By left and right changes of bases we may assume
$I\in N$. Expanding $(I+tZ)^{-1}$ at $t=0$ shows that the linear span of the
inverses contains $N$. It therefore equals $N$ and contains $Z^2$ for every
$Z\in N$. If $N$ contains a cyclic matrix $J$, then $N=\C[J]$. Otherwise, by
the Jordan forms of matrices of order three, every nonscalar matrix in $N$
differs from a scalar matrix by a matrix of rank one. Projection from $I$ thus
maps the rank-one points onto the whole line $\paP(N/\C I)$. The quadratic
minors have infinitely many common zeros on the plane, so they have a common
factor. Since at least three of them are independent, this factor must contain
a linear factor.

Consider $N=\C[J]$ first. Normalizing by $D(t_*)$ preserves the algebra, since
multiplication by any unit maps the algebra onto itself. The argument at the
beginning of the proof therefore bounds the dimension of the choices of $c$ by
twelve. The dimension of the choices of $D$ is at most
\[
 9+6+12=27 .
\]
The middle term counts the nine parameters of $J$ modulo the three-dimensional
choice of a cyclic generator within the same algebra. The last term counts
three quartics with their values at $t_*$ prescribed by $D(t_*)=I$. A repeated
eigenvalue of $J$ lowers the bound by at least one. Indeed, the discriminant
then vanishes and all cyclic generators of the algebra still have a repeated
eigenvalue.

Only the general simultaneously diagonalizable family remains. Including $c$,
this family is irreducible. Before the changes of bases we may take
$D=\diag(p_1,p_2,p_3)$ with the six polynomials $p_i,tp_i$ independent. By
\eqref{pa:moment} both $a(p_i)$ and $a(tp_i)$ are multiples of the $i$th
coordinate vector, and likewise for $b$. These twelve scalars can be chosen
freely subject to the open condition that $c$ be invertible. The diagonal
specialization in Appendix~\ref{app:data} has $\rank U=8$. It follows that the
subfamily with $\rank U=3$ has dimension less than $39$, excluding equality.

We next consider a plane containing a line of rank-one points. Since two
rank-one matrices on such a line share a factor, after transposing if
necessary and normalizing we have
\[
 N=\C I+\{u v^\top:v\in V\},\qquad \dim V=2 .
\]
In the original coordinates the line costs $2+2$ parameters. Completing it to
a plane amounts to choosing a projective point in the quotient of the
nine-dimensional matrix space by a two-dimensional subspace, adding six
parameters. The total is at most ten. The formula
\[
 (pI+uv^\top)^{-1}\ \sim\ (p+v^\top u)I-uv^\top
\]
makes inversion projectively linear on the plane. In particular $b_*=3$. For a
fixed original plane, $D$ takes values in a fixed three-dimensional subspace
and contributes at most fifteen parameters.

The space of symmetric matrices $X$ with $XV\subset\C u$ has dimension two, or
three if $u^\top V=0$. To see this, extend a basis of $V$ by one vector and
write the symmetric form in this basis. The two proportionality factors in the
first two columns satisfy one symmetry condition, vacuous when $u^\top V=0$,
and the last diagonal entry is free. The condition on the other side is
$Xu=0$, giving dimension three. Thus $\kappa_1+\kappa_2$ is five or six,
respectively. In the special case $u^\top V=0$ the plane has two fewer
parameters. Indeed, before normalization, if $S$ is an invertible matrix
completing the line to the plane, the condition is $S^{-1}u\in V^\perp$. It
has codimension two and is unchanged by scaling $S$ or adding an element of
the line.

The linear transformation inducing inversion on the plane is invertible.
Consequently $l=4$, and the three $p_i$ admit a linear syzygy precisely when
the three coordinate quartics of $D$ do. Without such a syzygy the total
dimension is at most $10+15+10=35$ or $8+15+12=35$. A syzygy costs at least
one of the fifteen parameters of $D$, since three general quartics have none,
as is seen by taking monomials with second-variable exponents $0,2,4$. The
bound in that case is $10+14+14=8+14+16=38$.

\runin{Planes with finitely many rank-one points}
We are left with $b_*\ge4$. The space of plane quadrics has dimension six and
at least four minors are independent. Thus there are at most two common zeros,
since three distinct points impose three independent conditions on quadrics.
If there are two zeros, the quadrics cannot all vanish to first order in a
given nonzero tangent direction at either one. If there is only one zero,
there is at most one common tangent direction up to scale. These independence
statements follow by putting one or two points on coordinate axes and using
the squares and mixed terms. The common zeros are exactly the rank-one points
of the plane.

Write $\delta_g=\deg g$. Every zero of $g$ maps to one of these points. On the
zero divisor of $g$ divide the three coordinates by a linear form nonvanishing
on its support. The normalized coordinates and their quadratic products span a
space of dimension at most two, since the six quadratic monomials satisfy at
least four independent relations.

As $\delta_g=2l-4>0$, some linear relation holds among the normalized
coordinates on this divisor. The coordinates are independent on the entire
curve, so a nonzero form of degree $l$ is divisible by $g$. Thus $\delta_g\le
l$ and $l\le4$. If there is just one common zero and no common tangent
direction, the normalized coordinates are constant on the divisor. Otherwise
the first nonconstant term in a local expansion would yield a common tangent
direction. In this case there are two independent linear relations, which
gives $\delta_g\le l-1$.

For $\delta_g\le l$ the triple $(p_1,p_2,p_3)$ depends on at most
$3(l+1)-\delta_g$ parameters. Fix the distinct points of the divisor and their
multiplicities $m_i$, allowing one parameter for each point. In the local ring
of length $m_i$ choose a coordinate that is a unit. The other two coordinate
ratios are either constant at the prescribed point or vary along its unique
common tangent direction.

This assertion holds for arbitrary multiplicities. Indeed, the normalized
coordinates and their products span a space of dimension at most two. If some
coordinate is nonconstant, subtract its constant term to obtain $v$. All
ratios are linear combinations of $1,v$, and $v^2$ lies in their span. Since
$v$ is nilpotent, $v^2=0$. Thus variation in the given tangent direction costs
at most $\lfloor m_i/2\rfloor$ parameters. The two ratios are subject to at
least $2m_i-\lfloor m_i/2\rfloor$ conditions. Conditions at distinct points
are independent because binary forms of degree $l$ restrict surjectively to a
divisor of length at most $l$. Even after allowing for the positions of the
points we lose at least $\sum_i m_i=\delta_g$ parameters.

For fixed plane the family of $D$ therefore has dimension at most
\[
 3(l+1)-\delta_g-1+1=l+7 .
\]
Here we remove the common scale of $P$ and restore the scale of $D$. Since $D$
has relatively prime entries, $g$ is determined up to a scalar as the greatest
common divisor of the minors of order two of $P$. Planes containing a rank-one
point vary in dimension at most $4+2(8-2)=16$. For two points the bound is
$8+6=14$, and for a point and a tangent direction it is $4+3+6=13$.

Normalize so that $I\in N$. If there are two points, write them as $R=u
v^\top,S=w z^\top$. Both pairs $u,w$ and $v,z$ are independent, since the
plane contains no rank-one line. The symmetric matrices $X$ counted by
$\kappa_1$ satisfy $Xv=\alpha u,Xz=\beta w$, with
\[
 \alpha z^\top u=\beta v^\top w .
\]
If both coefficients vanished, then $RS=SR=0$. In that case $N$ would be
closed under multiplication and all its adjugates would lie in $N$,
contradicting $b_*\ge4$. The two scalars therefore contribute one parameter.
Together with one free diagonal entry this gives $\kappa_1=2$, and
transposition gives $\kappa_2=2$.

For a common tangent direction write $R=u v^\top,S=w v^\top+u z^\top$, again
with both pairs independent. Now
\[
 Xv=\alpha u,\qquad Xz=\alpha w+\beta u,\qquad
 \alpha z^\top u=\alpha v^\top w+\beta v^\top u.
\]
If the last equation were an identity in $\alpha,\beta$, then $v^\top u=0$ and
$z^\top u=v^\top w$. Direct multiplication puts $R^2,RS,SR,S^2$ in $N$, giving
the same contradiction. Hence both $\kappa_j$ again equal two.

Combining the bounds on $h_j$ with these counts, the total dimension, including $c$, is at most
\[
 14+(4+7)+2(2\cdot2+2)=37
\]
for two distinct points and at most
\[
 13+(4+7)+2(2\cdot2+3)=38
\]
for a common tangent direction. Both contradict the lower bound of $39$. Since
$\delta_g=2l-4>0$, only a single rank-one point with no common tangent
direction remains.

Write $N=\spanv(I,J,uv^\top)$. The matrix $J$ must be cyclic, since otherwise
subtracting a scalar matrix would give a second rank-one point. Denote by
$m_u,m_v$ the dimensions of the cyclic subspaces generated by $u,v$ under
$J,J^\top$, respectively.

For each eigenvalue $\lambda$, the matrix $F=J-\lambda I$ has rank two. We
cannot have both $u\in\im F$ and $v\in\im F^\top$. Otherwise reduce $F$ to
$\diag(1,1,0)$ by left and right changes of bases. Both transformed vectors
have last coordinate zero. If $v^\top u\ne0$ in these coordinates, adding a
suitable multiple of $uv^\top$ to $F$ gives a second rank-one point. If
$v^\top u=0$, then $F(\ker v^\top)\subset\C u$, so $F$ is tangent to the
rank-one variety at $uv^\top$, again impossible.

Choose an invertible symmetric $H_0$ satisfying $J H_0=H_0 J^\top$. One may
take the reversal matrix on each Jordan block and then transform by
congruence. All symmetric solutions are $X=p(J)H_0$ and form a
three-dimensional space. Indeed, the commutant of a cyclic matrix consists of
its polynomials, since a commuting matrix is determined by its value on a
cyclic vector. We must also impose $Xv\in\C u$. If $m_v<3$, then $v\in\im
F^\top$ for some $\lambda$. Thus $Xv\in\im F$, forcing $Xv=0$. We obtain
\[
 \kappa_1=3-m_v+\mathbf 1_{m_v=3},\qquad
 \kappa_2=3-m_u+\mathbf 1_{m_u=3}.
\]
On each Jordan block at least one of the two vectors generates the full block,
since otherwise both would belong to the corresponding images. Thus
$m_u+m_v\ge3$, and both are positive, giving $\kappa_1+\kappa_2\le3$.

Finally $l\ge3$ and $2l-4\le l-1$ give $l=3$. The total dimension is at most
$16+(3+7)+2\cdot3+6=38$, again contradicting the lower bound of $39$.
\end{proof}

\subsection{Changes of binary variables and linear sections in codimensions one and two}
Denote the six columns of $c$ by $A_i,B_i$, regarded as functionals on binary
quintics. Interpolation at the eight distinct roots $t_\nu$ of $f$ gives
\[
 A_i(p)=\sum_{\nu=1}^8\frac{p(t_\nu)\mathbf a^{(i)}(t_\nu)}{f'(t_\nu)},\qquad
 B_i(p)=\sum_{\nu=1}^8\frac{p(t_\nu)\mathbf b^{(i)}(t_\nu)}{f'(t_\nu)}.
\]
In entries, \eqref{pa:moment} becomes
\begin{equation}\label{pa:entries}
 A_i(t^jD_{lk})=A_l(t^jD_{ik}),\qquad B_i(t^jD_{kl})=B_l(t^jD_{ki}),\quad j=0,1 .
\end{equation}

\begin{lemma}\label{pa:mobius}
Constant left and right changes of bases, transposition and invertible linear
changes of the binary variables in $D$ preserve $s,r$ and the moment equations
when the moments are transformed accordingly. At a general point we may
arrange that all roots of $\det D$ are finite. The variety $Z$ is invariant
under independent changes of bases in the two triples of columns and under the
dual action on binary quintics.
\end{lemma}
\begin{proof}
Lemma~\ref{pa:iso} handles constant changes of bases. Transposition
interchanges the two sets of moments.

In the original coordinates change the first two rows and the first two columns simultaneously by
$\left(\begin{smallmatrix}\alpha_0&\beta_0\\\gamma_0&\delta_0\end{smallmatrix}\right)$. Write
\[
 \lambda(t)=\alpha_0+\beta_0t,\qquad
 \phi(t)=\frac{\gamma_0+\delta_0t}{\lambda(t)},\qquad
 \Delta=\alpha_0\delta_0-\beta_0\gamma_0 ,
\]
and put $\lambda_i=\lambda(t_i)\ne0$, $\kappa=\Delta^7/\prod_i\lambda_i$.
The new monic polynomial has roots $\phi(t_i)$, so
$\widetilde f'(\phi(t_i))=\kappa f'(t_i)/\lambda_i^6$.
By \eqref{pa:T} the cyclic vector becomes $\lambda^2$. In the coordinates of the quotient algebra,
$\widetilde{\mathbf a}(\phi(t_i))=\mathbf a(t_i)/\lambda_i$, and similarly for $\mathbf b$.
The original weight $1/(h(t_i)f'(t_i))$ of the $i$th term in the pairing
acquires a factor $\lambda_i^4$. Comparing also the lower right blocks gives
\[
 \widetilde h(\phi(t_i))=\lambda_i^2 h(t_i)/\kappa,\qquad
 \widetilde D(\phi(t))=\kappa D(t)/\lambda(t)^4 .
\]
The second equality holds at the eight roots, hence identically, since
clearing denominators gives polynomials of degree at most four. In the
moments, the vector weight at the $i$th evaluation acquires a factor
$\lambda_i^5/\kappa$. This is the dual action on quintics up to a common
nonzero scalar.

These changes of bases multiply $w$ by a nonzero scalar. The connected group
preserves the chosen irreducible component, since the product of the group and
the component is irreducible and the closure of its image contains the
component. Changes of bases in the last three rows and the last three columns
realize common scaling. This proves the asserted invariance of $Z$. A fixed
general change of variables moves the roots of the determinant away from
infinity at a general point.

We verify the transformation of the lower block $L$ directly. Suppress the
overall scale and set $D'(\phi(t))=\lambda(t)^{-4}D(t)$. Choose two disjoint
sets of six finite points, indexed by $x$ and $y$, avoiding the pole of
$\phi$. Write $a_i=\sum_x x^i A_x'$ and $b_i=\sum_y y^iB_y'$. For a binary
octic $p$, let $L[p]$ be the matrix of order three obtained by reshaping the
linear combination of the nine rows of $L$ with the coefficients of $p$. Then
\[
 L[p]=\sum_{x,y}K(A_x')\frac{p(x)D(y)-p(y)D(x)}{x-y}K(B_y').
\]
Indeed, we may complete $X,Y$ to $\sum_x K(A_x')/(t-x)$ and $\sum_y
K(B_y')/(t-y)$. The change in $X$ is $O(t^{-7})$ and in $S$ it multiplies only
$(DY)_-=O(t^{-3})$, leaving the nine coefficients unchanged. The same holds
for $Y$. For a pair $x,y$ the middle factor in the resulting expansion is
$(D(x)+D(y)-D(t))/((t-x)(t-y))$. Multiplication by $p(t)$ and extraction of
the residue give the formula.

Set $p'(\phi(t))=\lambda(t)^{-8}p(t)$ and use weights
$\lambda(x)^5A_x',\lambda(y)^5B_y'$. The moment equations are preserved
because they test products of a linear form and a quartic. In $\Delta L'[p']$
the term $p(x)D(y)$ acquires a factor $\lambda(y)^2/\lambda(x)^2$. The
difference vanishes on summing by the right moment equations, since
\[
 \frac{\lambda(y)^2-\lambda(x)^2}{(x-y)\lambda(x)^2}
\]
has degree at most one in $y$. The left moment equations treat the other term.
Hence $\Delta L'[p']=L[p]$. The cofactor block $C$ transforms by the change of
variables on octics, so both $s$ and $r$ are preserved.
\end{proof}

\begin{lemma}\label{pa:line}
On the chosen component we have $r\le6$ and $k\ge2$.
\end{lemma}
\begin{proof}
We know $k\ge1$ and $1\le d\le5$. If $k\le2$ or $d\le2$, Lemma~\ref{pa:defect}
and \eqref{pa:dimension} give $\delta=0$.

\runin{A line in the space of moments}
Suppose $k=1$. Since $Z$ is invariant under common scaling, we can work
projectively. Take a general line $c=c_0s_0+c_1s_1$ in $\paP^{35}$ and seek
sections $D$ with entries homogeneous of degree four in $s_0,s_1$ satisfying
$M_c(D)=0$ identically. The coefficient matrix has $36\cdot6=216$ rows and
$45\cdot5=225$ columns. It has full row rank by the specialization in
Appendix~\ref{app:data}. The nine-dimensional solution space therefore varies
algebraically near a general line.

For each of two sections, $\det L$ is a binary form of degree $54$, since the
entries of $L$ are quadratic in $c$ and linear in $D$. In the specialization
of Appendix~\ref{app:data} both dehomogenized determinants have degree $54$
and their greatest common divisor is one. Thus over every point of the
projective line some $D$ makes $U$ have full rank. This is an open condition,
so it holds for a general line.

A general line meets the closure of any given irreducible stratum of
codimension one in any prescribed dense open subset of the stratum. The locus
of $D$ with rank of $U$ at most eight therefore has $q\ge1$ over the general
point of such a stratum. For $d=1$ this already contradicts
\eqref{pa:dimension}, since $k+q\ge2$.

Take a linear combination $D(s,t)=t_0D^{(0)}(s)+t_1D^{(1)}(s)$ of two
sections. The minors of order eight of $U$ formed from seven rows of $L$ and
one of $C$ have bidegree
\[
 \big(7\cdot6+8,\ 7+2\big)=(50,9)
\]
in $(s,t)$. Their span has dimension at least $51\cdot10=510$ by
Appendix~\ref{app:data}, so it is the full space of forms of this bidegree. At
every $[s_0:s_1]$ the two sections are therefore independent and give a
projective line disjoint from the closed locus $\rank U\le7$. Thus $q\ge2$ and
$k+q\ge3$, excluding $d=2,k=1$.

For $d=3,4,5$ take $d$ general sections in the same nine-dimensional space and
form a linear combination $D(s,v)$, where $s\in\paP^1$ and $v\in\paP^{d-1}$.
Restrict the minors of $U$ of order $10-d$ to this product. The following
lower bounds on the dimensions of their spans are obtained modulo $1009$ as in
Appendix~\ref{app:data}.
\begin{center}\small
\begin{tabular}{cccrrc}
\toprule
$d$ & Domain & Bidegree & Monomials & Rank bound & Rows from $C,L$\\
\midrule
3 & $\paP^1\times\paP^2$ & $(44,8)$ & 2025 & 2025 & $1,6$\\
4 & $\paP^1\times\paP^3$ & $(36,6)$ & 3108 & 3108 & $0,6$\\
5 & $\paP^1\times\paP^4$ & $(30,5)$ & 3906 & 3900 & $0,5$\\
\bottomrule
\end{tabular}
\end{center}
In the first two cases, over each point of a general line we obtain a
projective $(d-1)$-space disjoint from $\rank U\le9-d$. For general $c$ in the
stratum of codimension one the family of $D$ therefore has codimension at
least $d$, contradicting \eqref{pa:dimension}.

\runin{The six singular points of the pencil}
In the last row the rank bound falls six short of the number of monomials. In
characteristic zero we construct six common zeros with distinct first
coordinates, all over singular $c$, and use these to exclude any further
common zero over an invertible $c$.

A general projective line meets $\det c=0$ in six distinct points. All six are
general matrices of rank five with $\rank M_c=36$. For the last assertion, the
rank-five locus is irreducible and the specialization in
Appendix~\ref{app:data} has a column relation that lifts unchanged to
characteristic zero.

Fix one of these points. The left kernel of $c$ gives a quintic $q_0$ which we
may assume has distinct finite roots $\tau_i$. Both vector-valued moment
functionals annihilate $q_0$. Interpolation at the five roots gives
\[
 a_j=\sum_i\tau_i^j u_i,\qquad b_j=\sum_i\tau_i^j v_i,
 \qquad 0\le j\le5 .
\]
The vectors $u_i,v_i$ are nonzero for general $c$, since its columns
correspond to general functionals on the five-dimensional quotient by $\C
q_0$. Consider the five-dimensional linear family
\[
 D(t)=\sum_i \lambda_i\frac{q_0(t)}{t-\tau_i}u_i v_i^\top .
\]
It lies in $\ker M_c$ because $D(\tau_i)$ is proportional to $u_i v_i^\top$.
The same evaluations show that the five directions are independent.

In \eqref{pa:U} we may replace $\alpha,\beta$ by
\[
 \widetilde\alpha=\sum_i\frac{u_i}{t-\tau_i},\qquad
 \widetilde\beta=\sum_i\frac{v_i}{t-\tau_i}.
\]
Indeed, $\Delta X=K(\widetilde\alpha-\alpha)$ starts in degree $-7$, so
$(\Delta X D)_+=0$. The change in $S$ is $\Delta X(DY)_-$, which starts only
in degree $-10$ by \eqref{pa:moment}. The other side is analogous. Now $XD,DY$
are polynomials since all their possible poles cancel. Thus $S=-XDY$ has at
most simple poles at the five points.

Let $R_i$ denote the residue matrix of $S$ at $\tau_i$ and put
$W_{ij}=(u_i\times u_j)(v_i\times v_j)^\top=W_{ji}$. In the expansion of
$-XDY$ all terms with $D(\tau_i)$ and a single pole vanish. Hence
\[
 R_i=-K(u_i)D'(\tau_i)K(v_i)
     =q_0'(\tau_i)\sum_{j\ne i}
                    \frac{\lambda_j}{\tau_i-\tau_j} W_{ij}.
\]
Interchanging $i,j$ and cancelling in pairs gives
\[
 \sum_i\frac{\lambda_i R_i}{q_0'(\tau_i)}=0.
\]
This relation is nontrivial whenever the parameters are not all zero. The nine
rows of $L$ lie in the span of these five residue matrices, so $\rank L\le4$.

At each of the six singular $c$, the five sections map a five-dimensional
parameter space into the nine-dimensional space $\ker M_c$. If the image has
dimension less than five, some nonzero parameter gives $D=0$. Otherwise the
image meets the five-dimensional family above nontrivially. Thus the minors of
order five of $L$ have a common zero above each singular $c$.

These six points and any seventh point above an invertible $c$ give seven
independent evaluation conditions on forms of bidegree $(30,5)$. Indeed,
interpolate in the first coordinate and multiply by a quintic nonzero at all
seven second coordinates. A seventh point would therefore bound the span of
the minors by $3906-7=3899$, contrary to the lower bound of $3900$.

Over every invertible $c$ on a general line we thus obtain a projective
four-space avoiding $\rank L\le4$, hence also $\rank U\le4$. The family of $D$
has codimension at least five, again contradicting \eqref{pa:dimension}. This
excludes $k=1$.

\runin{A plane in the space of moments}
For $d\le2$ only $d=2,\ k=2,\ \delta=0$ remains. Equation~\eqref{pa:dimension}
forces $q=0$, so over a general $c$ of this stratum every $D\in\ker M_c$
satisfies $\rank U\le7$. Take a general projective plane
\[
 c=c_0s_0+c_1s_1+c_2s_2 .
\]
For sections $D(s)$ of degree eight, expanding \eqref{pa:moment} gives
\[
 36\binom{11}{2}=1980\ \text{conditions},\qquad
 45\binom{10}{2}=2025\ \text{unknowns}.
\]
The coefficient matrix has full row rank by Appendix~\ref{app:data}, so the
section space has dimension $45$. Take $46$ linear combinations of a basis.
Each gives a matrix $L$ of order nine with entries of degree ten. Its minors
of order eight have degree $80$, giving $46\cdot81=3726$ forms in all.

Evaluation at the integer points $(1,i,j)$ with $i,j\ge0,\ i+j\le80$ gives a matrix of rank
\[
 \binom{82}{2}=3321
\]
for the data of Appendix~\ref{app:data}. Hence the minors span all forms of
degree $80$ and have no common zero anywhere on the projective plane,
including $s_0=0$. Full row rank of the coefficient matrix and openness of the
minor conditions extend the conclusion to a general plane. Such a plane meets
the given codimension-two stratum in its general locus, giving $q\ge1$, a
contradiction.
\end{proof}

\subsection{Sections obtained by varying selected columns}

\begin{proof}[Proof of Proposition~\ref{pa:params}]
We now have $3\le d\le5$ and $k\ge2$. By Lemma~\ref{pa:defect} it suffices to
exclude $k=2$ and $d=3$. In the first case $\delta=0$. Once $k=2$ is excluded,
the second case forces $k=3,\delta=q=0$. Throughout this proof write
$c=[A,B]$, with three columns in each block.

\runin{Choice of the columns}
Suppose that at a general smooth point of $Z$ the variations of certain
columns map onto the $k$-dimensional normal space. Give these columns general
affine-linear entries in $k$ parameters and take the remaining columns to be
general constant vectors. The resulting family meets any prescribed dense open
subset of $Z$. Indeed, first choose a family through the given point with $k$
slopes independent in the normal space. The differential of the incidence
equations in the parameters has full rank, so projection to the coefficients
is dominant. By constructibility its image contains a nonempty Zariski open
set.

For $k=2$ choose two coordinate directions with independent normal images.
After permuting columns and interchanging the two sides, we need only vary two
columns of $A$ or one column of each block. Interchanging the blocks
transposes $D$ and preserves the rank conditions.

For $k=3$ we claim that it suffices to vary two columns of $A$, with or
without a further column of $B$, again allowing interchange of the blocks. Let
$N$ be the normal space. We may change bases independently in $A$ and $B$. If
variations from both sides have nonzero images in $N$, we may choose a basis
of normal vectors using both sides. Indeed, first choose two independent
vectors, one from each side, then complete the basis. All three may be taken
from single-column variations. This gives the family with three varying
columns.

Suppose only $A$ contributes and no two columns suffice, even after a change
of basis. Consider the maps
\[
 R_\gamma:\C^6\longrightarrow N,\qquad
 z\longmapsto [z\gamma^\top,0],\quad \gamma\in\C^3 .
\]
If some $R_\gamma$ had rank at least two, one further direction would suffice.
The linear space of these maps thus consists of matrices of rank at most one.
Such matrices have a common image line or a common kernel hyperplane, as
follows by considering sums of two rank-one matrices. A common image line is
impossible because the images span $N$. Hence at a general point the tangent
space is given by
\[
 \xi\,\dot A=0,\qquad\dot B\text{ arbitrary},\qquad
 0\ne\xi\in(\C^6)^* .
\]

Choose $\xi$ smoothly in a neighborhood and denote the columns of $A$ by
$A_j$. Differentiating $\xi\,\mathrm d A_j=0$ gives $\mathrm d\xi\wedge\mathrm
dA_j=0$, with contraction of vector and covector indices. Let $U$ be a tangent
vector varying just one column. Choose $j$ different from that column, or any
$j$ if $U$ varies $B$. Take a tangent vector $V$ varying only $A_j$, with
arbitrary value in $\ker\xi$. Evaluating the two-form on $U,V$ gives $\mathrm
d\xi(U)(\ker\xi)=0$. Such $U$ span the tangent space. Thus $[\xi]$ is locally
constant and, by irreducibility, constant at a general point.

Scaling $A$ gives $\xi A=0$. Equality of dimensions would identify $Z$ with
the linear space of matrices whose first three columns belong to this fixed
hyperplane. But the action on binary quintics in Lemma~\ref{pa:mobius} has no
invariant hyperplane. Diagonal transformations separate the six monomials, and
the differentials of the two one-parameter shear groups connect adjacent
monomials. This proves the claim. The reduction to the indicated columns uses
the invariance of our component under changes of bases and need not hold for
an arbitrary subvariety of codimension three.

\runin{Degrees and ranks of the section spaces}
Let $x\in\paP^k$. Take homogeneous linear vectors for the selected columns and
constant vectors for the others. Denote the numbers of varying columns on the
two sides by $a,b$ and their individual degrees by $e_i,f_j\in\{0,1\}$. On the
chart $x_0=1$ these give ordinary matrices. For the coefficient matrices of a
section $D$ prescribe
\[
 \deg_x(D_\nu(x))_{ij}= h+e_i+f_j .
\]
Every scalar equation in \eqref{pa:moment} is homogeneous. For example, a left
equation involving rows $i,i'$ and column $j$ has degree $h+e_i+e_{i'}+f_j$.
Equating coefficients gives five linear systems, all of full row rank by
Appendix~\ref{app:data}. The last column gives the dimension of the section
space.
\begin{center}\small
\begin{tabular}{ccccrrr}
\toprule
$k$&$a$&$b$&$h$&Equations&Unknowns&Nullity\\\midrule
2&2&0&1&222&225&3\\
2&1&1&1&224&230&6\\
2&2&0&2&366&390&24\\
3&2&0&3&1296&1350&54\\
3&2&1&4&2550&2590&40\\
\bottomrule
\end{tabular}
\end{center}
Index the columns of $L$ by $ij$. Their degrees are $w_{ij}=h+a+b-e_i-f_j$,
and the corresponding degrees in $C$ are $w_{ij}+h$. Form a linear combination
of sections with coefficients $u$. A minor of order $n$ has degree $n+1$ in
$u$ if it uses one row of $C$, and degree $n$ if it uses only $L$. We raise
the degree in $x$ to the desired value by multiplying by linear forms.
Retaining a lower-degree polynomial unchanged on $x_0=1$ amounts to
multiplying by a power of $x_0$.

For $k=2$ and $d=3,4$ take $d-1$ sections with $h=1$ and combine them using
$u\in\paP^{d-2}$. Algorithm~\ref{alg:span} with the data of
Appendix~\ref{app:data} gives the ranks below. By Lemma~\ref{lem:span}, the
indicated minors span the whole space of forms of the stated bidegree. They
therefore have no common projective zero.
\begin{center}\small
\begin{tabular}{ccccc}
\toprule
$d$&$(a,b)$&Rows from $C,L$&Bidegree&Rank\\\midrule
3&(2,0)&$1,6$&(18,8)&1710\\
3&(1,1)&$1,6$&(19,8)&1890\\
4&(2,0)&$0,6$&(15,6)&3808\\
4&(1,1)&$0,6$&(16,6)&4284\\\bottomrule
\end{tabular}
\end{center}
If the sections were dependent at some $x$, a nonzero coefficient vector
giving $D=0$ would yield a common zero. Thus at each $x$ the combinations give
a projective $(d-2)$-space disjoint from $\rank U\le9-d$. This rank locus has
codimension at least $d-1$ in the fiber, whereas \eqref{pa:dimension} requires
$q\le d-2$.

\runin{Unavoidable exceptional points in rank four}
For $k=2,d=5$ take four sections and $u\in\paP^3$. Now the minors of order
five necessarily have common zeros. Consider the rational normal quintic
parametrized by
\[
 v(\tau)=(1,\tau,\tau^2,\ldots,\tau^5)^\top.
\]
Call a parameter exceptional for $A$ if $\im A$ contains some $v(\tau)$, and
similarly for $B$. At such a point for $A$, choose a basis with third column
$v(\tau)$ and impose that the last row of $D$ vanish. The first two rows have
thirty coefficients. The left equations in \eqref{pa:moment} involving the
third row reduce to $D(\tau)=0$, giving at most six conditions. There are at
most six further left conditions and twelve right conditions. The solution
space $V_0$ therefore has dimension at least six.

The rows of $C$ are supported on the three flattened coordinates of the third
row. In the formula for $L$ we may replace $\alpha_3$ by $1/(t-\tau)$. The
difference starts at $t^{-7}$ and changes $S=XDY-(XD)_+Y-X(DY)_+$ by $\Delta
X(DY)_-$, which starts at $t^{-10}$ by \eqref{pa:moment}. Now the first two
rows of $XD$ are polynomial, so the corresponding rows of $S$ agree with those
of $-X(DY)_+$. All their negative coefficients come from a single simple pole.
After flattening they add at most one direction. Hence
\[
 D\in V_0\quad\Longrightarrow\quad
 \rank C\le3,\quad \rank U\le4,\quad\det D\equiv0.
\]
The same conclusion holds for $B$. At these exceptional points of a general
parameter plane, \eqref{pa:moment} still has full row rank, by the
specialization and irreducibility argument below. Thus in the nine-dimensional
kernel any four sections have a linear combination with coefficients not all
zero and value in $V_0$, possibly zero.

We count the exceptional points for $A$ on a general parameter plane. There
are five when one column varies and fifteen when two vary. First quotient by
the constant columns. With one varying column, its values span a
three-dimensional subspace of the four-dimensional quotient. Membership of the
projected $v(\tau)$ in that subspace is one general quintic equation. Each
root determines a unique parameter point.

When two columns vary the quotient has dimension five. Write the projected
columns as $P_1x,P_2x$ for $x\in\paP^2$, and denote the projection of
$v(\tau)$ by $F(\tau)$. We need $F(\tau)\in\im(uP_1+vP_2)$ for some
$[u:v]\in\paP^1$. A general pencil has full column rank everywhere, since the
rank-drop condition at a fixed point has codimension three. To count solutions
take the pencil
\[
 uP_1+vP_2=
 \begin{pmatrix}-v&0&0\\u&0&0\\0&-v&0\\0&u&-v\\0&0&u\end{pmatrix}.
\]
Its left kernel is spanned by $(u,v,0,0,0)$ and $(0,0,u^2,uv,v^2)$. For
general choices of the constant column and quotient basis, $F_1,\ldots,F_5$
are five general independent quintics. The first two have no common root. Thus
$[u:v]=[-F_2:F_1]$ and the remaining condition is
\[
 F_2^2 F_3-F_1F_2 F_4+F_1^2 F_5=0 .
\]
This form of degree fifteen has fifteen distinct roots in general. At every
fixed point, at least one coefficient of the last three quintics is nonzero.
Vanishing of the form and of its first derivative therefore imposes two
independent conditions, while varying the point adds only one parameter. The
solutions are transverse and each determines a unique $x$. The count persists
for general parameters by closedness of the projective incidence projection
and the implicit function theorem. Indeed, on the open set of pencils of full
column rank everywhere, the projection of the nontransverse locus is closed.
Its complement is nonempty and connected, and the number of solutions is
locally constant there.

At fixed $x$, rank drop of $A$ has codimension four, and containing two fixed
distinct points of the quintic has codimension six. Even after varying the two
points the latter codimension exceeds two. Hence the solutions project to
distinct $x$. At fixed $x$, exceptionality on one side has codimension
$3-1=2$, and simultaneous exceptionality on both sides has codimension four.
Prescribing $\tau=\infty$ or requiring also that $c$ be singular raises the
codimension to at least three. A general plane avoids all these extra
conditions, and all exceptional parameters can be taken in the affine chart.
Thus the two families have $15$ and $5+5=10$ exceptional points, respectively.

\runin{Comparing two sets of sections over the same parameter}
Take $h=2$ when both varying columns are in $A$, and $h=1$ when one is in each
block. For the same family $c(x)$ choose two independent sets of four
sections. In each set use the selected minors of order five of $L$ specified
in Appendix~\ref{app:data}, raising their bidegrees to $(D_*,5)$. Let $V$ be
the space of forms of degree $D_*$ in $x$ and $U_5$ the space of quintics in
$u$. Write $N_i\subset(V\otimes U_5)^*$ for the annihilator of the resulting
forms from set $i$. Define
\[
 B_i:N_i\to V^*,\qquad B_i(\lambda)(g)=\lambda(g u_0^5),
 \qquad \mathcal H=\ker[\,B_1, -B_2\,].
\]
The table gives the ranks over $\mathbb F_{1009}$ for the data of
Appendix~\ref{app:data}. The last column bounds $\dim\mathcal H$ from above
for general complex parameters.
\begin{center}\small
\begin{tabular}{ccrrrr}
\toprule
$(a,b)$&$D_*$&$\dim(V\otimes U_5)$&$\dim N_1,\dim N_2$&$\rank[\,B_1,-B_2\,]$&$\dim\mathcal H$\\\midrule
$(2,0)$&18&10640&$25,25$&35&15\\
$(1,1)$&14&6720&$12,12$&14&10\\\bottomrule
\end{tabular}
\end{center}

The last step of Algorithm~\ref{alg:span} computes the comparison
on a common grid. As proved in Lemma~\ref{lem:span}, the dimension
bound follows by specializing a single matrix for the two annihilators
and the comparison together. This point matters because the dimensions
of the individual annihilators may change after specialization.

Suppose at the same $x$ each set of minors has a common zero $u_i$. The two
evaluation functionals at $(x,u_i)$ restrict to multiples of
$\operatorname{ev}_x$ under $B_i$. We may scale them to have the same
restriction, or use one alone if its restriction vanishes. Hence $x$
contributes at least one dimension to $\mathcal H$. These contributions at
distinct $x$ are independent by interpolation in $x$. The degree suffices even
if one more point is added. The $15$ or $10$ exceptional points already
account for the entire upper bound.

Suppose $Z$ is contained in neither exceptional locus. The argument for
varying selected columns gives a further $x$ mapping to a general point of
$Z$. Since $q\le3$, each set of four sections is either dependent at $x$ or
spans a projective three-space meeting the projectivized rank locus by the
projective dimension theorem. In both cases each set of minors has a common
zero over $x$, a contradiction.

If $Z$ is contained in one exceptional locus, it equals that locus by
codimension two and irreducibility of the incidence variety with one marked
point. After interchanging the blocks we need only consider the family with
two varying columns in $A$. For the specialization in Appendix~\ref{app:data},
take $x=(1,0,0)$ and replace the third column of $A$ there by $v(1)$. The
ranks of $c$, $M_c$ and the evaluation map from the full section space are
$6,36,9$, respectively. Evaluation is therefore surjective at a general
exceptional point.

Indeed, for fixed $x,\tau$ the incidence is given by a full-rank $A$ and a
nonzero vector $z$ with $Az=v(\tau)$, where $z$ is unique. Evaluation of the
coefficients at $x$ is surjective. Varying $x,\tau,z$ thus gives an
irreducible incidence variety in the affine chart, since the equations on the
coefficients are independent and linear for fixed $x,\tau,z$. Exceptional
points at infinity can be avoided. The full-rank specialization gives
surjectivity on a dense open subset of this incidence variety. A general plane
meets the exceptional locus in finitely many points, so the open condition
holds at all of them simultaneously.

If a family of $D$ satisfying \eqref{pa:dimension} existed, let $Y_*$ be an
irreducible component of maximal dimension in the closure of its projective
image in $\paP^8$. Since $q\le3$, we have $\dim Y_*\ge5$. A general $\paP^3$
meets $Y_*$ and does so in the open set $\det D\not\equiv0$, since the
intersection with the proper closed complement has strictly smaller dimension.
By surjectivity of evaluation both sets of sections may be taken general. Each
then gives at least two distinct common zeros over this $x$, one from $V_0$
and one from $Y_*$. The two evaluations in each set are independent, and the
comparison of restrictions imposes at most one condition on the resulting
four-dimensional space. Thus this $x$ contributes at least three dimensions to
$\mathcal H$, again a contradiction. This excludes $k=2$ in
\eqref{pa:dimension}.

\runin{Exclusion of $r=6$}
Only $d=3,\delta=0,k=3,q=0$ remains to be excluded. In this case every
$D\in\ker M_c$ over a general $c\in Z$ would have $\rank L\le6$. For each of
the two three-parameter families in the table take several sections and use
only the minors of order seven of least degree. The degrees are $29,40$,
respectively. By Appendix~\ref{app:data} their spans have dimensions
\[
 4960=\binom{32}3,\qquad 12341=\binom{43}3 .
\]
Neither family has a common projective zero of these minors, contrary to the
intersection property proved for variations of the selected columns. This
proves the proposition.
\end{proof}

\endgroup

\section{Ranks at the roots of the determinant and the quotient algebra}\label{sec:simple}

We now bound the dimensions of the candidate components in
Proposition~\ref{pa:params}. We work over $\mathbb C$ on a nonempty Zariski
open subset of each component. All transposes are ordinary transposes. The
entries of $D$ are binary quartics. By Lemma~\ref{pa:primitive}, $D$ vanishes
at no point of the projective line. Since $\det D\not\equiv0$, it has twelve
roots counted with multiplicity. We distinguish two cases. If $D$ has rank two
at every root, a single quotient algebra will account for all multiplicities.
Otherwise $D$ has rank one at some root, which must be multiple since the
first derivatives of the determinant are $2\times2$ minors up to sign. We
begin with an identity valid in both cases.

\subsection{A symmetry identity for the two sets of moments}

\subargument{F2}{Row and column spaces at a point of rank one}
Put $v(t)=(1,t,\ldots,t^5)^\top$ and write
$c^{-1}v(t)=(\pi(t)^\top,\eta(t)^\top)^\top$. The six entries of $\pi,\eta$
form a basis of the polynomials of degree at most five.

\runin{Symmetry in three variables}
Set $H_u(t,z)=\pi(t)^\top D(u)\eta(z)-\pi(z)^\top D(u)\eta(t)$. Fix $u$ and
take $x=\pi(u)$ and $y=-\eta(u)$ in the symmetrization argument of
Lemma~\ref{pa:primitive}. Write $M=((D(t)y)^\top,x^\top D(t))$ and let $L$
send $t^i$ to $(a_i^\top,b_i^\top)^\top$. Then $x^\top a-y^\top b$ is
evaluation at $u$. In $L(t^j M)$ the upper right block minus the transpose of
the lower left block is therefore $u^j D(u)$, and the diagonal blocks are
symmetric.

Set $F(z,t)=M(t)c^{-1}v(z)=H_t(u,z)$. Contracting the alternating part on the
left and right with $c^{-1}v(t)$ and $c^{-1}v(z)$ gives
\[
 t^j F(z,t)-z^j F(t,z)=u^j H_u(t,z),\qquad j=0,1 .
\]
Eliminating $F(t,z)$ yields $F(z,t)=(z-u)H_u(t,z)/(z-t)$. Hence
$H_u(t,z)/(z-t)$ is symmetric in all three variables.

\runin{The case $D(u)=a_* b_*^\top$ of rank one}
Write $P=\pi^\top a_*$ and $Q=\eta^\top b_*$. Homogenize both to degree five
and let $g$ be their greatest common divisor. With $d=5-\deg g$, the forms
$P/g,Q/g$ are coprime of degree $d\ge1$. The identity above becomes
\[
    F(z,t)=(z-u)g(z)g(t)\frac{(P/g)(t)(Q/g)(z)-(Q/g)(t)(P/g)(z)}{z-t}.
\]
The coefficient matrix of the last quotient in the monomial bases of degrees
$0$ through $d-1$ in each variable is invertible. Indeed, a general linear
combination of the two coprime forms has $d$ distinct finite roots, since
their ratio is a nonconstant rational function with only finitely many
critical values. Evaluating at these roots in the variable $t$ gives, up to
nonzero constants, the chosen linear combination divided by each of its linear
factors in turn. These $d$ polynomials are independent.

Regard $F$ as a polynomial in $z$. Multiplication by a nonzero polynomial in
$z$ alone preserves the span of its coefficients as polynomials in $t$, since
the matrix of multiplication has a left inverse. As $c$ is invertible, the six
entries of $D(t)y,D(t)^\top x$ thus span precisely
$g(t)\spanv(1,t,\ldots,t^{d-1})$.

\subsection{The leading coefficient and the moment spaces}

\subargument{R1}{The determinant and the cofactors}
Choose an affine chart by Lemma~\ref{pa:mobius}. The twelve roots studied here
are those of $\det D$. The eight roots in Section~\ref{pa:section} concern the
characteristic polynomial $f$. We may assume that $\det D$ does not vanish at
infinity and write
\[
 D(t)=D_0+D_1t+\cdots+D_4t^4,\quad \det D_4\ne0.
\]
Our aim in this section and the next is to prove that if $D$ has rank at least
two everywhere, then $s=r=5$ and $\dim\overline{\{(D,c)\}}\le40$, with no
restriction on the multiplicities of the roots.

Recall that $K(u)_{ij}=\sum_k\varepsilon_{ijk}u_k$ defines a skew-symmetric
matrix and that $c$ is the invertible $6\times6$ matrix with rows
$(a_i^\top,b_i^\top)$ for $0\le i\le5$. The moment equations are
\[
  \sum_{i=0}^4 K(a_{i+j})D_i=0,\qquad
  \sum_{i=0}^4 D_iK(b_{i+j})=0\qquad (j=0,1).
\]
For $0\le j\le8$, row $j$ of $C$ is the coefficient of $t^j$ in
$\operatorname{cof}D$, read row by row. The matrix $U$ is obtained by
appending nine rows to $C$, as specified before Lemma~\ref{pa:iso}. Put
$s=\rank C$ and $r=\rank U$.

By~\eqref{pa:dimension} and Proposition~\ref{pa:params}, $4\le s\le r\le5$,
and the image of a candidate component in the space of pairs $(D,c)$ must have
dimension at least $36+r$. Indeed, once the pair is fixed, there remain twelve
free parameters and at most $16-r$ further parameters, while the total
dimension must reach $64$. For $r=5$, a dimension bound of $40$ will therefore
suffice to exclude the component.

From now to the end of the next section assume that $\rank D\ge2$ everywhere.
Write $S_i$ for the space of binary forms of degree $i$, identified in our
chart with the polynomials of degree at most $i$. For $1\le i\le3$ let
$A_i,B_i$ be the functionals on $S_5$ given by columns $i$ and $i+3$ of $c$,
respectively. In coordinates the moment equations read
\begin{equation}\label{mom:shifts}
 A_i(t^kD_{lj})=A_l(t^kD_{ij}),\qquad
 B_i(t^kD_{jl})=B_l(t^kD_{ji}),\qquad k=0,1 .
\end{equation}
For fixed $D$ denote the dimensions of the solution spaces for the $A_i$ and
the $B_i$ by $h_1,h_2$, respectively.

\subargument{J0}{Growth of polynomial spaces and block diagonal matrices}
If $0\ne V\subset S_4$ and $\dim V=m$, then
\[
 \dim(V+tV)\ge m+1.
\]
This follows by considering an element of largest degree. In case of equality,
$V'=\{p\in V:tp\in V\}$ has dimension $m-1$ and $V'+tV'\subset V$. If $m>1$,
the same inequality gives $V'+tV'=V$. Induction now yields $V=g S_{m-1}$ for a
form $g$ of degree $5-m$. In the induction one works with affine polynomials,
reducing the degree bound by one at each step, and homogenizes at the end.

Suppose constant changes of basis on the left and right put $D$ in the form
$\diag(q,H)$, where $H$ is a $2\times2$ block. Let $V$ be the span of the
entries of $H$. The only possibly nonzero entries of the adjugate are $\det H$
and the entries of $q\operatorname{adj}H$, so $4\le s\le1+m$.
By~\eqref{mom:shifts}, $A_1,B_1$ both annihilate $V+tV$. Their independence
implies $m+1\le\dim(V+tV)\le4$. Thus $m=3$ and equality holds. The entries of
$H$ then have a common quadratic factor, at any root of which $D$ has rank at
most one, a contradiction.

\subsection{Two three-dimensional subspaces of the quotient algebra}

\subargument{J1}{The quotient by the determinant}
We retain the moment equations of \stepref{R1}, the invertibility of $c$, the
bounds $4\le s\le r\le5$ and the condition $\det D_4\ne0$. We shall prove that
$s=r=5$ whenever the nine entries of $\operatorname{adj}D$ have no nonconstant
common factor. Equivalently, $D$ must have rank two at each root of $\det D$.

Put $G=\det D$ and work in the twelve-dimensional algebra $A=\mathbb
C[t]/(G)$. At a root $\tau$ of multiplicity $m$, reduction modulo $G$ retains
all coefficients through degree $m-1$ in $t-\tau$.

\runin{An outer product for the adjugate}
The adjugate is nonzero at each root. By avoiding finitely many proper
algebraic conditions, we may choose constant bases on the two sides so that
its upper left entry $w$ is nonzero at every root. Thus $w$ is coprime to $G$
and is a unit in $A$. The double adjugate identity for $3\times3$ matrices
shows that every $2\times2$ minor of the adjugate is divisible by $G$.
Elimination using the first row and column gives
\[
       \operatorname{adj}D=wuv^\top\quad\text{in }A,\qquad
       u_1=v_1=1 .
\]
Let $E,F$ be the spans in $A$ of the three coordinates of $u,v$, respectively,
and let $EF$ denote the span of the products $ef$ for $e\in E$, $f\in F$. The
entries of the adjugate have degree at most eight, so reduction modulo $G$
preserves their linear relations. Since $w$ is a unit, $\dim EF=s$.

Define $\ell(z)=[t^{11}](wz\bmod G)$. We have $\ell(t^j uv^\top)=0$ for
$j=0,1,2$, whereas $\ell(t^3uv^\top)=\operatorname{adj}D_4$ is invertible.
Pair the coordinates on the two sides and their multiples by $t,t^2,t^3$ using
$\ell(xy)$. The resulting $12\times12$ matrix has $\operatorname{adj}D_4$ in
each block on the block antidiagonal and zero blocks on one side of it. It is
invertible, so
\[
      A=E\oplus tE\oplus t^2E\oplus t^3E
       =F\oplus tF\oplus t^2F\oplus t^3F .
\]
In particular $\dim E=\dim F=3$.

\subargument{J2}{Multipliers preserving the product space}
Suppose $\psi\in A$ satisfies $\psi EF\subset EF$. To show that $\psi$ is
constant, we first reduce the problem to one about constant $3\times3$
matrices. Define
\[
       B=(\psi\operatorname{adj}D\bmod G),\qquad S=B/G .
\]
Since the entries of the adjugate span $wEF$, every entry of $B$ is a constant
linear combination of them and has degree at most eight. Thus $S=O(t^{-4})$.
Both $BD$ and $DB$ are divisible by $G$, so $P=SD$ and $Q=DS$ are polynomial
matrices bounded at infinity and hence constant. It follows that
\[
           DP=QD,\qquad D_4P=QD_4 .
\]
In particular $P,Q$ are similar. If $P=\lambda I$, then
$B=\lambda\operatorname{adj}D$. Comparing the upper left entries and
cancelling the unit $w$ gives $\psi=\lambda$.

\runin{At least two distinct eigenvalues}
Group the generalized eigenspaces of $P$ into summands of dimensions one and
two, and do the same for $Q$ with the corresponding eigenvalues. By $DP=QD$,
each coefficient of $D$ maps each summand into its counterpart. Constant
changes of basis therefore put $D$ in the block diagonal form $\diag(q,H)$
excluded in \stepref{J0}.

\runin{A nonscalar matrix with a single eigenvalue}
Subtracting the eigenvalue gives a nonzero nilpotent matrix. If its rank is
two, square it. In either case we obtain a rank-one matrix with square zero.
Applying the same polynomial to $P,Q$ preserves the intertwining relation. In
suitable bases both resulting matrices equal the matrix unit $E_{13}$. It
remains to rule out $DE_{13}=E_{13}D$.

\subargument{J3}{Two independent moment columns exclude the nilpotent case}
Write the two $6\times3$ matrices of moments in \stepref{R1} as
$(A_1,A_2,A_3)$ and $(B_1,B_2,B_3)$, with subscripts indexing columns.
Comparing the first column and third row in $DE_{13}=E_{13}D$ gives
\[
 D=\begin{pmatrix}q&p&z\\0&f&g\\0&0&q\end{pmatrix},\qquad
 \operatorname{adj}D=
 \begin{pmatrix}fq&-pq&pg-fz\\0&q^2&-qg\\0&0&qf\end{pmatrix}.
\]
Let $V=\spanv(q,p,f,g)$. All entries of the adjugate belong to $qV+\mathbb
C(pg-fz)$, whence $4\le s\le\dim V+1$.

\runin{The moment equations by columns}
Write $A_i[h]$ for the dot product of $A_i$ with the coefficient vector of a
polynomial $h$ of degree at most five. For $j=0,1$, the first column of $D$
gives
\[
       A_2[t^jq]=A_3[t^jq]=0 .
\]
The second column gives $A_3[t^jp]=A_3[t^jf]=0$, and the third gives
$A_3[t^jg]=A_2[t^jq]=0$. Thus $A_3$ annihilates $V+tV$. Transposing $D$ and
reversing the order of the three coordinates on both sides gives the same form
with $p,g$ interchanged. The second set of moment equations therefore shows
that $B_1$ also annihilates $V+tV$.

These two columns are independent because $c$ is invertible. The growth
estimate of \stepref{J0} gives
\[
             4\ge\dim(V+tV)\ge\dim V+1\ge4 .
\]
Equality holds throughout, so $V=h\spanv(1,t,t^2)$. Since $q$ has degree four,
$h$ has degree two. Every entry of the adjugate is divisible by $h$, whether
or not $h$ divides $z$. This contradicts \stepref{J1}.

We have proved that $\psi EF\subset EF$ implies $\psi\in\mathbb C$ for every
$\psi\in A$, even when $A$ contains nonzero nilpotents.

\subargument{J4}{A four-dimensional product space has a nonconstant multiplier}
We use $1\in E\cap F$, $\dim E=\dim F=3$ and \stepref{J3} to exclude $\dim EF=4$.

\runin{Distinct subspaces}
If $E\ne F$, then $E+F\subset EF$ forces $EF=E+F$ and $\dim(E\cap F)=2$.
Choose a nonconstant $\psi\in E\cap F$. Both $\psi E$ and $\psi F$ lie in
$EF$, so $\psi EF\subset EF$, a contradiction.

\runin{Coincident subspaces}
Write $E=F=\spanv(1,x,y)$. Since $1,x,y,x^2,xy,y^2$ span a space of dimension
four, there are two independent homogeneous quadrics $H_1,H_2$ vanishing at
$(1,x,y)$ in $A$.

If the quadrics have a common linear factor $L$, then $h=L(1,x,y)\ne0$. The
two remaining linear factors are independent, so multiplication by $h$ kills a
subspace of $E$ of dimension at least two. Since $1\in E$, we have $hE=\mathbb
C h$. In particular $h$ is nonconstant and $hEF=\mathbb C h\subset EF$, again
a contradiction.

\runin{Coprime quadrics}
If $H_1,H_2$ are coprime, the degree $d$ part of the quotient of the ternary
polynomial ring by $(H_1,H_2)$ has dimension
\[
     \binom{d+2}{2}-2\binom{d}{2}+\binom{d-2}{2}=4.
\]
for $d\ge4$, since the common multiples are precisely the multiples of
$H_1H_2$. Evaluation at $(1,x,y)$ gives all polynomials in $x,y$ of degree at
most $d$. The subalgebra generated by $x,y$ therefore has dimension at most
four. It contains the four-dimensional space $EF$ and hence equals it. This
gives $xEF\subset EF$, contrary to \stepref{J3}.

Thus the hypotheses of \stepref{J1} imply $s=r=5$. If $D$ has rank at most one
at a root, the entry $w$ of \stepref{J1} cannot be a unit and the argument
does not apply.

\subargument{K1}{The transpose kernels of the moment equations}
The pairing $\ell(xy)$ on $A=\mathbb C[t]/(G)$ is nondegenerate. Indeed, for
$x\ne0$ let $k$ be the degree of the remainder of $wx$. Then $y=t^{11-k}$
gives a nonzero pairing. By \stepref{J1}, $F+tF$ is the orthogonal complement
of $E+tE$, both of dimension six.

The first set of moment equations is a square system of order eighteen. Pair
the equations for $j=0,1$ with $3\times3$ matrices $X_0,X_1$ by the Frobenius
pairing and put $X=X_0+tX_1$. Comparing coefficients of the $a_k$ shows that
the transpose kernel consists of those $X$ for which each coefficient of
$DX^\top$ is orthogonal to every skew-symmetric matrix. Thus $DX^\top$ is
symmetric. Multiplying on the left by $D^{-1}$ and on the right by $D^{-\top}$
gives the equivalent condition that $D^{-1}X$ be symmetric. In the quotient
algebra this reads
\[
     u v^\top X\ \text{is symmetric in }A
     \quad\Longleftrightarrow\quad X^\top v=\rho u
     \quad(\rho\in A).
\]
Indeed, reduction preserves the symmetry test because $(\operatorname{adj}D)X$
has degree at most nine. The displayed equivalence follows by comparing the
first row and column and using $u_1=1$. Each $\rho$ determines at most one
$X$, since the three coordinates of $v$ and their multiples by $t$ are
independent. Conversely, $X$ exists whenever $\rho E\subset F+tF$. Taking
orthogonal complements and applying the same argument to the other system
gives
\[
 \begin{split}
       h_1&=12-\dim(E^2+tE^2),\\
       h_2&=12-\dim(F^2+tF^2).
 \end{split}
\]
\runin{Excluding dimension six}
Here $E^2$ is the span of all products $ee'$ with $e,e'\in E$. Since $1\in E$,
we have $h_1\le6$. Equality would imply $E^2+tE^2=E+tE$. For any $z\in E^2$
both $z$ and $tz$ would then belong to $E+tE$. Writing $z=e+te'$ and
multiplying by $t$, we obtain $e'=0$ by the direct sum in \stepref{J1}. Thus
$E^2=E$, and any nonconstant $\psi\in E$ would satisfy $\psi EF\subset EF$,
contrary to \stepref{J3}. The same proof applies to $h_2$.

\begin{lemma}[Growth of iterated images]\label{tool:growth}
Let $T$ be a linear operator on a finite-dimensional space and $W$ a subspace.
Put $W_0=0$ and $W_j=\sum_{i=0}^{j-1}T^iW$. For $j\ge1$,
\[
 \dim W_j\le\dim W+(j-1)\big(\dim(W+TW)-\dim W\big).
\]
\end{lemma}
\begin{proof}
Since $W_{i+1}=W+TW_i$, the operator $T$ induces a surjection $W_i/W_{i-1}\to
W_{i+1}/W_i$ for $i\ge1$. Thus the successive increments in dimension are
nonincreasing. Bounding each increment after the first by the second gives the
assertion.
\end{proof}

\subargument{K2}{Two quadratic relations when one moment space has dimension five}
Suppose $h_1=5$ and put $W=E^2$, so $\dim(W+tW)=7$. Apply
Lemma~\ref{tool:growth} to multiplication by $t$ in the quotient algebra.
Since $E\subset W$, \stepref{J1} gives
\[
 12=\dim W_4\le\dim W+3(7-\dim W),\qquad \dim W\le4.
\]
As $E^2=E$ was excluded in \stepref{K1}, we have $\dim E^2=4$.

On each irreducible component we may fix constant coordinates in which $u_1$
is a unit at a general point. Divide the other two coordinates by $u_1$ and
denote the results by $x,y$, so $E=\spanv(1,x,y)$. Two independent ternary
quadrics $Q_1,Q_2$ vanish at $(1,x,y)$ in $A$. They cannot have a common
linear factor $L$. Otherwise $b=L(1,x,y)$ would be nonzero with $bE=\C b$, as
in \stepref{J4}. Then $b$ would be nonconstant and $bEF=bF\subset EF$,
contradicting \stepref{J3}.

\runin{Local parameters at each root}
Choosing the two-dimensional space spanned by the quadrics costs $2(6-2)=8$
parameters. The quadrics are coprime, so their common projective zero set is
finite. At a root $\tau$ of $G$ of multiplicity $m$, the constant terms of
$x,y$ in $t-\tau$ must form one of the common affine zeros. If one affine
gradient is nonzero, compare the coefficients of orders one through $m-1$ in
the corresponding equation. At each order the same nonzero linear form acts on
the two new coefficients. Thus there are at most $m-1$ additional parameters.

If both gradients vanish at some common zero, translation to the origin makes
the two affine equations coprime homogeneous binary quadrics. The origin is
then the only common zero. At every root of multiplicity $m$ the translated
coordinates must both vanish to order at least $\lceil m/2\rceil$. Otherwise
their coefficients at the smaller order of vanishing would give a nonzero
common zero of the two quadrics. All quadratic products of the translated
coordinates would consequently vanish in $A$, forcing $E^2=E$, a
contradiction.

\runin{Recovering the matrix}
Including the positions of the roots, the local data have at most $\sum m=12$
parameters. Once $D_4$ is chosen, the equation $Du=0$ in $A$ determines
$D_0,\ldots,D_3$ uniquely row by row, by the direct sum of $E,tE,t^2E,t^3E$ in
\stepref{J1}. Hence
\[
 \dim\{D\}\le8+12+9=29,\qquad \dim\{(D,c)\}\le29+5+5=39 .
\]
The same bound holds if $h_2=5$. On all remaining components we may therefore
assume $h_1,h_2\le4$. By \stepref{J4}, it suffices to prove $\dim\{D\}\le32$.

\subsection{Block triangular matrices for arbitrary root multiplicities}

\subargument{H1}{Fixed lines in the domain and range}
Suppose $D(t)$ maps a fixed line into another fixed line for all $t$, or
$D^\top$ has this property. After transposing if necessary and making constant
changes of basis, we may write
\[
 D=\begin{pmatrix}q&p\\0&B\end{pmatrix},\qquad
 \operatorname{adj}D=\begin{pmatrix}\Delta&-p B^\#\\0&q B^\#\end{pmatrix},
 \qquad \Delta=\det B,\quad B^\#=\operatorname{adj}B.
\]
The two lines contribute four parameters in all. Once they are chosen, fix
complementary bases locally. Let $V\subset S_4$ be the span of the entries of
$B$. They have no common root, since $D$ would have rank at most one there.
By~\eqref{mom:shifts}, $B_1$ annihilates $V+tV$, so $\dim(V+tV)\le5$. By
\stepref{J0}, $\dim V$ is either two or three. Indeed, dimension one would
give a common root, and dimension four would force equality in the growth
estimate and hence a common linear factor.

\runin{Two independent entries}
Choosing the two-dimensional span of the coefficient matrices of $B$ in the
four-dimensional matrix space takes four parameters. On the corresponding
projective line the determinant restricts to a nonzero quadratic. Thus we may
choose a rank-one matrix in this span, with only finitely many choices of its
direction even in the double-root case. The image of its kernel line under the
entire span is a fixed line, determined by applying any invertible member of
the span. Neither line costs additional parameters. We may now take $B$ upper
triangular. Its entry $B_{11}$ is not identically zero and can be used as one
of the two arbitrary quartics. Denote it by $f$ and the first entry of $p$ by
$p_1$. By~\eqref{mom:shifts}, the nonzero functional $A_3$ annihilates
$q,p_1,f$ and their multiples by $t$. Vanishing of the corresponding
determinant of order six is a proper condition, since the choice $1,t^2,t^4$
gives a nonzero determinant. We count first in the full coefficient space and
then restrict to the open set where the leading coefficient is invertible.
Thus
\[
 \dim\{D\}\le4+4+5\cdot5-1=32 .
\]

\runin{Three independent entries}
The coefficient matrices of $B$ span a hyperplane. If its defining $2\times2$
matrix is invertible, the hyperplane can be put in the form of the symmetric
matrices, and its choice takes three parameters. If the defining matrix has
rank one, the hyperplane can be put in upper triangular form, and its choice
takes two parameters. Once the hyperplane is fixed, the three independent
quartics have fifteen parameters. The condition $\dim(V+tV)\le5$ removes at
least one by the same determinant test. Thus $\dim\{B\}\le17$ in the symmetric
case and $\dim\{B\}\le16$ in the upper triangular case.

\subargument{H2}{Restrictions on the first row from the adjugate}
If $\Delta\in qV$, then $q\mid\Delta$, so for fixed $B$ only the scale of $q$
varies. Hence $\dim\{D\}\le4+17+1+10=32$. Otherwise $\Delta$ and $qV$ span a
four-dimensional space. Since $s=5$, we have a relation
\[
 p B^\# l=\gamma\Delta+qL,\qquad [l]\in\mathbb P^1,\quad \gamma\in\C,\quad L\in V.
\]
Choose a representative of $[l]$ in an affine chart. Let $g_0$ be the greatest
common divisor of the two entries of $B^\#l$, with $\rho=\deg g_0$. Since
$BB^\#l=\Delta l$, we have $g_0\mid\Delta$. The kernel of $p\mapsto pB^\#l$
consists of the multiples by $S_\rho$ of the row obtained by interchanging the
entries of $B^\#l/g_0$ and changing one sign. This follows from coprimality of
the two forms. The kernel thus has dimension $\rho+1$.

If $\rho=0$, the choices of $[l]$ and $p$ together contribute at most
$1+1+4=6$ parameters, so $\dim\{D\}\le4+17+5+6=32$. If $\rho>0$, there are
only finitely many choices of $[l]$ for fixed $B$. Indeed, at any root of
$g_0$ the matrix $B^\#$ is nonzero and $l$ lies on its kernel line. Put
\[
  g_1=\gcd(g_0,q),\quad \sigma=\deg g_1,\quad e=\rho-\sigma,
  \qquad d=\dim\{L\in V:g_0/g_1\mid L\}.
\]
The direction of $g_1$ has only finitely many choices, so $q$ contributes at
most $5-\sigma$ parameters. The right hand side of the relation for $p$
requires $g_0/g_1\mid L$. Consequently
\[
 \dim\{D\}\le 4+\dim\{B\}+(5-\sigma)+(\rho+1)+1+d
             =11+\dim\{B\}+e+d .
\]
Since $d\le5-e$, this suffices whenever $\dim\{B\}\le16$. The same bound on
$\dim\{B\}$ holds in the symmetric case if $\rho\ge3$. Indeed, fix the
hyperplane, $[l]$ and a common cubic factor. Divisibility of both components
of $B^\#l$ by this cubic imposes six independent linear conditions, since the
images of $l$ under the symmetric $2\times2$ matrices span the plane.
Restoring the four parameters for the direction and the cubic yields
$18-6+4=16$. For the remaining case $\rho\le2$, we have $d\le3$ if $e=0$ and
$d\le2$ if $e>0$, since $V$ has no common root. In both cases $e+d\le4$, so
$\dim\{D\}\le32$.

It remains to consider matrices for which neither $D$ nor $D^\top$ maps a
fixed line into a fixed line.

\section{Rank-one directions in a five-dimensional matrix space}\label{sec:mult}
\begin{proposition}\label{term:simple}
If, for general parameters, $\rank D\ge2$ at every point, then $s=r=5$ and
$\dim\overline{\{(D,c)\}}\le40$.
\end{proposition}

By \stepref{J4}, \stepref{K2} and \stepref{H2}, we may assume $h_1,h_2\le4$
and that neither $D$ nor $D^\top$ maps a fixed line into a fixed line. We
continue to work in the quotient algebra $A=\C[t]/(G)$, with $G=\det D$,
keeping all $m$ coefficients at each root of multiplicity $m$.

\subsection{Dimensions of products and lines of rank-one matrices}

\subargument{R2}{Principal ideals}
For $z\in A$ write
\[
  d(z)=\dim zA=\dim A/\operatorname{Ann}(z)
       =12-\deg\gcd(z,G).
\]
Here $\operatorname{Ann}(z)$ is the ideal of elements $x$ with $xz=0$. If
$z\ne0$, then $z,tz,\ldots,t^{d(z)-1}z$ form a basis of $zA$. For $0\ne z\in
EF$, \stepref{J1} gives $\ell(z)=\ell(tz)=\ell(t^2z)=0$. Hence $d(z)\ge4$,
since otherwise $\ell(zA)=0$ would contradict nondegeneracy of the pairing.

In fact $d(e)\ge5$ for $0\ne e\in E$. Suppose $d(e)=4$. On $eA$ the three
functionals $x\mapsto\ell(t^j x)$ for $j=0,1,2$ are independent. Otherwise a
nonzero polynomial $p$ of degree at most two would satisfy $\ell(peA)=0$,
forcing $pe=0$ in contradiction to the basis above. Thus $eF=\C e$. In
$A/\operatorname{Ann}(e)$ the vector $v$ is therefore a constant vector $v_0$
with first coordinate one. Since $D^\top v=0$, all three entries of $D^\top
v_0$ are divisible by the quartic $G/\gcd(e,G)$, giving the fixed lines of
\stepref{H1}. Likewise $d(f)\ge5$ for $0\ne f\in F$. Moreover,
\[
        \dim eF\ge2,\qquad \dim fE\ge2 ,
\]
Indeed, if $\dim eF=1$, then by \stepref{J1} the space $eA=eF+teF+t^2eF+t^3eF$
has dimension at most four. The same argument applies to $fE$.

\runin{Exclusion of binary quadratic relations}
Suppose $0\ne e\in E$, $0\ne f\in F$ and $ef=0$. Then
$eA\subset\operatorname{Ann}(f)$, whence $d(e)+d(f)\le12$ and each dimension
lies between five and seven. We have $\dim eF=\dim fE=2$. In
$A_f=A/\operatorname{Ann}(f)$ the image $E_f$ of $E$ has dimension two and
contains $1$. Write $E_f=\spanv(1,x)$. We claim that $1,x,x^2$ are
independent. Otherwise the minimal polynomial of $x$ would be quadratic. If it
had distinct roots, $A_f$ would split into two nonzero eigenspaces.
Subtracting a suitable root from $x$ would give a multiplication operator of
rank at most $\lfloor d(f)/2\rfloor$. For a double root, subtracting it would
give a square-zero operator, with the same rank bound. In both cases the
linear isomorphism $A_f\simeq fA$ given by multiplication by $f$ would yield
an $e'\in E$ with $0\ne fe'$ and $d(fe')\le3$, contrary to the first bound in
this step. Thus no nonzero homogeneous binary quadratic vanishes on any basis
of $E_f$. The assertion is symmetric in the two sides.

\subargument{R3}{The five-dimensional space of coefficients and its rank-one directions}
Let $N$ be the space of constant matrices spanned by the coefficients of
$\operatorname{adj}D$, so $\dim N=s=5$. For any linear functional $L$ on
matrices,
\[
 L|_N=0\quad\Longleftrightarrow\quad L(uv^\top)=0\text{ in }A.
\]
This follows since $w$ is a unit and the adjugate has degree at most eight.
Hence $uv^\top\in N\otimes A$, and $N$ is the smallest constant subspace with
this property. Let $Z\subset\mathbb P N$ be the scheme of rank-one directions
cut out by the $2\times2$ minors.

\runin{The scheme $Z$ contains no line}
On a projective line of rank-one matrices the matrices share one factor, since
otherwise the sum of two independent members would have rank two. After
transposing if necessary, suppose $N$ contains $u_*\otimes V$ for a constant
vector $u_*$ and a two-dimensional space $V$. Projecting the first factor onto
the two-dimensional quotient by $\C u_*$ gives a matrix space of dimension at
most three. Correspondingly there is a two-dimensional subspace $E'\subset E$
with $\dim E'F\le3$. Indeed, evaluating two independent linear functionals
annihilating $u_*$ on $u$ gives a basis of $E'$, and the six projected entries
span $E'F$.

Put $I=E'A$ and choose a general basis $a,b$ of $E'$. At every root of $G$, a
general linear combination attains the minimum order of vanishing among the
elements of $E'$. Hence $aA=bA=I$. If $\dim I\le8$, then modulo $I$ the vector
$u$ is a multiple of $u_*$. The multiplier is a unit since the first
coordinate of $u$ is one. Thus the three components of $D(t)u_*$ have a common
divisor of degree at least four, contrary to our exclusion of fixed lines.
Hence $\dim I\ge9$.

Put $A'=A/\operatorname{Ann}(a)$ and let $\psi\in A'$ be the preimage of $b$
under the isomorphism $A'\simeq I$ given by multiplication by $a$. Thus
$a\widetilde\psi=b$ for any lift $\widetilde\psi$. This is an $A$-module
isomorphism, so the image $\bar f$ of $f\in F$ satisfies $\dim\bar f
A'=d(af)$. The image $F'$ of $F$ in $A'$ still has dimension three. Indeed,
any nonzero $f\in F$ with zero image would satisfy $d(f)\le12-\dim I\le3$. It
follows that $aF=E'F$ and $\psi F'\subset F'$. Since $\psi$ is nonconstant and
$1\in F'$, its minimal polynomial has degree two or three.

In degree two, choose a root $\lambda$ such that multiplication by
$\psi-\lambda$ on $F'$ has rank one. For distinct roots take the eigenvalue
with larger eigenspace. For a double root the nonzero square-zero operator on
a three-dimensional space has rank one. This gives $\dim (b-\lambda a)F=1$,
contrary to \stepref{R2}.

In degree three, $F'=\C[\psi]$. Decompose $A'$ into generalized eigenspaces
for multiplication by $\psi$. For each root $\lambda$ of multiplicity $r$ of
the minimal polynomial, the Chinese remainder theorem gives an element of $F'$
equal to $(\psi-\lambda)^{r-1}$ on the corresponding summand and zero
elsewhere. Its multiplication rank on $A'$ is at least four, since it comes
from some $f\in F$ with $0\ne af\in EF$. The summand therefore has at least
four Jordan blocks of size $r$. Summing over the roots gives $\dim A'\ge4\sum
r=12$. Thus $A'=A$ and $F=\C[\psi]$. The nonconstant $\psi$ preserves $EF$,
contrary to \stepref{J3}.

\subsection{Alignment of the left and right factors}

\begin{lemma}[Pairing a subspace and its image]\label{tool:pair}
Let $B\subset A$ be vector spaces with $\dim A=2n$ and $\dim B=n\ge3$. Let $H$
and $L$ be nondegenerate symmetric bilinear forms on $A$ and $B$,
respectively. Suppose $T$ is a linear operator on $A$ whose eigenspaces have
dimension at most one, and $TB\not\subset B$. If there exist constants
$c_0,c_1,c_2$ such that
\[
 H(T^i x,T^j y)=c_{i+j} L(x,y),\qquad x,y\in B,\quad i,j\in\{0,1\},
\]
then $A=B\oplus TB$.
\end{lemma}
\begin{proof}
Put $W=B+TB$. Since $\dim W>n$, the space $W$ cannot be totally isotropic, so
the $c_i$ are not all zero. If $b,Tb\in B$, pair $Tb$ with $x$ and $Tx$ for
all $x\in B$. Nondegeneracy of $L$ gives
\[
 c_0 Tb=c_1 b,\qquad c_1 Tb=c_2 b .
\]
Such $b$ form a space of dimension at most one. This dimension equals the
nullity of the map $B\oplus B\to W$, $(x,y)\mapsto x+Ty$. Thus $\dim
W\ge2n-1$. The radical of $H|_W$ is $W\cap W^\perp$, so the restriction has
rank at least $2\dim W-2n\ge2n-2>n$. Its pullback to $B\oplus B$ has matrix
\[
  \begin{pmatrix}c_0&c_1\\c_1&c_2\end{pmatrix}\otimes [L] .
\]
The possible ranks are $0,n,2n$. The rank must therefore be $2n$, proving the assertion.
\end{proof}

\subargument{R4}{Excluding a finite intersection}
Suppose $Z$ is finite. It is a proper intersection of the Segre variety
$\mathbb P^2\times\mathbb P^2$ with a linear space of codimension four. Its
length, including multiplicities, is six, the coefficient of $x^2y^2$ in
$(x+y)^4$, where $x,y$ are the two hyperplane classes. Indeed, the Segre
variety is smooth of dimension four, and the four linear equations form a
system of parameters at each intersection point, hence a regular sequence. The
local intersection multiplicity equals the length of the corresponding
quotient ring \cite{Hart,Fulton}. For the subalgebra $B\subset A$ generated by
$E,F$, we have
\[
                    5\le\dim B\le6 .
\]
The lower bound follows from $EF\subset B$. For the upper bound, work in the
chart with upper left entry one, using $u_1=v_1=1$. Substituting $uv^\top$ for
the matrix coordinates satisfies all equations of $Z$, including the
$2\times2$ minors and the linear equations of $N$. The resulting image of the
coordinate ring is precisely $B$, so the length bound applies even at
nonreduced points.

If $\dim B=5$, then $B=EF$, contrary to \stepref{J3}. Suppose $\dim B=6$ and
let $\lambda$ be a nonzero functional on $B$ with kernel $EF$. The pairing
$\lambda(xy)$ is nondegenerate. Otherwise some nonzero $b$ would satisfy
$bB\subset EF$. By \stepref{J3} it would be constant, whereas no nonzero
constant has this property. By \stepref{J1} there are constants $c_0,c_1,c_2$
such that
\[
                \ell(t^j b)=c_j\lambda(b),\qquad b\in B,\quad j=0,1,2 .
\]
Apply Lemma~\ref{tool:pair} with $H(x,y)=\ell(xy)$, $L(x,y)=\lambda(xy)$ and
$T$ multiplication by $t$. The inclusion $tB\subset B$ would give $A=B$ since
$1\in B$. Moreover, $\ker(T-\alpha I)$ consists of the residue classes
annihilated by $t-\alpha$ modulo $G$, a space of dimension at most one.
Consequently
\[
                         A=B\oplus tB .
\]

Since $c$ is invertible, $h_1>0$. By \stepref{K1}, there is a nonzero matrix
polynomial $X_0+tX_1$ such that $uv^\top(X_0+tX_1)$ is symmetric in $A$. The
entries of $uv^\top$ lie in $B$, so the two coefficients give symmetric
matrices separately. Choose a nonzero coefficient $X$. Then every member of
$NX$ is symmetric and $DX^\top=XD^\top$. If $X$ has rank one or two, $D$ maps
$\im X^\top$ into $\im X$. Rank one gives fixed lines directly, and in rank
two the annihilators give fixed lines for the transpose. If $X$ is invertible,
$NX$ is a hyperplane in the symmetric matrices. Its rank-one directions are
given by a single quadratic equation in the projective plane, so there are
infinitely many. This rules out a finite intersection.

\subargument{R5}{The case of nonvanishing products}
Assume $ef\ne0$ whenever $0\ne e\in E$ and $0\ne f\in F$. Equivalently, there
are no nonzero $x,y$ with $x^\top N y=0$. Choose an irreducible curve in $Z$.
Neither projection of this curve is a point, since two distinct matrices with
a common factor would give a line excluded by \stepref{R3}. Neither projection
lies on a line. For instance, if the left projection did, there would be a
nonzero $x$ with $x^\top M=0$ for every $M$ on the curve. These matrices span
a space of dimension at least three, since otherwise the curve itself would be
a line. Thus $\dim x^\top N\le2$, and a nonzero $y$ annihilating this space
gives a contradiction. The right projection is handled in the same way.

We may therefore choose five points successively on the curve so that any
three factors on either side are independent. At each choice it suffices to
avoid the lines joining the previously chosen pairs. The five matrices are
independent. Indeed, a linear combination of $k$ of them with all coefficients
nonzero has rank at least $2\min(k,3)-k>0$ for $1\le k\le5$, by the rank
inequality for the product of the two factor matrices.

Use these five matrices as a basis. After changes of coordinates and
rescaling, the first three are the diagonal matrix units, the fourth is the
all-ones matrix and the fifth is $ab^\top$. The coordinates of $a$ are nonzero
and pairwise distinct, and likewise for $b$. The off-diagonal entries of a
member of $N$ have the form $p+q a_i b_j$. Rank one requires
\[
 \prod_{(i,j)=(1,2),(2,3),(3,1)}(p+qa_i b_j)
 =
 \prod_{(i,j)=(1,3),(2,1),(3,2)}(p+qa_i b_j).
\]
This equality must hold identically. Otherwise there would be only finitely
many possible $[p:q]$. If all off-diagonal entries are nonzero, they determine
the diagonal entries of a rank-one matrix uniquely. A zero off-diagonal entry
would force an entire row or column to vanish, so another off-diagonal entry
in that row or column would also vanish, contradicting the distinctness of the
coordinates. There are only three further rank-one directions among the
diagonal matrices. This would contradict \stepref{R4}.

Comparing factors, $a_1 b_2$ can match only $a_2 b_1$. Cyclic permutation now
gives proportionality of $a,b$. Thus $N$ is a hyperplane in the symmetric
matrices. Its restriction to the rank-one symmetric matrices gives a smooth
conic, since a reducible conic could not contain the five points above with no
three collinear.

\subargument{R6}{The case of a vanishing product}
Suppose $0\ne e\in E$, $0\ne f\in F$ and $ef=0$. Write $e=x^\top u,f=y^\top
v$. Set $U_0=\ker x^\top,V_0=\ker y^\top$ and
\[
  N_L=\{M\in N:My=0\},\qquad N_R=\{M\in N:x^\top M=0\}.
\]
The maps $M\mapsto My$ and $M\mapsto x^\top M$ have ranks $\dim fE$ and $\dim
eF$, respectively, both two by \stepref{R2}. Hence $N_L,N_R$ each have
dimension three. Since $x^\top N y=0$, every complex rank-one matrix in $N$
belongs to one of them. We do not assume that these matrices span $N$.

By \stepref{R4}, after interchanging the two sides we may suppose that
$\mathbb P N_L$ contains infinitely many rank-one directions. The quadratic
minors defining rank one in this plane must have a common irreducible factor.
By \stepref{R3} there is no line, so their common zero set is a smooth conic.
A homogeneous quadratic parametrization of the conic gives a matrix whose
entries are quadrics with no common factor. Divide a nonzero column by the
greatest common divisor of its entries. Every other column is a polynomial
multiple of the resulting primitive vector. The matrix thus factors as an
outer product of two homogeneous vectors. Their degrees sum to two, and
neither is constant since a common factor would give a line of rank-one
matrices. Both vectors are therefore linear. The rank-one directions spanning
$N_L$ form the graph of an isomorphism of projective lines. Denote the span of
the left factors by $U_1$. The right factors span $V_0$.

\runin{The case $U_1\ne U_0$}
The intersection $N_L\cap N_R$ has dimension at least one. Each nonzero member
has all its columns on the line $U_1\cap U_0$ and hence has rank one. By
\stepref{R3}, the intersection has dimension exactly one and $N=N_L+N_R$. Take
coordinates in which the common direction is represented by $E_{11}$, $U_0$ is
the first two-coordinate plane, and $U_1,V_0$ are both spanned by the first
and third coordinate vectors in their respective spaces. Using the isomorphism
above we can further arrange that
\[
 N_L=\spanv(E_{11},E_{13}+E_{31},E_{33}),\qquad
 u=(u_1,u_2,e)^\top,\quad v=(v_1,f,v_3)^\top .
\]
Here $e,f$ may be rescaled by nonzero constants. Every member of $N_R$ has
zero third row, and the kernel of projection onto the second column is $\C
E_{11}$. Its first two rows must therefore have the form
\[
       \begin{pmatrix}p&q&aq+br\\cq+dr&r&gq+hr\end{pmatrix}
             \qquad(p,q,r\in\C).
\]
Decomposing $uv^\top$ accordingly gives $q=u_1 f,r=u_2 f$ and
\[
 u_2 v_1=(c u_1+d u_2)f,\quad
 u_1 v_3-e v_1=(a u_1+b u_2)f,\quad
 u_2 v_3=(g u_1+h u_2)f.
\]
Since $ef=0$, the first equation yields $e u_2 v_1=0$. Eliminating $v_3$ gives
\[
     f\big[u_1(g u_1+h u_2)-u_2(a u_1+b u_2)\big]=0 .
\]
As $u_1,u_2$ form a basis of $E_f$ in $A_f$, \stepref{R2} gives $g=b=0,h=a$.
The third column of every member of $N_R$ is thus $a$ times its second column.
This space also lies in a $2\times2$ block in suitable bases. Its rank-one
directions are defined by the determinant on a plane and form a smooth conic
since there is no line.

The two projective line isomorphisms agree at their common point and extend to
a single projective linear isomorphism between the two projective planes.
Choose the same representative and image for the common point, then add a
basis vector and prescribe its image on each of the two lines. The resulting
linear map is invertible since the two planes spanned by the factors on each
side are distinct. With this identification, $N$ is spanned by $zz^\top$ with
$[z]$ on two intersecting lines.

\subargument{R7}{A double line when the three-dimensional spaces coincide}
If $U_1=U_0$, then $N_L=N_R$. We may identify this common space with the
symmetric matrices supported on the upper left $2\times2$ block and write
\[
       u=(u_1,u_2,e)^\top,\qquad v=(v_1,v_2,f)^\top .
\]
The maps $M\mapsto My$ and $M\mapsto x^\top M$ on $N$ have the same kernel.
Hence their coordinate functionals span the same space. Evaluation on
$uv^\top$ yields $eF=fE$. Since $1\in E\cap F$, the elements $e,f$ generate
the same ideal in $A$. Thus $ef=0$ implies $e^2=f^2=0$.

At each root the first two entries of each vector form a nonzero pair, and the
two pairs have the same direction. A common change of basis in the two planes
makes both $u_1,v_1$ units. Dividing by these units and relabelling, write
\[
       u=(1,z,e)^\top,\qquad v=(1,w,f)^\top .
\]
This multiplies $E,F$ separately by units, and $EF,eF,fE$ by the same unit,
preserving $eF=fE$. Any unit multiple of $uv^\top$ satisfies the same constant
linear equations, so $N$ is unchanged. Multiplication by a unit also preserves
annihilator ideals. In the quotient algebra the three quadratic products of
two coordinates are multiplied by the same unit, preserving the independence
from \stepref{R2}.

The difference between entries $(2,1)$ and $(1,2)$ vanishes on $N_L=N_R$, so
$z-w\in eF=fE$. Thus $ez=ew$, and $f\in eF=\spanv(e,ez)$ gives
$f=e(\alpha+\beta z)$. In $A/\operatorname{Ann}(e)$ we have $f=0$ and $w=z$,
so $1,w$ form a basis of the image of $F$. By \stepref{R2}, $e,ez,ez^2$ are
independent. Since $fz$ also lies in $eF$, it follows that $\beta=0$.

We obtain $f=\alpha e$ and $w=z+ce+dez$. Multiplication of $v$ by the unit
$1-de$ gives $(1-de,z+ce,\alpha e)^\top$, an invertible constant linear
transformation of $u$. After identifying the two sides, $N$ is again a
hyperplane in the symmetric matrices, now with entry $(3,3)$ equal to zero.
The corresponding conic is a double line. This case requires a multiple root,
since $e\ne0$ and $e^2=0$.

\subsection{Three types of hyperplanes in the symmetric matrices}

\subargument{R8}{A quadratic equation after identifying the factors}
By \steprange{R5}{R7}, after choosing a projective identification of the two
factors at a cost of at most eight parameters, $N$ is a hyperplane in the
symmetric matrices. All coefficients of $\operatorname{adj}D$ lie in $N$, so
$D^{-1}$ and $D$ are symmetric. Hence $h_1=h_2=h$. Represent the hyperplane by
a nonzero symmetric matrix $T$, so that
\[
                   \tr(T\operatorname{adj}D)=0.
\]
The corresponding conic $\mathcal Q$ is defined by $z^\top Tz=0$. For $T$ of
rank one, two or three, the choice of this conic requires at most two, four or
five parameters, respectively. In each case we fix the conic and choose
adapted constant bases.

\runin{A double line}
Here $D_{11}D_{22}=D_{12}^2$, and the upper left block has the form
\[
         g\begin{pmatrix}a^2&ab\\ab&b^2\end{pmatrix},
       \qquad a,b\in S_j,\quad g\in S_{4-2j},\qquad 0\le j\le2 .
\]
This follows by extracting the common factor and applying unique
factorization, and holds also if one diagonal entry vanishes. The block cannot
be zero since $\det D\not\equiv0$. Removing one scale leaves at most
$2(j+1)+(5-2j)-1=6$ parameters. The other three entries are arbitrary, giving
$\dim\{D\}\le8+2+6+15=31$.

\subargument{R9}{Two distinct lines}
We may arrange that $D_{13}D_{23}=D_{12}D_{33}$. Thus
\[
 D=\begin{pmatrix}
      X&ac&ad\\ ac&Y&bc\\ ad&bc&bd
    \end{pmatrix},\qquad
 a,b\in S_j,\quad c,d\in S_{4-j},\quad X,Y\in S_4 .
\]
Indeed, apply the primitive column argument of \stepref{R6} to the nonzero block $\left(\begin{smallmatrix}D_{12}&D_{13}\\D_{23}&D_{33}\end{smallmatrix}\right)$. If $j=0$, then $D(b,0,-a)^\top$ always lies on the first coordinate axis. For $j=4$ the same argument applies to $D(0,d,-c)^\top$ and the second axis. Both cases were treated in \stepref{H1}.

For each remaining $j$ the parameter space is irreducible of dimension
$2(j+1)+2(5-j)+10=22$. The two vectors may be rescaled by reciprocal factors,
so $\dim\{D\}\le8+4+22-1=33$. This suffices for $h\le3$. Since $h\ge4$ is a
rank condition on the moment equations, it remains to show that it defines a
proper closed subset of each parameter space, reducing the dimension by at
least one.

\runin{The moment dimension at a general point}
Interchanging the first two coordinates reduces $j=3$ to $j=1$. For $j=1,2$
choose general $a,b,c,d$, so the pairs $a,b$ and $c,d$ and $b,d$ are coprime.
We have
\[
     \det D=(Xb-a^2d)(Yd-bc^2)=G_1G_2 ,
\]
For general $X,Y$ the roots of $G_1,G_2$ are simple and the two sets of roots
are disjoint. Indeed, $G_1$ does not vanish at the roots of $b$. At any other
fixed point, vanishing of the value and first derivative imposes two
independent conditions on $X$, so a general $G_1$ has no multiple root. Choose
$Y$ similarly, also requiring $G_2$ to avoid the roots of $G_1$. Both factors
may be taken nonzero at infinity. We use only the dimension formula in
\stepref{K1}, which requires just the factorization and direct sums of
\stepref{J1}. Thus the computation for a general $D$ does not require a prior
choice of invertible $c$.

At the two sets of roots the right kernels are generated by $(b,0,-a)^\top$
and $(0,d,-c)^\top$, respectively. By \stepref{K1}, $h$ is the dimension of
the space of sextuples of linear forms $p_{ij}$ satisfying
\[
  G_1\mid p_{11}b^2-p_{13}ab+p_{33}a^2,\qquad
  G_2\mid p_{22}d^2-p_{23}cd+p_{33}c^2,
       \qquad p_{ij}\in S_1\quad(i\le j).
\]
Indeed, $E^2+tE^2$ is the column space obtained by evaluating the six
symmetric square coordinates and their multiples by $t$ at the twelve roots.
Rescaling the kernel vector at each root preserves the rank. The form $p_{12}$
is always free.

If $j=2$, both dividends have degree five and both divisors have degree six,
so the dividends vanish. There is no relation with linear coefficients among
$a^2,ab,b^2$ for coprime quadratics $a,b$, as one sees by reducing modulo $a$
and $b$ in turn. The same holds for $c,d$. Hence $h=2$.

If $j=1$, the first dividend is cubic and must again vanish. The second
dividend and $G_2$ both have degree seven. If the dividend were a nonzero
multiple of $G_2$, moving the term $bc^2$ to the other side and using $b\in
S_1$ would give $Yd\in d^2S_1+cdS_1+c^2S_1$. Reduction modulo $d$ forces the
coefficient of $c^2$ to vanish, since $c,d$ are coprime cubics. Thus $Y\in
dS_1+cS_1$, a four-dimensional space which does not contain a general $Y$. The
second dividend therefore vanishes as well, and coprimality gives
$p_{22}=p_{23}=p_{33}=0$. The remaining equation $p_{11}b=p_{13}a$ has a
one-dimensional solution space. Including $p_{12}$ gives $h=3$, proving that
the closed condition is proper.

\subsection{Smooth conics and cubic rational functions}

\subargument{R10}{Dimension and weights for a smooth conic}
Suppose $T$ is invertible. By a constant congruence we may take $T=I$. Write
$a,b,c$ for the diagonal entries of $D$ and $p,q,z$ for its off-diagonal
entries. Then $\tr(\operatorname{adj}D)=0$ becomes $ab+bc+ca-p^2-q^2-z^2=0$.
This quadratic form is nondegenerate, so a linear change of variables puts the
equation in the form $\sum_{j=1}^3 a_j b_j=0$, with $a_j,b_j\in S_4$.

If the $a_j$ are not all zero, let $d$ be the degree of their greatest common
divisor. The three forms then require at most $d+3(5-d)$ parameters. After
removing the common divisor, a nonzero member and a general linear combination
are coprime, since the latter can avoid the finitely many roots of the former.
Their multiples by $S_4$ together span $S_{8-d}$, since the two spaces
intersect in the multiples of their product by $S_d$. Thus the $b_j$ satisfy
$9-d$ independent linear conditions. The six entries together contribute at
most
\[
       d+3(5-d)+15-(9-d)=21-d\le21
\]
parameters. When all $a_j$ vanish, the bound is fifteen. Restoring the
identification and the conic gives $\dim\{D\}\le8+5+21=34$. This suffices if
$h\le3$, leaving only $h=4$.

\runin{Parametrization in the quotient algebra}
Put the smooth conic in the form $z_1z_3=z_2^2$ and choose its parameter so
that the first coordinate is nonzero at all the finitely many roots. By
symmetry, the factorization in \stepref{J1} takes the form
\[
  \operatorname{adj}D=wuu^\top\pmod{G},\qquad
  u=(1,\lambda,\lambda^2)^\top,\quad w\in A^\times,\quad\lambda\in A .
\]
This identity holds in the algebra itself, since $u_1=1$ and $u_1u_3=u_2^2$.
We now have $E=F$ and $\dim E^2=5$. For a fixed conic we can choose the
parametrization in advance at a general point of each component. Changing the
parametrization acts on $\lambda$ by a fractional linear transformation.

Once the monic associate of $G$ and $\lambda$ are fixed, $w$ is determined up
to an overall scale. Indeed, under the pairing $[t^{11}](xy\bmod G)$ the
orthogonal complement of $E+tE+t^2E$ is precisely $wE$ by \stepref{J1}. If
$w'$ were another choice, $w'/w$ would preserve $E$ and hence $EF$, so it
would be constant by \stepref{J3}. Once $w$ is fixed, the residue class
uniquely determines $\operatorname{adj}D$ of degree at most eight. Since
$\det(\operatorname{adj}D)=G^2$ determines $G$ up to sign, the identity
$\operatorname{adj}(\operatorname{adj}D)=G D$ leaves at most finitely many
choices for $D$.

Recall that $U=[C^\top,L^\top]^\top$. Put $X=K(\sum_{i=0}^5a_i t^{-1-i})$ and
define $Y$ similarly using $b_i$. Row $j$ of $L$ consists of the entries of
$[t^{-1-j}](XDY-(XD)_+Y-X(DY)_+)$ read row by row, where the subscript $+$
denotes the part in nonnegative powers.

\subargument{R11}{The common factor of two relations linear in \texorpdfstring{$t$}{t}}
We list bidegrees in the order $t,z$. By \stepref{K1}, $h=4$ means that
substitution of $z=\lambda$ maps the ten-dimensional space of forms of
bidegree $(1,4)$ onto the eight-dimensional space $E^2+tE^2$ in $A$. Thus two
independent forms of bidegree $(1,4)$ vanish under substitution. Suppose they
have no common factor involving $t$. Remove their greatest common factor
$H(z)$ of degree $d$. The remaining forms are coprime and have intersection
number $2(4-d)$ on $\mathbb P^1\times\mathbb P^1$. On the other hand, for
every constant $\lambda_0$ the total length of the zeros of
$\lambda-\lambda_0$ along $G$ is at most three. Indeed, if
$\deg\gcd(G,\lambda-\lambda_0)\ge4$, every entry of
$D(t)(1,\lambda_0,\lambda_0^2)^\top$ would be divisible by this common factor,
giving the case of \stepref{H1}. Hence
\[
      \deg\gcd(G,H(\lambda))\le3d .
\]
Repeated factors are counted with their multiplicities, since at each root
$\min(m,sj)\le s\min(m,j)$. A factor at infinity is a unit in the affine
chart. Divide $G$ by this greatest common divisor. The two remaining forms
vanish at $(t,\lambda)$ modulo the resulting quotient, so their intersection
has length at least $12-3d$. Indeed, substitution maps the affine coordinate
ring of the intersection onto this quotient algebra, since $t$ alone generates
it. Thus $12-3d\le2(4-d)$, forcing $d=4$. But then the two remaining
independent linear forms in $t$ have no common zero, so $H(\lambda)=0$,
contrary to the independence of $1,\lambda,\ldots,\lambda^4$.

The greatest common divisor must therefore involve $t$ and have bidegree
$(1,b)$ for some $b\le3$. The two residual forms in $z$ alone are coprime and
generate the unit ideal after substitution in $A$. Hence there is a nonzero
form $P_*(t,z)$ of bidegree $(1,3)$ such that
\[
                      P_*(t,\lambda)=0\quad\text{in }A.
\]
Here we may multiply the common divisor by a form in $z$ alone to reach the indicated bidegree.

\runin{The roots of the determinant and the local coefficients}
Choosing $[P_*]$ takes at most seven parameters. Fix it and let $\tau$ be a
root of $G$ of multiplicity $m$. If $P_*(\tau,z)$ is not identically zero,
there are only finitely many choices for the constant term of $\lambda$ at
$\tau$. The position of the root and the remaining $m-1$ terms together
contribute at most $m$ parameters. If $P_*(\tau,z)$ vanishes identically,
$\tau$ itself has only finitely many choices, so the bound is again $m$. This
gives at most twelve parameters in all. By \stepref{R10},
\[
          \dim\{D\}\le8+5+7+12+1=33 .
\]
If $P_*$ is reducible, its choice costs at least one parameter less, since the
reducible forms constitute a proper closed subset. If $P_*$ is irreducible, it
defines $t=P(z)/Q(z)$ for coprime homogeneous cubics $P,Q$. At any root of
multiplicity $m\ge2$, comparison of the linear terms in $t-\tau$ in
$t=P(\lambda)/Q(\lambda)$ gives $(P/Q)'(\lambda(\tau))\lambda'(\tau)=1$.
Successive comparison then determines all higher coefficients uniquely. This
root contributes only one parameter, saving at least one. In either case
$\dim\{D\}\le32$. Only the case of twelve simple roots on the graph of an
irreducible equation of bidegree $(1,3)$ remains.

\subargument{R12}{Interpolation on the graph of a cubic rational function}
Write $\tau_i$ for the twelve roots and put $\lambda_i=\lambda(\tau_i)$,
$u_i=(1,\lambda_i,\lambda_i^2)^\top$. The $\lambda_i$ are distinct since the
$\tau_i$ are distinct. Partial fractions give nonzero weights $w_i$ such that
\begin{equation}\label{roots:res}
 D^{-1}=\sum_i\frac{R_i}{t-\tau_i},\qquad R_i=w_i u_i u_i^\top,\qquad
 \sum_i\tau_i^j R_i=0\quad(0\le j\le2).
\end{equation}
The three moment identities follow from $D^{-1}=O(t^{-4})$. Consider the interpolation matrix
\begin{equation}\label{roots:interp}
 A_*=[u_i^\top,\tau_i u_i^\top,\tau_i^2 u_i^\top,\tau_i^3 u_i^\top]_{i=1}^{12}.
\end{equation}

Fix the parametrization of the smooth conic and the identification of the two
factors. Let $\Gamma$ be the graph of $t=P(\lambda)/Q(\lambda)$ for coprime
homogeneous cubics $P,Q$. Restriction to $\Gamma$ sends forms of bidegree
$(a,b)$ to binary forms of degree $3a+b$. Its kernel consists precisely of the
equation of the graph times the forms of bidegree $(a-1,b-3)$, with a negative
degree indicating the zero space. Thus
\[
\begin{array}{c|ccc}
(a,b)&(3,2)&(2,4)&(1,4)\\\hline
\dim\text{ source}&12&15&10\\
\dim\text{ kernel}&0&4&2\\
\dim\text{ image}&12&11&8
\end{array}
\]
All three restrictions are surjective. Choose twelve distinct finite
$\lambda_i$ such that $Q(\lambda_i)\ne0$ and the
$\tau_i=P(\lambda_i)/Q(\lambda_i)$ are distinct. The first column shows
that~\eqref{roots:interp} is invertible, and the third gives $h_1=h_2=4$. By
the second column and Lagrange interpolation, all nonzero solutions for the
weights in~\eqref{roots:res} have the form
\[
 w_i=\kappa\,\frac{Q(\lambda_i)^2}{\prod_{j\ne i}(\lambda_i-\lambda_j)},\qquad
 \kappa\ne0 .
\]

Conversely, every graph and set of points in this open set give a matrix of
the required type. Put $S=\sum_i R_i/(t-\tau_i)$. The matrix
$S_4=\sum_i\tau_i^3R_i$ is invertible, since the invertible matrix
$A_*^\top\diag(w_i)A_*$ has $S_4$ in each block on the block antidiagonal and
zero blocks on one side of it. Set $D_4=S_4^{-1}$ and solve $D(\tau_i)u_i=0$
row by row using~\eqref{roots:interp}. Then $DS$ has no poles and tends to the
identity at infinity, so $DS=I$. Thus $\det D$ has precisely these twelve
simple roots. By \stepref{K1} and the third column of the table, each of the
two moment systems has a four-dimensional kernel.

Varying the cubic rational function, the ordered points, the scale of the
weights and the constant bases on both sides gives an irreducible parameter
space. The two sets of moments are kernels of systems of constant rank, so the
closure of the total image is irreducible. Counting the identification, the
conic, the graph, the ordered points, the scale and the two spaces of moments
gives the bound
\[
                    8+5+7+12+1+4+4=41.
\]
It therefore suffices to exhibit a point at which a minor of $U$ of order six is nonzero.

\runin{An example with integer coefficients}
The moment equations imply that the highest power in $(XD)_-$ is at most $-3$,
so $(XD)_-Y$ does not contribute to the first three rows of $L$. In
particular, writing the third row of $L$ as a $3\times3$ matrix $L_2$, we have
\[
 L_2=-\sum_{j=0}^3 K(a_{j+2})P_j,\qquad
 P_j=[t^j](DY)_+=\sum_{i=0}^{3-j}D_{i+j+1}K(b_i).
\]
Take
\[
 M=\begin{pmatrix}0&1&0\\0&0&1\\t&0&0\end{pmatrix},\quad
 D=(t^4+1)I+t^2M+M^2
  =\begin{pmatrix}t^4+1&t^2&1\\t&t^4+1&t^2\\t^3&t&t^4+1\end{pmatrix}.
\]
The determinant is
\[
 G=t^{12}+3t^8-2t^7+3t^4-3t^3+t^2+1 .
\]
Modulo two its derivative is $t^2$ and its constant term is one. Hence in
characteristic zero it has twelve distinct nonzero roots. At each root $\tau$,
the matrix $M(\tau)$ has three distinct eigenvalues $\lambda$ satisfying
$\lambda^3=\tau$. Exactly one satisfies $\tau^4+1+\tau^2\lambda+\lambda^2=0$,
since $D(\tau)$ has rank two. The corresponding right and left kernel vectors
are $(1,\lambda,\lambda^2)^\top$ and $(\lambda^2,\lambda,1)^\top$,
respectively. Reversing the rows of $D$ aligns the two kernels. Thus the
example belongs to the family above with constant changes of basis allowed.

Take $c$ as follows, with $\det c=-1$.
\[
 c=\begin{pmatrix}
 0&0&0&-1&0&0\\
 -1&0&0&-1&0&0\\
 0&0&-1&0&-1&0\\
 0&0&0&0&-1&0\\
 0&-1&0&1&0&-1\\
 1&0&0&0&0&-1
 \end{pmatrix}.
\]
Multiplication through the term of order $t^{-2}$ gives
\[
 XD=\begin{pmatrix}
 0&-t&0\\0&0&-t^2\\0&t^2&1
 \end{pmatrix}+O(t^{-3}),\qquad
 DY=\begin{pmatrix}
 0&0&0\\0&t+1&-t^3-t^2\\-t-1&t^3+t^2&0
 \end{pmatrix}+O(t^{-3}).
\]
Both sets of moment equations hold. Substitution in the formula for the third
row gives $L_2=\diag(0,-1,-1)$. The diagonal cofactors of $D$ all equal
$(t^4+1)^2-t^3$, so $L_2$ is outside the row space of $C$. More explicitly,
take the rows of $C$ corresponding to $t^0,t^1,t^2,t^3,t^6$, followed by
$L_2$, and the columns indexed by matrix positions $11,12,13,21,22,31$. The
corresponding minor is
\[
 \det\begin{pmatrix}
 1&0&0&0&1&-1\\
 0&-1&0&1&0&0\\
 0&0&1&-1&0&0\\
 -1&0&-1&0&-1&0\\
 0&0&0&-1&0&0\\
 0&0&0&0&-1&0
 \end{pmatrix}=1.
\]
Thus $\rank U\ge6$. The condition $\rank U\le5$ cuts out a proper closed
subset of the irreducible closure above, of dimension at most forty.

This completes the proof of Proposition~\ref{term:simple}. The case in which
one moment kernel has dimension five was settled in \stepref{K2}, and the
block triangular cases in \stepref{H1} and \stepref{H2}. In all other cases
\steprange{R2}{R7} give a common symmetric representation. A double line, two
distinct lines and a smooth conic were treated in \stepref{R8}, \stepref{R9}
and \steprange{R10}{R12}, respectively. In every case
$\dim\overline{\{(D,c)\}}\le40$, contradicting the lower bound of forty-one in
\stepref{R1}.

\section{Evaluation at a rank-one root and reduction of dimension}\label{sec:rankone}

\begin{proposition}\label{term:one}
Suppose that at a general point there is a rank-one root $\tau$ with
$\pi(\tau)\ne0$ and $\eta(\tau)\ne0$. Then
$\dim\overline{\{(D,c)\}}\le39$.
\end{proposition}

We prove the proposition in \steprange{F3}{Y8}, with $\pi,\eta$
as defined in \stepref{F2}.

\subsection{Marking a root and computing the kernel of evaluation}

On the component under consideration, mark a rank-one root $\tau$ and
take an irreducible component of the resulting incidence variety that
dominates the original component. Forgetting the root has finite
fibers since $\det D\not\equiv0$. After restriction to a dense open
subset we may fix the ranks and the strata occurring below. The
closure of the image in the $c$-space is unchanged. In particular,
$k\ge3$, and $k\ge\delta+4$ if $\delta>0$.

Let $e$ be the dimension of the kernel of evaluation at $\tau$ on
$\ker M_c$, let $L$ be the image, and let $b_*$ be the affine dimension
of the locus of rank-one matrices in $L$. Denote the general fiber
dimension of $(c,\tau)\mapsto c$ by $\varepsilon$. A constructible
subset of the projective line is finite or contains a dense open
subset. Thus $\varepsilon\in\{0,1\}$. A condition of codimension at
least $j$ in the ambient $37$-dimensional space of pairs $(c,\tau)$
gives $36-k+\varepsilon\le37-j$, so that $k\ge j$ if
$\varepsilon=1$. We shall use
\[
 \dim L=9+\delta-e,\qquad
 \dim\{(D,c)\}\le36-k+\varepsilon+e+b_*.
\]
If $e>\delta$, then $b_*\le4$ since the rank-one matrices span the
whole matrix space.

\subargument{F3}{The kernel at a fixed root}
Write $S_i$ for the space of binary forms of degree $i$, identified
in an affine coordinate with the polynomials of degree at most $i$.
For fixed $c$ and a rank-one root $\tau$ put $g=t-\tau$,
$x=\pi(\tau)$ and $y=-\eta(\tau)$. Both $x$ and $y$ are nonzero.
Set
\[
 \begin{aligned}
 U(p)&=a(gp),&V(p)&=b(gp),&\gamma&=x^\top U=y^\top V,\\
 \delta&=36-\rank M_c,&e&=\dim\{D\in\ker M_c:D(\tau)=0\}.
 \end{aligned}
\]
Here $U,V$ act on $S_4$. If $\gamma=0$, then $x^\top U=0$ and
$y^\top V=0$ give two independent relations, contrary to the
injectivity in Lemma~\ref{pa:primitive}. For fixed $\tau$, the data
$U,V,a(1),b(1)$ determine $c$. The last two vectors of length three
are subject only to the open condition of invertibility.

\runin{Reduction to a two-by-two block}
Fix $[x:y]$ and choose bases in which the unique relation reads
$U_1=V_1=\gamma$. Write $U=(\gamma,A)^\top$, $V=(\gamma,B)^\top$,
where $A,B$ each have two rows. For fixed $\gamma$, the combined
restriction of $A,B$ to $\ker\gamma$ is an arbitrary isomorphism
onto a four-dimensional space. Their extensions are free. Thus we
may compute codimensions in these coordinates without any correction
for the changes of basis.

For $D=gE$ in the kernel of evaluation, the proof of
Lemma~\ref{pa:primitive} gives $Ey=E^\top x=0$ before using any
hypothesis on the determinant. Only the lower right two-by-two block
$Z$ of $E$ can be nonzero. The symmetry conditions involving the first
row and column say precisely that the entries of $Z$ lie in
\[
        W=\{f\in S_3:\gamma(f)=\gamma(tf)=0\}.
\]
For $i=0,1$, the remaining conditions are the symmetries of $A(t^i Z)$
on each column and of $B(t^i Z)$ on each row, as in
Lemma~\ref{pa:primitive}. The dimension of this solution space is $e$.
The two consecutive coefficient vectors defining $W$ are dependent
exactly when the moments of $\gamma$ form a geometric progression,
including the limiting case of evaluation at infinity. Hence $\dim W=3$
if $\gamma$ is a multiple of an evaluation functional and $\dim W=2$
otherwise.

\subargument{F4}{Two matrix pencils on a two-dimensional space of entries}
Suppose $\dim W=2$. Choose a basis $f_0,f_1$ of $W$ and write
$Z=f_0K+f_1L$. For a column $w$ of length two put
$w^\perp=(-w_2,w_1)$ and define
\[
  C_A(f)=\begin{pmatrix}A(f)^\perp\\ A(tf)^\perp\end{pmatrix},
  \qquad q_A(f)=\det C_A(f).
\]
Define $C_B,q_B$ in the same way. The conditions in \stepref{F3}
become
\begin{equation}\label{ev:pencils}
 C_A(f_0)K+C_A(f_1)L=0,\quad
 C_B(f_0)K^\top+C_B(f_1)L^\top=0.
\end{equation}

\runin{Two nonzero determinant forms}
If neither $q_A$ nor $q_B$ vanishes identically, choose $f_1$ so
that both $C_A(f_1)$ and $C_B(f_1)$ are invertible. Then
\[
 L=P_A K=K P_B^\top,\qquad P_A=-C_A(f_1)^{-1}C_A(f_0),
\]
with the analogous definition of $P_B$. When neither matrix is
scalar, $e=\deg\gcd(q_A,q_B)$. Indeed, $q_A(f_0+sf_1)$ is a nonzero
multiple of the characteristic polynomial of $P_A$, and similarly
for $B$. In Jordan form an intertwining block between distinct
eigenvalues vanishes. For equal eigenvalues its dimension is the
smaller of the two block sizes. A nonscalar two-by-two matrix has
only one block for each eigenvalue. In particular, $e\le2$.

If precisely one of the matrices is scalar, then $e\le2$, with
equality only if the scalar is an eigenvalue of the other matrix.
If both are scalar, the scalars differ, since $A,B$ cannot both
annihilate $f,tf$ for any nonzero $f\in W$. In this case $e=0$.

\runin{The dimension of the sum}
Put $T=[\gamma(t^{i+j})]_{0\le i,j\le2}$. Since $\dim W=2$, the rank
of $T$ is two or three. The elements of $W\cap tW$ are precisely
the forms $th$ with $h\in S_2$ satisfying $\gamma(hS_2)=0$. Thus
$W+tW=\ker\gamma$ when $\rank T=3$. When $\rank T=2$, a generator
$h$ of $\ker T$ gives $W=hS_1$ and $W+tW=hS_2$.

\subargument{F5}{A three-dimensional sum}
If $\rank T=2$, the vanishing of $\det T$ already imposes one
condition on $\gamma$. We show that $e\le2$ and that $e=2$ imposes
at least three conditions in all on $(c,\tau)$.

Restricting $A,B$ to $hS_2$ and removing the factor $h$ gives two maps
from $S_2$ to a two-dimensional space, jointly injective. If both
are surjective, their kernels are distinct lines, say
$\mathbb C p_A,\mathbb C p_B$. For $f=hs$ we have $q_A(f)=0$ if
and only if $s$ divides $p_A$. In particular $q_A$ is nonzero and
$C_A(f)\ne0$ for $f\ne0$. The same holds for $B$. Thus
\stepref{F4} applies with both $P_A,P_B$ nonscalar. The forms
$q_A,q_B$ are nonproportional since the linear factors with
multiplicities determine a binary quadratic up to scale. Hence
$e\le1$.

\runin{A restriction of rank one}
Suppose the restriction of $A$ has rank one. This costs two further
dimensions for a two-by-three matrix. The restriction of $B$ is
surjective, with kernel $\mathbb C p_B$. Choose a basis such that
$A(hs)=(\lambda(s),0)^\top$ with $0\ne\lambda\in S_2^*$. Joint
injectivity gives $\lambda(p_B)\ne0$.

The $A$-equations force every entry $hs$ of the second row of $Z$
to satisfy $\lambda(sS_1)=0$. The space of such linear forms $s$
has dimension at most one. A nonzero second row would therefore
be $hs$ times a nonzero constant row. The $B$-equations would give
$q_B(hs)=0$, whence $s\mid p_B$, contradicting $\lambda(p_B)\ne0$.
Thus the second row is zero. The $B$-equations leave two parameters
in the first row, so $e=2$. The total codimension for fixed $\tau$
is at least three.

\subargument{F6}{Exceptional pencils for a four-dimensional sum}
Suppose $\rank T=3$. The four rows of $A,B$ on $W+tW$ form an
arbitrary invertible matrix. For $s\in S_1$ put $A_f(s)=A(fs)$ and
$B_f(s)=B(fs)$.

\runin{An identically singular pencil}
Suppose $q_A\equiv0$. The two-by-two matrices $A_f$ form a linear
space of singular matrices whose images together span the target.
They have a common kernel direction $\lambda\in S_1$. Indeed, two
rank-one matrices with singular sum share a factor, and we can
choose two whose image lines differ. It follows that
\[
                     A(fs)=\xi(s)P(f),
\]
where $\xi$ is a nonzero functional and $P:W\to\mathbb C^2$ an
isomorphism. This leaves $1+4=5$ of the eight parameters, a loss of
three. If $q_B\equiv0$ as well, the codimension is at least six and
$e=4$. To see the latter assertion, regard the coefficients of $Z$
as a tensor in $W\otimes\mathbb C^2\otimes\mathbb C^2$. Use the two
isomorphisms to identify all three factors. The two sets of conditions
impose symmetry in the first and second factors and in the first and
third factors, respectively. The resulting space of symmetric cubic
tensors in two variables has dimension four.

If $q_B\not\equiv0$, choose $C_B(f_1)$ invertible as in
\stepref{F4} and eliminate $L$. The $A$-equations reduce to one row
equation in which $P(f_0)^\perp K$ and $P(f_1)^\perp K$ can be chosen
as arbitrary rows. There are two independent conditions, so $e=2$.

\runin{A scalar matrix for a regular pencil}
Suppose $q_A\not\equiv0$ and $P_A$ is scalar. Then $A_f=0$ for some
$[f]\in\mathbb P W$. The choice of $[f]$ contributes one dimension
and annihilating $fS_1$ costs four. If $e=2$, we would also need
$q_B(f)=0$, whereas joint injectivity forces $B_f$ to be invertible.

It remains to consider $e=2$ with $q_A,q_B$ nonzero and $P_A,P_B$
nonscalar. Here the two quadratics are proportional. This generally
imposes only two conditions. Further conditions arise when $\tau$
varies with $c$ fixed.

\subsection{Differential conditions for a moving root}

\subargument{F7}{Varying the point of evaluation}
Fix a general $c$. If $\tau$ ranges over a dense open subset of the
line, we differentiate locally with respect to $\tau$ at a general
point. If there are only finitely many choices, $\tau$ contributes
nothing to the dimension.

\runin{The rank-two case of \stepref{F5}}
When $e=2$ and $\tau$ varies, we gain one condition in addition to
the three found in \stepref{F5}. If $h(\tau)=0$, this is already an
extra condition. Indeed, we can first choose $[h]\in\mathbb P S_2$
and then $\gamma$ annihilating $hS_2$. Each choice has dimension two,
and $h(\tau)=0$ lowers the first by one.

Suppose $h(\tau)\ne0$. We may choose $h$ locally from the kernel
line of $T$. Differentiating $\gamma(h^2)=0$ gives
$\dot\gamma(h^2)=0$ since $\gamma(h\dot h)=0$. For a local
representative of $[x:y]$, allowing a common rescaling, we have
$x^\top a-y^\top b=\kappa\operatorname{ev}_\tau$. Differentiating
$x^\top U=y^\top V=\gamma$ at fixed $c$, with $\dot U(p)=-a(p)$
and $\dot V(p)=-b(p)$, gives
\[
 \dot x^\top U(p)-\dot y^\top V(p)=\kappa p(\tau),
 \qquad \kappa=x^\top a(1)-y^\top b(1)\ne0 .
\]
At the given $\tau$, fix $U,V,x,y,\kappa$ and vary $a(1),b(1)$.
The equation above determines $(\dot x,\dot y)$ up to a multiple of
$(x,y)$. The ambiguity in $\dot x^\top U(h^2)$ is a multiple of
$\gamma(h^2)$ and hence zero. In
\[
 0=\dot\gamma(h^2)=\dot x^\top U(h^2)-x^\top a(h^2),
\]
the first term on the right is fixed. The second contains
$h(\tau)^2x^\top a(1)$, which can vary freely with $\kappa$ fixed.
This proves the additional condition.

\runin{Common roots in the four-dimensional case}
In the last case of \stepref{F6}, let $[f]$ be a common root of
$q_A,q_B$. The maps $A_f,B_f$ have rank one and, by joint
injectivity, distinct kernel lines $[\lambda],[\mu]\in\mathbb P S_1$.
Write $a_f,b_f$ for their image lines. The quartic $w=gf$ satisfies
\[
                 a(\lambda w)=0,\qquad b(\mu w)=0 .
\]
If exactly one quadratic vanishes identically, the roots of the
other have the same property. Indeed $B_f=0$ would force $A_f$ to
be invertible, and conversely. The following argument applies to
all these common roots.

\subargument{F8}{A linear condition from each root}
Let $\tau$ vary at fixed general $c$. We use the same bases for
$a,b$ throughout the differentiation, chosen at the initial point.
We can choose $x,y$ and complementary bases locally, find the
common root in the moving bases and then return to the invariant
equations $a(\lambda w)=b(\mu w)=0$. The root $[f]$ can be chosen
smoothly near a general point, by the implicit function theorem
for a simple root and directly from the coefficients for a
persistent double root.

Assume $f(\tau)\lambda(\tau)\mu(\tau)\ne0$. On differentiating the
last equations of \stepref{F7}, the terms involving
$\dot\lambda,\dot\mu$ lie in the lines $(0,a_f)$ and $(0,b_f)$
in the respective three-dimensional spaces. Define
\[
 R(p)=\big(a(\lambda p)\bmod (0,a_f),\quad
           b(\mu p)\bmod (0,b_f)\big),\qquad p\in S_4 .
\]
Then $R(\dot w)=0$. Since $w=gf$, we have
$\dot w(\tau)=-f(\tau)\ne0$, which implies
\[
                          R(1)\in R(g S_3).
\]

\runin{Independence of the conditions}
Once $U,V$ are fixed, the space on the right is fixed. It has
dimension at most three since $w$ is in the kernel on the
four-dimensional space $gS_3$. Choose a nonzero linear functional
annihilating $R(gS_3)$ in the four-dimensional target. It cannot
involve only the two first coordinates, which on $p=gr$ are
\[
                   \gamma(\lambda r),\qquad\gamma(\mu r).
\]
These are independent since $\lambda,\mu$ are independent and
$\gamma$ is not proportional to evaluation. Applying the functional
to $R(1)$ therefore gives a nontrivial linear condition on
$a(1),b(1)$. More precisely, its coefficients on the last two
coordinates on each side belong to the annihilators of $a_f,b_f$,
respectively, multiplied by the nonzero factors $\lambda(\tau)$
and $\mu(\tau)$. At least one pair of coefficients is nonzero.

If both quadratics are nonzero and two distinct common roots satisfy
the nonvanishing hypothesis, the resulting conditions are independent.
The two forms $f$ span $W$, so the two lines $a_f$ span the target.
Otherwise $A$ would have rank one on $W+tW$. The same holds for
the lines $b_f$. Thus the coefficient vectors on the last two
coordinates on the two sides cannot be proportional.

\subargument{F9}{Codimension for moving roots}
Continue to assume $\rank T=3$, $e=2$ and $\varepsilon=1$. We show
that $k\ge4$.

\runin{Two distinct common roots}
Choose $[f_1],[f_2]\in\mathbb P W$, using two parameters. We have
$W+tW=f_1S_1\oplus f_2S_1$. Requiring the four two-by-two matrices
obtained by restricting $A,B$ to these summands to have rank one
imposes four conditions. The net codimension is two. If both roots
satisfy the nonvanishing hypothesis of \stepref{F8}, that argument
gives two further conditions.

For a root where one of the three values vanishes, the vanishing
itself replaces the differential condition. Indeed, after choosing
$\gamma$ and $[f_i]$ we may specify an image line, a kernel line and
a nonzero scale for each rank-one matrix. Vanishing of $\lambda_i$
or $\mu_i$ at $\tau$ restricts the corresponding kernel line. The
equation $f_i(\tau)=0$ restricts $[f_i]$, since otherwise all of
$W$ and hence $W+tW=\ker\gamma$ would vanish at $\tau$, making
$\gamma$ a multiple of evaluation. These conditions are independent
of each other and of any remaining condition on $a(1),b(1)$.

\runin{A common double root}
Choosing $[f]$ contributes one dimension. The two rank-one conditions
on $fS_1$ cost two. Complete $f$ to a basis $f,f'$ of $W$. The
double root conditions are
\[
                   A(f'\lambda)\in a_f,\qquad B(f'\mu)\in b_f .
\]
They express the vanishing of each determinant derivative in the
direction $f'$ and cost one dimension each. The net codimension is
three. As before, \stepref{F8} or the vanishing of one of the three
values gives the fourth condition.

\runin{One identically zero quadratic}
We already have codimension three by \stepref{F6}. A double root of
the other quadratic imposes one more condition, as the two rows on
that side are free and the discriminant does not vanish identically.
For two simple roots it suffices to use \stepref{F8} at one of them.
Again, a vanishing value replaces the differential condition. The
common kernel direction on the identically singular side is free,
and the other side admits the rank-one parametrization above. Joint
invertibility imposes only an open condition.

Together with the first part of \stepref{F7}, this proves $k\ge4$
when $\gamma$ is not a multiple of evaluation, $e=2$ and
$\varepsilon=1$.

\subargument{F10}{The dimension bound for a functional not proportional to evaluation}
The evaluation map gives
\[
  \delta\le e,\qquad b_*\le5-\mathbf 1_{e>\delta},\qquad
  \dim\{(D,c)\}\le36-k+\varepsilon+e+b_* .
\]
Suppose first that $e\le2$. If $\delta>0$, then $k\ge\delta+4$
by Proposition~\ref{pa:params}, and
\[
  36-k+\varepsilon+e+b_*\le 38+(e-\delta)-\mathbf 1_{e>\delta}\le38 .
\]
If $\delta=0$, we have $k\ge3$, giving an upper bound of $39$ for
$e\le1$. For $e=2$ the bound is $39+\varepsilon$, but when
$\varepsilon=1$ we have $k\ge4$ by \steprange{F7}{F9}.
Thus the dimension is still at most $39$.

The only case left is $q_A\equiv q_B\equiv0$ in \stepref{F6}, where
$e=4$. For $\delta<4$ the codimension of $(c,\tau)$ is at least
six, giving $37-6+4+4=39$. For $\delta=4$ we have $k\ge8$, giving
$37-8+4+5=38$. This proves the required bound in all cases where
$\gamma$ is not a multiple of evaluation.

\subsection{Evaluation functionals and moment equations of lower degree}

\subargument{F11}{Reduction to a smaller system}
Suppose $\gamma$ is a nonzero multiple of evaluation at $\sigma$.
We allow $\sigma=\tau$ and $\sigma=\infty$. Let $h$ be a linear
form vanishing at $\sigma$. Then $W=hS_2$ and $\ker\gamma=hS_3$.
The restrictions of $A,B$ in \stepref{F3} to $hS_3$ together form
an invertible matrix of order four. Write
\[
 Z=h\sum_{i=0}^2 Y_i t^i,\quad
 \alpha_i=A(ht^i)^{\perp\top},\qquad \beta_i=B(ht^i)^{\perp\top}\quad(0\le i\le3).
\]
The transposes turn the rows in \stepref{F4} back into columns.
The four columns $(\alpha_i^\top,\beta_i^\top)^\top$ form an invertible matrix.
Thus $e$ is the dimension of the solution space of the following
eight linear equations in twelve unknowns,
\[
  \sum_i\alpha_{i+j}^\top Y_i=0,\qquad
  \sum_i\beta_{i+j}^\top Y_i^\top=0,\qquad j=0,1.
\]

\runin{Relations among the equations}
Assign two column vectors of length two to each set of equations,
forming the columns of two-by-two matrices $P,Q$, and absorb a minus
sign into the second set. Comparing the coefficients of each $Y_i$
shows that a relation is given by
\[
        [\alpha_i,\alpha_{i+1}]P^\top
             = Q[\beta_i,\beta_{i+1}]^\top,\qquad 0\le i\le2 .
\]
For a nonzero relation both matrices are nonzero. Otherwise two
independent functionals on one side would annihilate the product of
a nonzero linear form with $S_2$. Their common kernel has dimension
two and cannot contain this three-dimensional subspace.

If $P$ is invertible, the images of the three matrices on the left
span the target, so $Q$ is also invertible. Set $a'_i=Q^{-1}\alpha_i$
and $b'_i=P^{-1}\beta_i$. Then
$[a'_i,a'_{i+1}]=[b'_i,b'_{i+1}]^\top$. Comparing diagonal entries
gives $a'_i=b'_i$ for $i=1,2$. The off-diagonal entries give the
same equality for $i=0,3$. This contradicts invertibility of the
matrix of order four. By symmetry both $P$ and $Q$ have rank one.

\subargument{F12}{Codimension of a jump in the kernel dimension}
View $\alpha,\beta$ as column-valued functionals on $S_3$ and write
$P=p\lambda^\top$, $Q=q\mu^\top$, where $\lambda,\mu$ are coefficient
columns of linear forms. The relation in \stepref{F11} gives a
functional $d\in S_2^*$ such that
\[
                \alpha(\lambda s)=d(s)q,\qquad
                \beta(\mu s)=d(s)p\qquad(s\in S_2).
\]
The same dimension argument as in \stepref{F11} shows that $d\ne0$.
The plane spanned by the rows of $\alpha$ therefore consists of
all functionals whose restriction to $\lambda S_2$ belongs to
$\mathbb C d$, identifying $\lambda S_2$ with $S_2$. Indeed, the
restriction map is surjective with one-dimensional kernel. The other
plane has the analogous description.

\runin{Dimension and uniqueness}
Each plane originally has four parameters. The two planes are now
determined by $[\lambda],[\mu],[d]$, a total of four parameters, so
the codimension is at least four. Each plane contains evaluation at
the root of the corresponding linear form. A fixed plane can contain
only finitely many evaluation directions, since the curve of all
such directions spans the four-dimensional space. For each fixed
pair $[\lambda],[\mu]$, the equations determine $[d]$ uniquely and
$P,Q$ up to common scale. Thus the projective space of nonzero
relations is finite. The vector space of relations has dimension
at most one.

It follows that $e=4$ or $5$. For $e=5$ the evaluation condition on
$\gamma$ costs three dimensions in $(c,\tau)$ and the two planes
cost four more. If $\delta<5$, \stepref{F10} gives
\[
                    \dim\{(c,D)\}\le37-7+5+4=39 .
\]
If $\delta=5$, then $k\ge9$ and the total dimension is at most $38$.

This leaves the case $e=4$. The computation of $e$ in
\stepref{F11} and \stepref{F12} includes all matrices $D$ vanishing
at the marked point, even those with identically zero determinant.
For the original component we still require $\det D\not\equiv0$
and $\rank D(\tau)=1$.

\subsection{The two projections and surfaces of rank-one matrices}

\subargument{Y1}{Moving evaluation points}
We retain the hypotheses of \stepref{F12} with $e=4$,
$x=\pi(\tau)\ne0$ and $y=-\eta(\tau)\ne0$.

\runin{The map for fixed $c$}
Put $v(z)=(1,z,\ldots,z^5)^\top$. Projectivizing the two triples of
coordinates in $c^{-1}v(z)$ gives
\[
       \Phi:\mathbb P^1\dashrightarrow\mathbb P^2\times\mathbb P^2,
           \qquad z\longmapsto ([\pi(z)],[\eta(z)]) .
\]
After cancellation of the common factor in each triple of quintics,
the map is everywhere defined. Neither projection of the image lies
on a line, since each triple is linearly independent.

In an affine chart containing $\tau,\sigma$ put $l=t-\tau$.
If $\gamma$ is a multiple of evaluation at $\sigma$, then on $lS_4$
the functionals $x^\top a$ and $y^\top b$ agree. Both divide out
$l$ and evaluate at $\sigma$, up to the same nonzero scalar. With
the given choice of $x,y$, their difference on $S_5$ is evaluation
at $\tau$.

For $\sigma\ne\tau$ these two functionals span the plane of
evaluations at $\tau,\sigma$. Thus $c^{-1}v(\sigma)$ lies in the
span of $(x,0)$ and $(0,y)$. If one block vanishes, $\sigma$ is
one of the finitely many common roots of the corresponding triple
before cancellation. The other projection is then fixed and admits
only finitely many choices of $\tau$. Otherwise
$\Phi(\sigma)=\Phi(\tau)$.

For $\sigma=\tau$ the plane is spanned by evaluation and first
derivative at $\tau$. Thus $c^{-1}v'(\tau)$ also lies in the span
of $(x,0)$ and $(0,y)$. Both components of $\Phi$ have zero
projective derivative at $\tau$. In characteristic zero this holds
at only finitely many points for a nonconstant map from the line.

Consequently, if $\tau$ varies over a dense open subset for fixed
$c$, a general fiber of $\Phi$ over its image contains at least two
points.

\subargument{Y2}{A common quadratic parametrization}
Suppose a general fiber has more than one point. The normalization
of the image curve is dominated by $\mathbb P^1$, hence is itself
a projective line. Indeed, if the induced map has degree $h\ge2$,
the target has genus $g_0$ and the total ramification is $R$, the
Riemann--Hurwitz formula $-2=h(2g_0-2)+R$ forces $g_0=0$.

After cancellation, each triple of forms gives a map factoring
through the same map of degree $h$, followed by a map to the
projective plane given by forms of degree $d_i$. Since neither
image lies on a line, $d_i\ge2$. The bounds $hd_i\le5$ force
\[
                        h=d_1=d_2=2 .
\]
If $P,Q$ are the coprime quadratics defining the common map,
$\pi,\eta$ are ordered bases of the respective spaces
\[
       g_1\spanv(P^2,PQ,Q^2),\qquad g_2\spanv(P^2,PQ,Q^2),
       \qquad  g_1,g_2\in S_1 .
\]
Choosing $\spanv(P,Q)\subset S_2$ takes two parameters, choosing the
directions of $g_1,g_2$ takes one each, and the two ordered bases
take eighteen. Thus the dimension of the $c$-locus is at most $22$.
The kernel of evaluation on $\ker M_c$ has dimension four and its
image has dimension at most nine, so the pairs $(D,c)$ have
dimension at most $22+4+9=35$.

\runin{Finitely many marked points for fixed $c$}
We may now assume $\varepsilon=0$. The space
$L=\{D(\tau):D\in\ker M_c\}$ has dimension $5+\delta$. Recall that
$b_*$ denotes the affine dimension of its rank-one locus. Each
evaluation fiber has dimension four. The estimate in \stepref{F10}
becomes
\[
                   \dim\{(D,c)\}\le36-k+4+b_* .
\]

\subargument{Y3}{Rank-one surfaces in a five-dimensional space}
Let $L^\perp$ denote the annihilator for the entrywise pairing of
matrices. We claim that if $\dim L=5$, then $b_*\le3$. If in addition
$L$ and $L^\perp$ each contain an invertible matrix, then $b_*\le2$.

Let $Z$ be a component of maximum dimension in the projective
rank-one locus. Consider its projections $[uv^\top]\mapsto [u],[v]$
to the two planes. The dimension of the vector space spanned by
the cone over $Z$ is the dimension of the space of functions on $Z$
spanned by the products $u_iv_j$, after normalizing one nonzero
coordinate on each side locally. We use vector space dimensions for
all spans below.

\runin{Components of dimension at least three}
For a threefold with projection dimensions two and one, $Z$ is the
product of its images, as the product itself has dimension three.
Its span has dimension at least $3\cdot2=6$. If both projections
have dimension two, their differentials at a general smooth point
have rank two and together have rank three. By taking constant
linear combinations on each side we obtain local functions with
initial terms $1,s,t$ and $1,s,w$, respectively, where $s,t,w$ are
independent parameters to first order. The products have at least
eight independent initial terms,
\[
                 1,s,t,w,s^2,st,sw,tw .
\]
A four-dimensional component spans the full nine-dimensional space.
Thus $\dim Z\le2$, proving $b_*\le3$.

\runin{Surfaces with a two-dimensional projection}
If both projections have dimension two, the initial terms can be
taken to be $1,s,t$ on both sides, giving at least six independent
products. If the other projection is a curve that is not a line,
choose a local parameter $s$ on the curve at a general point. By
subtracting constant and linear terms from the third function we
obtain initial terms $1,s,s^j$ for some $j\ge2$. The first projection
gives $1,s,t$, so the products yield at least the seven independent
initial terms $1,s,t,s^2,st,s^{j+1},s^jt$. Both cases are impossible.
Here the differential ranks at a general point equal the dimensions
of the images since the characteristic is zero. Independence follows
by comparing the lowest degrees and then distinct monomials of each
degree.

\subargument{Y4}{The remaining surfaces and their dimension bounds}
Continue to assume that $\dim L=5$ and that $Z$ is a surface. We may
interchange the two factors. If the projection dimensions are two
and one and the curve is a line, the surface lies in a three-by-two
block. The initial terms $1,s,t$ and $1,s$ yield at least five
independent products. Thus $L$ lies in this block and contains no
invertible matrix.

If both images are curves, the surface is their product. Both must
be lines, as otherwise the span has dimension at least six. Hence
$L$ contains a full two-by-two block. Every matrix in $L^\perp$ is
zero on the corresponding block and is singular. Finally, for
projection dimensions two and zero, $L$ contains a full three-by-one
block and every matrix in $L^\perp$ has a zero column. This proves
the claim in \stepref{Y3}.

\runin{Dimension bounds by stratum}
Proposition~\ref{pa:params} gives $k\ge3$ and, for $\delta>0$,
$k\ge\delta+4$. The latter bound uses the exclusion of equality
in the rank deficiency estimate. For $1\le\delta\le3$, the space
$L$ is proper, so $b_*\le4$. By \stepref{Y2},
\[
        \dim\{(D,c)\}\le36-(\delta+4)+4+4\le39 .
\]
For $\delta=4$ it suffices to use $b_*\le5$.

For $\delta=0$ we have $\dim L=5$. If both spaces contain invertible
matrices, \stepref{Y3} and $k\ge3$ give $36-3+4+2=39$. It remains
to consider the case in which every matrix in $L$ or every matrix
in $L^\perp$ is singular.

The evaluation condition on $\gamma$ leaves at most $37-3=34$
parameters for $(c,\tau)$. It suffices to show that either singularity
condition lowers this bound to $32$, since $b_*\le3$ then gives
$32+4+3=39$. We need two further conditions when $\sigma\ne\tau$
and one when $\sigma=\tau$.

\subsection{Codimension of the two singularity conditions}

\subargument{Y5}{Determinants on a projective line}
We first consider distinct points. By a binary change of variables
take $\tau=0$ and $\sigma=\infty$. By \stepref{Y1}, after changes of
basis the first and fourth columns of $c$ are supported on the first
and last rows. The other four columns are arbitrary. Number the
columns from one and the rows by degrees zero through five. Write
$\alpha,\beta$ for the last entries of columns one and four. Both are
nonzero. Let $H$ consist of the middle four rows of the other four
columns, so $\det H\ne0$. This parametrization covers the stratum of
distinct points in \stepref{Y4}. On each side the linear combination
lying in the evaluation plane is unique up to scale, and the choices
of complementary bases have constant dimension.

Write the matrix of the $36$ equations in \stepref{R1} as
$M=[M_0,M']$, with unknowns $(D_0,\ldots,D_4)$ listed by rows in each
block. For $j=0,1$ in that order, take the left equation and then the
right, again listing each matrix by rows. The matrix $M'$ has $36$
columns. When $\delta=0$ and $e=4$, the ranks of $M,M'$ are $36,32$
and
\[
   L=\prj_{1:9}\ker M,\qquad L^\perp=M_0^\top\ker(M')^\top.
\]

\runin{A polynomial vector in the kernel}
For an $m\times n$ matrix $R$ with $m<n$, append a constant
$(n-m)\times n$ matrix $J$ to form a square matrix $Z$. Let $s(R,J)$
be the last column of $\operatorname{adj} Z$. Then $Rs=0$, and if
the entries of $R$ are homogeneous linear forms in the parameters,
the entries of $s$ are homogeneous of degree $m$.

Arrange the first nine entries of $s(M,J)$ by rows in a three-by-three
matrix and denote its determinant by $F_J$. This form has degree
$108$. If every matrix in $L$ is singular, all $F_J$ vanish. It
suffices to find two choices of $J$ giving forms without a common
nonconstant factor to rule out any component of codimension one.

\subargument{Y6}{Fixed factors in the determinants for the annihilator}
Take constant matrices $A,J$ of sizes $32\times36$ and $4\times36$.
Let $G_{A,J}$ be the determinant of the three-by-three matrix formed
by rows from $M_0^\top s(A(M')^\top,J)$. It has degree $99$. If
the $32$ row combinations span the row space of $(M')^\top$, the
resulting matrix belongs to $L^\perp$. Otherwise the cofactor column
is zero. Hence all $G_{A,J}$ vanish if every matrix in $L^\perp$ is
singular.

\runin{Divisibility}
We claim that
\[
               (\det H)^3\alpha^6\beta^6\ \mid\ G_{A,J}.
\]
When $\alpha=0$, the first functional on the left vanishes in the
system for $D=tE$. Set the first row of $E$ to zero. The remaining
two-by-three block has $24$ unknowns. For each shift there are only
three symmetry conditions on the left and six on the right. Thus
the kernel has dimension at least six and $\rank M'\le30$. The
same argument applies to $\beta=0$. Consequently every minor of
order $32$ vanishes to order at least two along each hyperplane.
Indeed, elimination over the local ring at the generic point of the
hyperplane gives at least as many rows divisible by its equation as
the rank deficiency.

At a general point of $\det H=0$, scale to $\alpha=\beta=1$. In the
system for $D=tE$ the common first functional $\gamma$ extracts the
quartic coefficient. Write the others as $U_2,U_3,V_2,V_3$. Their
common kernel on cubics contains a nonzero $h$, which at a general
point we may take to be monic of degree three. Put
$U=(\gamma,U_2,U_3)^\top$, $V=(\gamma,V_2,V_3)^\top$ and take
\[
                 E(t)=h(t)\,U(th)V(th)^\top .
\]
The equations for shift zero hold since $U(h)=V(h)=0$. For shift
one the symmetry conditions on each side reduce to the symmetry of
a vector times its transpose. Here $E_{11}=h\ne0$. Independently,
allowing quadratics in the lower right two-by-two block and zeros
elsewhere gives a kernel of dimension at least four, since there are
twelve unknowns and only eight conditions. Thus the kernel has
dimension at least five. The irreducible polynomial $\det H$ divides
every minor of order $32$. Expansion of the cofactor column in these
minors and then formation of the three-by-three determinant give
the claimed divisibility. For integral $A,J$ the divisor
$(\det H)^3\alpha^6\beta^6$ is primitive, so the quotient has integral
coefficients by Gauss's lemma and may be reduced modulo $1009$.

\subargument{Y7}{Two nonzero resultants}
Let $[a]_p$ denote the least nonnegative residue of $a$ modulo $p$.
For this specialization take
\[
 r_i=\big[[873\cdot37^i]_{10007}\big]_{1009}\quad (i\ge1).
\]
The entries of
\[
 B_0,\ B_1,\ J_1,\ J_2,\ A_1,\ J'_1,\ A_2,\ J'_2
\]
read by rows from one matrix to the next are the consecutive terms
$r_1,r_2,\ldots$. Here $B_0,B_1$ are of order six, $J_1,J_2$ are
$9\times45$, and $A_i,J'_i$ have the sizes in \stepref{Y6}.
In each $B_i$ replace
the middle four entries of columns one and four by zero. Set
$c=B_0+uB_1$ and write
\[
 F_i=F_{J_i},\qquad
 \widetilde G_i=G_{A_i,J'_i}/\big((\det H)^3\alpha^6\beta^6\big).
\]
The following table gives the coefficients of $1,u,u^2,u^d$ modulo
$1009$. For each pair $f,g$ of degree $d$, the last column gives
the determinant of the matrix with rows the coefficient vectors,
in ascending powers, of
$f,uf,\ldots,u^{d-1}f,g,ug,\ldots,u^{d-1}g$.
\[
\begin{array}{c|r|rrrr|r}
 & d &0&1&2&d&\text{determinant}\\\hline
 F_1&108&55&265&180&543&10\\
 F_2&108&954&989&350&772&\\
 \widetilde G_1&75&753&251&856&109&723\\
 \widetilde G_2&75&896&631&547&1002&
\end{array}
\]
For example, all entries of the two determinant matrices can be
obtained by interpolation before the indicated division. For
$P=F_i$ or $G_{A_i,J'_i}$ use
\[
 P(u)=\sum_{j=0}^{108}\binom{u}{j}
       \sum_{i=0}^j(-1)^{j-i}\binom{j}{i}P(i)
 \qquad\text{in }\mathbb F_{1009}[u].
\]
The nonzero determinants show that neither homogenized pair has a
common projective root. The same resultants are therefore nonzero in
characteristic zero. A common divisor on the full parameter space
would define a projective hypersurface meeting every projective
line, in particular the one just used. Since the factors divided out
in \stepref{Y6} are nonzero on the open set under consideration,
each of the two singularity conditions has codimension at least two.

\subargument{Y8}{Coincident points and the dimension count}
For $\tau=\sigma$, the plane spanned by evaluation and first
derivative replaces the plane of the two evaluations. Take $\tau=0$,
let $e_0,\ldots,e_5$ be the standard columns and set
\[
 c=(e_1-e_0,\ e_2,\ e_5,\ e_0+e_1,\ e_3,\ e_4),\qquad \det c=-2 .
\]
Number the columns of $M$ in \stepref{Y5} from $0$ to $44$. Deleting
columns $0,3,4,5,6,22,23,35,44$ gives determinant $-1$. Denote the
unknowns at these positions by $a,b,h,d,e,u,v,w,z$, respectively,
and put $R=e-h-d$, $S=e-d$. The moment equations in \stepref{R1}
give
\[
\begin{aligned}
 D_0&=\begin{pmatrix}a&R&S\\b&h&d\\e&0&0\end{pmatrix},&
 D_1&=\begin{pmatrix}b&h&d\\b+R&d-h&S\\e&0&0\end{pmatrix},\\
 D_2&=\begin{pmatrix}R&d-2h&e-2d\\h&u&v\\0&0&0\end{pmatrix},&
 D_3&=\begin{pmatrix}S&e-2d&0\\d&v&0\\0&0&w\end{pmatrix},\\
 D_4&=\begin{pmatrix}e&0&0\\e&0&0\\0&w&z\end{pmatrix}.
\end{aligned}
\]
Direct substitution verifies the equations, and the nonzero minor
proves completeness. Thus $\rank M=36$. Fixing $D_0$ leaves four
parameters, so $\rank M'=32$. The expression for $D_0$ gives
\[
 X=\begin{pmatrix}0&0&1\\0&1&0\\1&0&0\end{pmatrix}\in L,\qquad
 Y=\begin{pmatrix}0&1&0\\0&1&1\\-1&0&0\end{pmatrix}\in L^\perp .
\]
Indeed, take $a=b=d=0$, $h=e=1$ for $X$, while $Y$ pairs with
$D_0$ to give $R+h+d-e=0$. Both determinants are $-1$.

On the open set where $\rank M=36$ and $\rank M'=32$, bases of the
two spaces are locally rational in the parameters. A space consists
of singular matrices exactly when the determinant of a general
linear combination of its basis matrices has all coefficients zero.
This is a closed condition. The example shows that neither closed
condition holds identically on the irreducible stratum of coincident
points.

\runin{Restoring the bases}
For distinct points fixed at $0,\infty$, each of the two complementary
three-dimensional spaces of functionals meets the evaluation plane
in a unique line. Placing the two lines in the first column of each
block gives a parameter space of dimension $2\cdot2+4\cdot6=28$.
Restoring the two changes of basis and the positions of the points,
then subtracting the choices of adapted bases, gives
\[
                    28+18+2-2(1+6)=34.
\]
Each adapted basis has one parameter for the first vector and six for
the remaining two. The singularity conditions are invariant and the
fiber dimensions constant. Coincident points require one fewer position
parameter, giving dimension $33$.

By \stepref{Y7} the dimension in the distinct-point case drops by at
least two, and by the preceding example it drops by at least one in
the coincident case. Both give $32+4+3=39$ as required in
\stepref{Y4}. Together with \steprange{F3}{F12}, this proves
\[
                     \dim\{(D,c)\}\le39
\]
whenever $\rank D(\tau)=1$ and both blocks of $c^{-1}v(\tau)$ are
nonzero at a general point. This proves Proposition~\ref{term:one}.
Since $r\ge4$, the bound is strictly less than $36+r$. If one block
vanishes, the evaluation kernel instead involves a three-by-two
matrix, which we treat next.

\section{Vanishing of one block and the seventeen-square bound}\label{sec:half}

\begin{proposition}\label{term:half}
Suppose that at a general point there is a rank-one root $\tau$
at which exactly one of $\pi(\tau),\eta(\tau)$ vanishes. Then
$\dim\overline{\{(D,c)\}}\le35+r$.
\end{proposition}

The proof occupies \steprange{X1}{X8}, including the
stratification in \steprange{V1}{V4}.

\subsection{Coprime quotients and symmetric cubic tensors}

\subargument{X1}{The evaluation kernel when one block vanishes}
Interchanging rows and columns if necessary, assume $\pi(\tau)=0$
and $\eta(\tau)\ne0$. Put $l=t-\tau$ and retain the notation $S_j$
for binary forms of degree $j$. Write $\Pi,\Theta$ for the spans of
the two triples of quintics. They are complementary, and every
element of $\Pi$ is divisible by $l$. Set
\[
          P=\Pi/l,\qquad Q=(\Theta\cap lS_4)/l,\qquad
                         S_4=P\oplus Q .
\]
Take $\tau=0$ and choose bases so that the first component of $b$ is
evaluation at zero. If $D=tE$ is in the kernel of evaluation, the
proof of Lemma~\ref{pa:primitive} shows that the first column of $E$ vanishes.
The remaining block $Z$ is a three-by-two matrix of cubics. Combine
the three components of $a(t\,\cdot)$ and the last two of
$b(t\,\cdot)$ into an isomorphism $L:S_4\to\mathbb C^5$. Since
$\pi,\eta$ form the polynomial basis dual to the six moment
functionals, $P,Q$ are the inverse images of the two coordinate
subspaces under $L$.

\runin{Two descriptions of the kernel}
Write $L=[A^\top,B^\top]^\top$. For $j=0,1$ the conditions are
symmetry of $A(t^jZ)$ on each column and of $B(t^jZ)$ on each row.
There are $24$ unknowns and $18$ linear equations. We show that the
kernel has dimension $e=20-d$, with $d$ as defined locally in
\stepref{V1}.

Let $p_1,p_2,p_3,q_1,q_2$ be the basis of quartics dual to the five
functionals. The argument in \stepref{F2} with blocks of sizes
three and two shows that
\[
 \Psi(u,t,z)=\frac{p(t)^\top Z(u)q(z)-p(z)^\top Z(u)q(t)}{z-t}
\]
is symmetric in all three variables, of degree at most three in
each. Conversely, full symmetry gives both identities for $j=0,1$
in \stepref{F2}. Comparing the two diagonal blocks in the dual basis
gives the symmetry conditions for $Z(u)q(v)$ and $Z(u)^\top p(v)$
for every $v$. Since the values of $q$ and of $p$ span their respective
spaces, we recover all eighteen equations, column by column and row
by row.

\subargument{X2}{Recovering the kernel from the cubic tensor}
Regard $\Psi$ as an element of $\operatorname{Sym}^3 S_3$, of
dimension $\binom63=20$. Multiplication by $z-t$ sends a symmetric
bivariate polynomial $H(t,z)$ of degree at most three in each
variable to an alternating tensor in $\Lambda^2 S_4$. This map is
injective between spaces of dimension ten, hence an isomorphism.
For its image to lie in $P\wedge Q$, the three components in
$\Lambda^2P$ and the one in $\Lambda^2Q$ must vanish. For
$H=\xi(t)\xi(z)$, these four components are the two-by-two minors
of the projections of $\xi,t\xi$, since
\[
          (z-t)\xi(t)\xi(z)=\xi(t)\,z\xi(z)-t\xi(t)\,\xi(z) .
\]
Contracting $\Psi$ in the first variable by an arbitrary functional
and imposing these conditions is therefore equivalent to pairing
$\Psi$ with every product of one of the four quadratics and a linear
form. Conversely, when these pairings vanish, the six coefficients
in $P\wedge Q$ recover $Z$ uniquely. This proves the formula for the
kernel dimension in \stepref{X1}.

\runin{The prescribed rank-one value}
Write $D(\tau)=a_* b_*^\top\ne0$ and put
$p_*=\pi^\top a_*$, $q_*=\eta^\top b_*$. Let $g$ be their greatest
common divisor and $d=5-\deg g$, as in \stepref{F2}. Since
$\pi(\tau)=0$, the expression for $F(z,t)$ there involves only
$\pi(z)$ among the basis elements in $z$. Its coefficient space
in the variable $z$, obtained by expanding in $t$, gives
\[
                l g S_{d-1}\subset\Pi,\qquad g S_{d-1}\subset P .
\]
The space $gS_d$ contains the $d$-dimensional subspace $lgS_{d-1}$
and also $q_*\notin\Pi$. Hence $\Pi\cap gS_d=lgS_{d-1}$, even if
$g(\tau)=0$. In particular $1\le d\le3$,
$[p_*]\in\mathbb P(lgS_{d-1})$ and $[q_*]\in\mathbb P(gS_d)$.

Once $\tau,P,Q$ are fixed, $\Pi$ is determined. To obtain $\Theta$
we choose a form taking value one at $\tau$, modulo $lQ$, with three
free parameters. Choosing ordered bases of $\Pi,\Theta$ takes
eighteen further parameters and determines $c$ uniquely. Given the
two projective directions, the rank-one value has one scale
parameter. For a fixed value, $D$ varies in dimension at most $e$.

\subsection{The ideal of maximal minors and its additional lines}

\subargument{V1}{Four quadratics from the two projections}
Fix a decomposition $S_4=P\oplus Q$ with $\dim P=3$, $\dim Q=2$,
and let $A,B$ denote the projections onto the two summands. For a
variable cubic $\xi$ put
\[
        L(\xi)=[A(\xi),A(t\xi)],\qquad
        b(\xi)=\det[B(\xi),B(t\xi)] .
\]
Here $\xi,t\xi$ denote the products by the two homogeneous linear
coordinates. Let $R$ be the polynomial ring in the four coefficients
of $\xi$ and $I$ the ideal generated by the three two-by-two minors
of $L$. In this subsection only, let $d$ denote the dimension of the
space of cubics spanned by all linear multiples of these minors and
of $b$. Thus $e=20-d$.

We shall prove that $e\in\{6,7,8\}$. In the twelve-dimensional space
of ordered complementary pairs, the locus $e\ge7$ has codimension
at least four and the locus $e=8$ has codimension at least eight.

\runin{The common zeros of the three minors}
Write $Q=k\langle f,g\rangle$, where $k$ is the greatest common
divisor, $r=\deg k$ and $f,g$ are coprime of degree $n=4-r\ge1$.
The minors vanish simultaneously if and only if $v\xi\in Q$ for some
nonzero linear form $v$.

If $v\nmid k$ and $\tau$ is its root, the unique projective solution
for this $v$ is
\[
           \left[\xi_\tau(t)\right]
       =   \left[k(t)\frac{f(t)g(\tau)-g(t)f(\tau)}{t-\tau}\right].
\]
If $v\mid k$, every point of the line
$\mathbb P((k/v)\langle f,g\rangle)$ is a solution. We allow
repeated factors of $k$.

\subargument{V2}{Additional lines and the dimension of the cubic space}
The vectors $\xi_\tau$ span $kS_{n-1}$. For $n=1$ the corresponding
projective locus is a single point. Indeed, as in \stepref{F2},
choose a basis $f,g$ so that $f$ has $n$ distinct finite roots,
avoiding the roots of $k$. Substituting these roots for $\tau$ and
dividing by $k$ gives $n$ independent polynomials. Use $kf,kg$ as
the coordinate basis for $B$. From
$(t-\tau)\xi_\tau=k(fg(\tau)-gf(\tau))$ we get
\[
 b(\xi_\tau)=-f(\tau) B_1(\xi_\tau)-g(\tau)B_2(\xi_\tau).
\]
This cannot vanish identically. Otherwise coprimality and the degree
bound $n-1$ in $\tau$ for both $B_i(\xi_\tau)$ force them both to
vanish. Then $B$ annihilates $kS_{n-1}$, although this space contains
a nonzero element of $Q$ obtained by cancelling the leading terms of
$f$ and $g$.

\runin{Linear relations among the minors}
Let $\Delta$ be the cross product of the columns of $L(\xi)$, so
its components are the signed minors. By \stepref{V1} their common
projective zero locus has dimension at most one. Thus they have no
nonconstant common factor. If a column $w$ of linear forms satisfies
$w^\top\Delta=0$, then $w$ is a linear combination of the columns of
$L$ over the fraction field of $R$. Applying Cramer's rule to each
nonzero two-by-two minor shows that the reduced denominators of the
two coefficients divide every such minor. They are therefore
constant, and homogeneity forces the coefficients to be constant.
Conversely the columns of $L$ do give two independent relations, so
\[
 \dim I_3=3\cdot4-2=10 .
\]
Put $h=\dim\{\lambda\in R_1:\lambda b\in I\}$. Adding the four
linear multiples of $b$ gives $d=10+4-h$, hence $e=6+h$. Every such
$\lambda$ annihilates the span of the $\xi_\tau$, so $h\le4-n=r$.

\runin{Repeated factors}
If $h>0$, then $b$ vanishes identically on at least one additional
line. Suppose otherwise, and take any $\lambda$ with $\lambda b\in I$.
Choose an affine coordinate in which all roots of $k$ are finite.
For each factor $v=t-\tau$ of multiplicity $m$, take
$q\in\spanv(f,g)$ with $q(\tau)\ne0$ and $b((k/v)q)\ne0$. These
two nonempty open conditions can be met simultaneously. Put
\[
 \xi=\sum_{j=1}^m\epsilon^{j-1}(k/v^j)q
 \qquad\text{over }\mathbb C[\epsilon]/(\epsilon^m).
\]
The identity $(v-\epsilon)\xi=kq\in Q$ gives
$A(t\xi)=(\tau+\epsilon)A(\xi)$, so all three minors vanish. Since
$b(\xi)$ is a unit, $\lambda(\xi)=0$. Thus $\lambda$ annihilates
each $(k/v^j)q$. Their orders at $\tau$ are $m-1,\ldots,0$,
respectively. At every other root of $k$ they vanish to at least
its multiplicity. The $r$ forms obtained from all roots are therefore
independent modulo $kS_{n-1}$. Together with that $n$-dimensional
space they span $S_3$, forcing $\lambda=0$ and proving the claim.

\subargument{V3}{Three conditions for vanishing along a line}
Take a linear factor $v$ of $k$ and choose a coordinate with
$v=t-\tau$. Put $Q_0=\langle f,g\rangle$. Identify the target of $B$
with $Q_0$ by division by $k$, retaining the notation $B$. For
$q\in Q_0$ put $M(q)=B((k/v)q)$. Substitution of $\xi=(k/v)q$ gives
\[
                  b(\xi)=\det[M(q),q].
\]
Thus $b$ vanishes identically on this line if and only if $M$ is
scalar. Indeed, a linear operator preserving every line is scalar,
as is seen by applying it to two basis vectors and their sum.

If $n=1$, then $M(v)=1$ and $M$ cannot be scalar. Hence $h=0$.
For $n\ge2$, the subspaces $(k/v)Q_0$ and $Q$ in $S_4$ have zero
intersection. Otherwise there would be nonzero $q,q'\in Q_0$ with
$q=vq'$ in affine coordinates. After homogenization these independent
forms would be products of the same form of degree $n-1$ with two
independent linear forms, contradicting coprimality of $f,g$.
Consequently we may choose $M$ freely while keeping $B(kq)=q$.
The scalar condition imposes exactly three independent equations.
Choosing such a projection is equivalent to choosing its kernel $P$.

\runin{Codimension for $h>0$}
The Grassmannian of two-planes in a five-dimensional space has dimension six.
For fixed $r$, choosing $[k]$ and then $Q_0$ takes
\[
                    r+2(n-1)=6-r
\]
parameters. There are only finitely many choices for $v$. Hence
$h>0$ requires $1\le r\le2$ and has codimension at least
$r+3\ge4$. Since $h\le r$, only the case $h=2$ requires a sharper
estimate.

\subargument{V4}{Uniqueness of the projection when \texorpdfstring{$h=2$}{h = 2}}
Suppose $h=2$. Then $r=n=2$, and the linear forms $\lambda$ with
$\lambda b\in I$ constitute the annihilator of $kS_1$.

\runin{Two distinct roots of $k$}
Write $k=vw$ and take both roots finite. On each additional line
there is such a $\lambda$ that does not vanish identically, since
$Q_0$ has no common root and $(k/v)q$ is not divisible by $k$ for
general $q$. Thus $b$ vanishes identically on both lines. By
\stepref{V3}, $B(vq)$ and $B(wq)$ are each fixed scalar multiples
of $q$. Together with $B(kq)=q$ and the fact that $v,w,k$ form
a basis of the affine polynomials of degree at most two, this gives
\[
        B(zq)=\varphi(z)q\quad(z\in S_2,\ q\in Q_0)
\]
for a linear functional $\varphi$.

\runin{A double root}
Let $k=v^2$, $v=t-\tau$ and put $\xi=(v+\epsilon)q$ over
$\mathbb C[\epsilon]/(\epsilon^2)$. Since $(v-\epsilon)\xi=kq$,
the minors vanish. For general $q$ choose $\lambda$ with
$\lambda(vq)\ne0$. Then $\lambda(\xi)$ is a unit and $b(\xi)=0$,
so
\[
            \det[B(vq)+\epsilon B(q),q]=0\pmod{\epsilon^2}.
\]
Both coefficients vanish. Thus $B(vq)$ and $B(q)$ are fixed scalar
multiples of $q$. Together with $B(v^2q)=q$ we obtain the same
formula for $\varphi$.

\runin{Determining $B$}
From $B(fg)=\varphi(f)g=\varphi(g)f$ we have $\varphi(Q_0)=0$.
Since $\varphi(k)=1$, there is at most one such functional. The
products $S_2Q_0$ span $S_4$, as $fS_2\cap gS_2=\mathbb C fg$.
Thus $B$ is unique. The choice of $Q$ loses two dimensions and the
choice of its complement loses six, for a total codimension of at
least eight.

\subsection{The strata of the evaluation kernel}

\subargument{X3}{Kernels of dimensions seven and eight}
We return to $d=5-\deg g$ from \stepref{X2}. By
\steprange{V1}{V4}, the twelve parameters of $(P,Q)$
decrease by at least four for $e=7$ and by at least eight for $e=8$.

Fix $\tau,P,Q,\Theta$. Once $[p_*]$ is chosen, there are only
finitely many possibilities for $[g]$ since $g$ divides $p_*$.
The intersection $gS_d\cap\Theta$ has dimension at most one, since
the $d$-dimensional subspace $lgS_{d-1}$ already lies in the
complementary space $\Pi$. Thus $[q_*]$ is unique if it exists,
and $[p_*]$ contributes at most two parameters.

For $e=8$ the dimension is at most
\[
                1+(12-8)+3+18+2+1+8=37 .
\]
For $e=7$ the same count gives $40$. We need to save one dimension.
If $g(\tau)=0$, then $p_*/l$ vanishes at $\tau$, so $[p_*]$ varies
in dimension at most one unless all of $P$ vanishes at $\tau$. In
the latter case there are only finitely many choices of $\tau$ for
fixed $P$, again saving one dimension. The value of $e$ in
\stepref{V1} depends only on $P,Q$, independently of $\tau$.

Suppose $g(\tau)\ne0$. Then $q_*(\tau)\ne0$, since otherwise $q_*$
would belong to $lgS_{d-1}$. Choose $[p_*]$ and its factor $g$ before
choosing $\Theta$. Normalize $q_*$ to have value one at $\tau$. It
is determined in $gS_d$ up to addition of an element of $lgS_{d-1}$.
Modulo $lQ$ there are at most $d$ free parameters, saving at least
one for $d\le2$.

For $d=3$ we have $P=gS_2$, depending only on the two parameters of
the quadratic $[g]$. By \stepref{V3}, when $e=7$ the two generators
of $Q$ have a nonconstant common factor, so $Q$ has at most five
parameters. Thus $\dim\{(P,Q)\}\le7$, again saving one dimension.
Both larger kernels give dimension at most $39$.

\subargument{X4}{Three strata for the six-dimensional kernel}
Suppose $e=6$. Apart from $\tau$ and the two ordered bases, we may
choose the data in the following order.
\[
\begin{array}{l|c}
 \text{Data}&\text{Dimension bound}\\\hline
 [g]\text{ of degree }5-d&5-d\\
 {}[p_*]\in\mathbb P(lg S_{d-1})&d-1\\
 {}[q_*]\in\mathbb P(g S_d)&d\\
 P\supset g S_{d-1}&2(3-d)\\
 \Theta\ni q_*,\quad \Theta\oplus lP=S_5&6
\end{array}
\]
The last row chooses a two-plane in the five-dimensional quotient
by $\mathbb C q_*$. Adding one parameter for the point, eighteen for
the bases, one for the rank-one scale and six for the kernel gives
$42-d$. This suffices for $d=3$. For $d=2$ the bound must decrease
from $40$ to $39$. For $d=1$ the condition $g(\tau)=0$, when imposed,
already lowers the bound from $41$ to $40$.

\runin{Irreducibility and specialization}
For fixed $d$ the parameter space in the table is irreducible. The
successive choices of projective forms, subspaces containing prescribed
subspaces and ordered bases are locally open subsets of projective
spaces, Grassmannians and spaces of matrices. Coprimality and
complementarity are open conditions. The same argument applies to
the stratum $g(\tau)=0$ after removing a prescribed linear factor
from $g$.

On the open set $e=6$, fixing the value of $D$ leaves a linear system
of constant rank $30$ in the remaining $36$ coefficients. Consistency
is a relatively closed condition given by the minors of order $31$
of the augmented matrix. If the system is consistent only on a proper
closed subset, the base loses one dimension. Otherwise it is consistent
everywhere and, on each chart given by a nonzero pivot minor, the
solution space is a product of the chart and affine six-space. These
charts meet on dense open subsets, so the total solution space is
irreducible. One solution with $e=6$ and $\rank C\ge6$ then suffices
to show that $\rank C\le5$ costs at least one dimension.

For $d=1$ and $g(\tau)\ne0$ this first excludes dimension $41$.
If $r=4$ we shall also have to exclude dimension $40$, as we do in
\steprange{X6}{X8}.

\subargument{X5}{Three integral solutions}
Set $\tau=0$ and let $G=1+t^4$, $H=t+t^4$, $K=1+t^3$. The table
lists the two blocks of $c^{-1}v(t)$ for the strata $d=1$ with
$g(0)\ne0$, $d=1$ with $g(0)=0$, and $d=2$, respectively.
\[
\begin{array}{c|c|ccc|ccc|r}
 &g&\multicolumn{3}{c|}{\pi}&\multicolumn{3}{c|}{\eta}&\det(c^{-1})\\\hline
 1&G&tG&t^3&t^2&G&t^4&t^5&1\\
 2&H&tH&t^4&t^3&H&t^5&1+t^2&-1\\
 3&K&tK&t^2 K&t^3&(1+t^2)K&t^4&t^5&-1
\end{array}
\]
In the first and third cases $Q=t^3S_1$, so $e=6$ by \stepref{V3}.
In the second case $Q=\spanv(1+t^3,t^4)$ has coprime generators,
so $e=6$ by \stepref{V2}. Respective solutions are
\[
\begin{aligned}
 D^{(1)}&=\begin{pmatrix}
 G&-t^3&0\\0&-H&t^2-t^3+t^4\\0&t^4-t^2&t^3
 \end{pmatrix},\\
 D^{(2)}&=\begin{pmatrix}
 1+t^2+t^3&-t^2&H\\0&t^4&0\\H+t^2&-H&0
 \end{pmatrix},\\
 D^{(3)}&=\begin{pmatrix}
 K&t^4&t^3\\-H&0&t^2\\0&-t^3&H
 \end{pmatrix}.
\end{aligned}
\]
All three have value $e_1e_1^\top$ at zero, with $e_1$ the first
standard column of length three. Thus $p_*,q_*$ are the first entries
of $\pi,\eta$. The greatest common divisors in the table are taken
after homogenization. In the third case, division by $K$ gives $t$
and $1+t^2$, which are coprime after homogenization to degree two.

The inverse of the coefficient matrix of the six forms in each row
gives $c$. Substitution in the two moment equations of \stepref{R1}
gives zero on both sides for $j=0,1$. Label a column of $C$ by the
position $ij$ of the corresponding cofactor. On the six rows for
$t^1,\ldots,t^6$ the indicated columns give the following minors.
\[
\begin{array}{c|r|c|r}
 &\det D_4&\text{Columns}&\text{Minor of order six}\\\hline
 1&-1&11,21,22,23,32,33&-2\\
 2&-1&13,21,22,23,31,33&1\\
 3&1&11,12,13,21,22,23&1
\end{array}
\]
In each case $\rank C\ge6$. By \stepref{X4}, the respective dimension
bounds drop to $40,39,39$. Only the first stratum with $r=4$ still
requires a further reduction. In that case $s=4$, so the cofactors
of a candidate matrix span a space of dimension only four.

\subsection{Two conditions on the remaining stratum}

\subargument{X6}{Cofactors along the six kernel directions}
Assume $d=1$ and $g(\tau)\ne0$. By \stepref{F2}, after adapting the
bases the first column of $D$ has a fixed direction. Take $\tau=0$
and choose the bases so that this column is $g e_1$ and $D(0)$ is
supported in the upper left entry. We may take the dual basis
\[
        \pi=(tg,tp_2,tp_3)^\top,\quad
        \eta=((1+\lambda t)g,tq_1,tq_2)^\top .
\]
Indeed, $q_*$ is nonzero at zero, so we may use a multiple of it
as the first basis element of $\Theta$ and complete it by a basis of
$\Theta\cap tS_4$. We can restore the overall scale of the first
column separately. The coefficient columns of the five quartics
$g,p_2,p_3,q_1,q_2$ form precisely $L^{-1}$ in \stepref{X1}. Thus
$L$ ranges over an open subset of the invertible matrices of order
five. Restoring arbitrary row and column bases does not affect the
conditions below, and the choices of complementary bases have
constant dimension.

For fixed parameters, $D$ lies in an affine space of dimension at
most six and has the form
\[
         D=\begin{pmatrix}g&t p\\0&tH\end{pmatrix}.
\]
Only the last two columns of a direction matrix can be nonzero. Dividing
these by $t$ gives $Z$ in \stepref{X1}. Denote its last two rows by
$H_Z$. We claim that outside a subset of codimension at least two
in the space of $L$, both of the following hold.
\begin{enumerate}
\item For some $Z$ the four cubic entries of $H_Z$ are independent.
\item The sextics $\det H_Z$ span a space of dimension at least five.
\end{enumerate}
The first property implies that the four entries of a general $H$
in the affine space are independent, by taking the leading coefficient
of the determinant of their coefficient matrix along that direction.
The second implies $g\nmid\det H$ for general $H$. Otherwise, taking
the highest-degree terms along all directions would give
$g\mid\det H_Z$ for every $Z$, so the determinants would span a
space of dimension at most three. Thus the entries of
$tg\operatorname{adj}H$ contribute four dimensions and $t^2\det H$
adds a fifth, since $g(0)\ne0$.

\subargument{X7}{Adding the two codimension bounds}
Consider the base in \stepref{X4} before choosing $D$ or the overall
scale of the rank-one value. For $d=1$ its dimension is at most
$41-6-1=34$.

\runin{The image in the space of $c$ has dimension $34$}
Fix $\tau$ and $c$ with $\Pi=lP$. View a quartic $g\in P$ as a
polynomial of degree at most five, project it onto $lP$ along
$\Theta$, and divide by $l$. This defines an endomorphism of $P$.
The direction $[g]$ must be an eigenline, since there is a unique
$\lambda$ with $(1+\lambda l)g\in\Theta$. Conversely, an eigenline
nonvanishing at $\tau$ gives the required directions $[p_*],[q_*]$.

For $\tau=0$ take the basis $g_1,g_2,g_3$ of $P$ to be
$1,1+t^2,1+t^4$. Let $\Theta$ be spanned by $(1+\lambda_i t)g_i$
with distinct $\lambda_i$. It is complementary to $tP$, since
projection to the even powers gives a basis. The eigenvalues are
distinct and all three eigenlines are nonvanishing at zero. This
therefore holds for a general endomorphism obtained in this way.
For fixed $c$ the possible $\tau$ belong to the finite common zero
set of the entries of $\pi$. Thus the map from the base to the
$c$-space is generically finite onto its image. Counting one
parameter for $\tau$, six for $P$, nine for a complement $\Theta$
to $lP$ in $S_5$ and eighteen for the bases gives dimension $34$.

\runin{The conditions on the base and on the fiber}
By Proposition~\ref{pa:params} the closure of the candidate $c$-locus
has dimension at most $33$. Its inverse image in the irreducible
base of dimension $34$ is a proper closed subset, since otherwise
the image of the whole base would have dimension at most $33$.
Thus the candidate base data have dimension at most $33$ even over
points with positive-dimensional families of eigenlines. We may
first omit the open condition $e=6$ in \stepref{X4} and reimpose it
after taking the inverse image.

If the exceptional set in \stepref{X6} has codimension at least two
in the base, points in it give at most $32+1+6=39$ dimensions.
Elsewhere the base has dimension at most $33$ and, for fixed
rank-one scale, the condition $s=4$ cuts the six-dimensional fiber
by at least one. This gives
\[
                             33+1+5=39 .
\]
The adapted bases in \stepref{X6} preserve codimensions. Once
$[g],[p_*],[q_*]$ are fixed, choosing a representative of $g$,
completing it to a basis of $P$ and choosing a basis of $Q$ give
constant fiber dimensions. The matrix $L$ ranges over an open set
and $\lambda$ is independent of it. Both conditions involve only the
entries projected to the quotient by the fixed left direction and
their determinants, so they are independent of the complementary
bases.

\subargument{X8}{Two pairs of resultants}
Use the cofactor column of \stepref{Y5}. Let $R(L)$ denote the
$18\times24$ coefficient matrix in \stepref{X1}. Order the unknowns
by row, column and power $0,\ldots,3$, with the power varying
fastest. First take the row pairs $12,13,23$ in order, then for
each pair the columns $k=1,2$, and for each column the shifts
$s=0,1$. The corresponding equations have left sides
$A_i(t^s Z_{jk})-A_j(t^s Z_{ik})$. Next take, for each row and
then each shift, $B_1(t^s Z_{i2})-B_2(t^s Z_{i1})$, with $B$ as
in \stepref{X1}. All entries are linear in $L$.

Beginning again with $r_1$ of \stepref{Y7}, use consecutive terms
in row order for two matrices $L_0,L_1$ of order five, followed by
ten constant matrices $J_i$ of size $6\times24$. Put $L=L_0+uL_1$.
Let $H_i$ be the two-by-two matrix of cubics formed from the last
sixteen coordinates of $s(R(L),J_i)$. Each coordinate homogenizes
to degree eighteen in the line parameters.

For $H_1,H_2$ take the determinants of the four-by-four matrices
whose rows are the coefficient vectors of the entries. These forms
have degree $72$. For the second pair use the coefficient vectors
of $\det H_i$ as rows. Take powers zero through four for the first
five matrices and powers two through six for the last five. Both
determinants of order five have degree $180$. Using the same
coefficient order and resultant convention as in \stepref{Y7}, with
interpolation through degree $180$, gives the following residues
modulo $1009$.
\[
\begin{array}{c|r|rrrr|r}
 &d&0&1&2&d&\text{determinant}\\\hline
 1&72&340&64&196&202&57\\
 2&72&372&837&347&852&\\
 3&180&614&866&325&665&641\\
 4&180&602&779&196&972&
\end{array}
\]
Neither pair has a common projective root. As in \stepref{Y7}, the
failure of either condition has codimension at least two in the
space of $L$. This proves the claim of \stepref{X6} and completes
the count in \stepref{X7}.

The dimension is at most $39$ for $r=4$ and at most $40$ for $r=5$.
Both bounds are strictly less than $36+r$. The argument also applies
with the two sides interchanged, proving Proposition~\ref{term:half}.

\subsection{Proof of the five-by-five bound}

\begin{proof}[Proof of Theorem~\ref{main:exact}]
Suppose some real biquadratic sum of squares $F$ has $\ell(F)>17$.
Take a general point of the interior boundary in
Proposition~\ref{int:normal}. The cyclic coordinates and
Proposition~\ref{pa:params} give an irreducible candidate component.
Let $b$ be the dimension of the closure of its image in the space of
pairs $(D,c)$. On a nonempty open subset with fixed ranks we have
\[
                   4\le s\le r\le5,\qquad b\ge 36+r.
\]
Marking a root of $\det D$ introduces only finitely many choices.
The following table lists the possibilities at a general point of
the component. If several types of roots occur, use the first
applicable row.
\begin{center}\small
\setlength{\tabcolsep}{4pt}
\begin{tabular}{@{}llcc@{}}\toprule
Condition & Reference & Upper bound & Required $b$\\\midrule
$D=0$ at some point & Lemma~\ref{pa:primitive} & impossible & \\
$\rank D\ge2$ everywhere & Prop.~\ref{term:simple} & $40$ & $\ge41$\\
Rank one, both blocks nonzero & Prop.~\ref{term:one} & $39$ & $\ge40$\\
Rank one, one block zero, $r=4$ & Prop.~\ref{term:half} & $39$ & $\ge40$\\
Rank one, one block zero, $r=5$ & Prop.~\ref{term:half} & $40$ & $\ge41$\\\bottomrule
\end{tabular}
\end{center}
In the second row, \stepref{J4} gives $s=r=5$, so $b\ge41$,
regardless of root multiplicities. In the last three rows the blocks
are those of $c^{-1}v(\tau)$ in \stepref{F2}. They cannot both vanish
since $c$ is invertible. Every case contradicts the necessary
dimension bound. Together with Proposition~\ref{prop:17lower}, this
proves $P_5(5)=17$.
\end{proof}

\appendix
\section{Rank calculations for the linear sections}\label{app:data}

We collect the specializations for Lemmas~\ref{pa:low}
and~\ref{pa:line} and the last part of the proof of Proposition~\ref{pa:params}.
The same calculation occurs several times. One first solves the
moment equations for polynomial sections. One then asks how many
independent forms are obtained by restricting minors to these sections.
For two sets of sections one also needs to compare the restrictions
over the same parameter.

\subsection{An algorithm for the dimension of a span of minors}

Let $p$ be prime. For $0\le H<p$ put
\[
 \Delta_k(H)=\{(1,j_1,\ldots,j_k):j_i\in\mathbb Z_{\ge0},\
                                   \textstyle\sum_i j_i\le H\}
                   \subset\mathbb F_p^{k+1}.
\]
Here and below a homogeneous polynomial is evaluated on the chart
$x_0=1$. Write $V_H$ for the space of forms of degree $H$ in
$x_0,\ldots,x_k$ and $W_J$ for the space of forms of degree $J$
in $u_0,\ldots,u_l$. When the sections are used separately, there are no combination
parameters and we take $l=J=0$.

\begin{algorithm}[Restrictions of minors]\label{alg:span}
\leavevmode\par
\noindent\emph{Input.}
A family $c(x)$, the degrees of the coordinates of $D(x)$, and
one or two lists of sections specified in a kernel basis. For each
list prescribe the minors of \eqref{pa:U} and factors bringing them
to a common bidegree $(H,J)$, with $H,J<p$.

\smallskip\noindent\emph{Output.}
The dimension of the section space and the dimension of the span of
the selected forms. For two lists on a common grid the additional
output is the dimension of the comparison kernel $\mathcal H$ of
Section~\ref{pa:section}, using $u_0^J$ in place of $u_0^5$.

\begin{enumerate}
\item Equate coefficients in $M_{c(x)}(D(x))=0$ and row reduce the
resulting matrix $A$. If $A$ has $q$ columns, set $m=q-\rank A$.
Take the basis $B_1,\ldots,B_m$ of $\ker A$ in which the free
coordinates, in increasing order, form the identity matrix.
\item Form the specified sections $D_i=\sum_j t_{ij}B_j$. For a
linear combination use $D(x,u)=\sum_{i=0}^l u_iD_i(x)$. If the
sections are used separately, retain the minors for each $D_i$ as
distinct columns.
\item At each point of $\Delta_k(H)\times\Delta_l(J)$ form $C,L$
from \eqref{pa:U}. Evaluate the selected minors and multiply by
their prescribed factors. Let $E$ have these values as entries,
with one row for each point. The first two outputs are $m$ and
$\rank E$ over $\mathbb F_p$.
\item For two lists let $K_i$ have as rows a basis of the left
kernel of $E_i$, and let $R$ be the evaluation matrix of the forms
$x^\nu u_0^J$, where $x^\nu$ ranges over the monomial basis of $V_H$.
The additional output is
\[
 \dim\ker E_1^\top+\dim\ker E_2^\top-
                 \rank\begin{pmatrix}K_1R\\ K_2R\end{pmatrix}.
\]
\end{enumerate}
\end{algorithm}

\begin{lemma}\label{lem:span}
Algorithm~\ref{alg:span} gives the stated dimensions. When the
coefficient matrix $A$ has full row rank and the data are
specializations of the families in Section~\ref{pa:section}, the
computed span dimension is a lower bound at a general point in
characteristic zero. The computed comparison dimension is an upper
bound there.
\end{lemma}
\begin{proof}
The first step is coefficient comparison in a monomial basis. On the
chart $x_0=1$ the polynomials
$\prod_{i=1}^k\binom{x_i}{\nu_i}$ with $|\nu|\le H$ have triangular
evaluation matrix on $\Delta_k(H)$ with diagonal entries one, in
order of total degree. Their denominators are units because $H<p$.
The same holds for the $u$ variables. Thus evaluation identifies
$V_H\otimes W_J$ with the full space of values on the product.
In particular it preserves all linear relations among the columns.
The rows of $K_i$ represent a basis of the annihilator of the $i$th span.
Restriction to $V_Hu_0^J$ is right multiplication by $R$, so the
last formula follows from rank-nullity.

A full row minor of $A$ fixes a chart on which the kernel basis
lifts, by solving for the same pivot coordinates. A nonzero minor of
$E$ then gives the lower bound in characteristic zero. For the last
claim use the single matrix
\[
 \begin{pmatrix}
 E_1^\top&0\\0&E_2^\top\\ R^\top&-R^\top
 \end{pmatrix}.
\]
Its kernel has the dimension in the last step of the algorithm.
Specialization cannot decrease this nullity. This argument does not
require the two left kernels separately to have constant dimension.
\end{proof}

\subsection{Conventions for the specializations}

All remaining calculations use $p=1009$.

For an integer $a$, denote by $[a]_b$ its least nonnegative residue
modulo $b$. To specify the entries of all the matrices below, put
\[
 \rho_j=[31337^{\,j+1}]_{1000003}\pmod {1009},\qquad j\ge0 .
\]
For example, the first six entries are $58,587,761,754,728,463$.
Write $T_b(n_1,\ldots,n_l)$ for the array of the indicated dimensions
whose entries, in lexicographic order of the indices, are consecutive
terms starting at $\rho_b$. In particular,
$T_b(m,n)_{ij}=\rho_{b+ni+j}$ for $0\le i<m$, $0\le j<n$.

All the section spaces below are kernels of coefficient matrices of
\eqref{pa:moment}. On the chart $x_0=1$, write
$M_{c(x)}=M_0+\sum_{j=1}^k x_jM_j$ and order the $45$ scalar
coordinates of $D$ as in Section~\ref{pa:section}. For the unknown
coefficient of $x^\nu$ in coordinate $i$, the column of the system
has entries
\[
     (M_0)_{:,i}\ \text{at }\nu,\qquad
     (M_j)_{:,i}\ \text{at }\nu+\mathbf e_j
        \quad (1\le j\le k).
\]
All other entries are zero. Here $\mathbf e_j$ denotes the $j$th
coordinate vector. Omit rows outside the prescribed degrees of the equations.
Within a fixed degree bound
$H$ the exponents are ordered lexicographically among the tuples with
$|\nu|\le H$. We specify below which index varies first in each family.
For a kernel of dimension $m$, the rows of $T_b(l,m)$ specify
$l$ sections in the basis of Algorithm~\ref{alg:span}.

For each section or linear combination of sections, form $L$ and $C$
as in \eqref{pa:U}. In an evaluation matrix, the rows index the points
and the columns index the minors. If there are $N$ possible minors of
the specified type, our selection of $n$ columns is
\begin{equation}\label{app:choice}
         [7919j]_N,\qquad 0\le j<n .
\end{equation}
Number the minors from zero in lexicographic order of the row set
followed by the column set, with rows of $L$ preceding those of $C$.
Within either matrix use increasing row indices. For instance, for
seven rows of $L$ and one of $C$ there are
$\binom97\cdot9\cdot\binom98=2916$ choices.

For the larger matrices one can eliminate several rows at a time.
Once a pivot block has been reduced to the identity of order $a$,
the remaining calculation is
\[
 \rank\begin{pmatrix}I_a&B\\P&Q\end{pmatrix}=a+\rank(Q-PB).
\]

\subsection{Diagonal matrices, lines and planes}

For Lemma~\ref{pa:low} take the quartics $p_i$ to have coefficient
columns $T_0(5,3)$ in ascending order. Set $D=\diag(p_1,p_2,p_3)$
and let $c^{-1}$ have as rows the coefficient vectors of
$p_1,p_2,p_3,tp_1,tp_2,tp_3$, padded to length six. This gives
$M_c(D)=0$ and
\[
                  (\rank c,\rank C,\rank U)=(6,3,8).
\]
For the rank-five specialization in Lemma~\ref{pa:line}, replace the
last column of $T_0(6,6)$ by its third column. Then
$(\rank c,\rank M_c)=(5,36)$.

On a line or plane take $(c_0,\ldots,c_k)=T_0(k+1,6,6)$,
$c(x)=\sum_i x_ic_i$, and give each coordinate of $D$ the same degree
$h$ in $x$. Order the unknowns first by $\nu$, then by the coordinate
of $D$. The coefficient matrices have the following ranks.
\[
 \begin{array}{cc|rrr}
 k&h&\text{rows}&\text{columns}&\text{rank}\\\hline
 1&4&216&225&216\\
 2&8&1980&2025&1980
 \end{array}
\]
For the line, take the two sections with coefficient rows $T_{500}(2,9)$.
Writing $g_i(t)=\det L_i(1,t)$, we obtain
\[
 \big(g_1(0),[t^{54}]g_1\big)=(794,777),\qquad
 \big(g_2(0),[t^{54}]g_2\big)=(172,177).
\]
Both degrees are $54$ and $\operatorname{Res}(g_1,g_2)=668$ modulo $1009$. In
particular, there is no common zero on the projective line.

For the following table take $d$ sections with coefficient rows
$T_{500}(d,9)$ and use their linear combination with coefficients
$u_0,\ldots,u_{d-1}$. For bidegree $(H,J)$ use the evaluation set
$\Delta_1(H)\times\Delta_{d-1}(J)$. The pair in the second column
counts the rows taken from $C$ and $L$, respectively.
\[
\begin{array}{c|c|c|rrr}
 d & (\#C,\#L)&(H,J)&\text{points}&n\text{ in \eqref{app:choice}}&
 \text{rank}\\\hline
 2&(1,7)&(50,9)&510&585&510\\
 3&(1,6)&(44,8)&2025&2100&2025\\
 4&(0,6)&(36,6)&3108&3183&3108\\
 5&(0,5)&(30,5)&3906&3981&3900
\end{array}
\]
For example, in the first row the seven rows of $L$ contribute
$(42,7)$ and the row of $C$ contributes $(8,2)$. There are
$51\cdot10=510$ evaluation points. Full row rank shows that the
selected minors span the complete space of forms of bidegree $(50,9)$.
As a consequence, they have no common zero even on $x_0u_0=0$.

For the plane take the $46$ sections with rows $T_{500}(46,45)$
separately. The entries of the adjugate of $L$ give the $81$ signed
minors of order eight for each section. At the points of $\Delta_2(80)$
the resulting matrix has $3321$ rows, $3726$ columns and rank $3321$.

\subsection{Varying columns of the moment matrix}

Write $c(x)=(A(x)\ B(x))$. Take the coefficients of $A$ and then of
$B$ from a single array $T_0(2,k+1,6,3)$, with the second index
corresponding to $x_0,\ldots,x_k$. In each block the varying columns
are the last $a$ and the last $b$, respectively. For all other columns
keep only the constant term on $x_0=1$. Use the degrees $h+e_i+f_j$
of Section~\ref{pa:section}. This time the unknowns are ordered first
by the coordinate of $D$, then by $\nu$. The kernel dimensions are
\[
 \begin{array}{c|c|c|rrr}
 k&(a,b)&h&\text{rows}&\text{rank}&m\\\hline
 2&(2,0)&1&222&222&3\\
 2&(1,1)&1&224&224&6\\
 2&(2,0)&2&366&366&24\\
 3&(2,0)&3&1296&1296&54\\
 3&(2,1)&4&2550&2550&40
 \end{array}
\]
To test incidence with the rational normal quintic, take $(k,a,b,h)=(2,2,0,2)$ and
replace the third column of the constant term of $A$ by
$(1,1,1,1,1,1)^\top$ and form the kernel anew. Its dimension remains
$24$. At $(1,0,0)$ the ranks of $c$, $M_c$ and the matrix of the
values of the kernel basis are $6,36,9$, respectively.

\runin{Two parameters}
For $d=3,4,5$ combine the $d-1$ sections with coefficient rows
$T_{500}(d-1,m)$ using $u\in\mathbb P^{d-2}$. For $d=5$ also take a
second set of four sections using $T_{1000}(4,m)$, with the same $c$.
Select the minors by \eqref{app:choice}. To bring the $j$th selected
minor, numbered from zero, to degree $H$ in $x$, multiply it by the
required nonnegative power of
\[
  \begin{cases}
   x_0,& d=3,\\
   \rho_{2000+3j}x_0+\rho_{2001+3j}x_1+\rho_{2002+3j}x_2,&d=4,5 .
  \end{cases}
\]
At bidegree $(H,J)$ take $\Delta_2(H)\times\Delta_{d-2}(J)$.
For $d=5$ the two matrices have the same rank.
\[
\begin{array}{cc|c|c|c|rrr}
 d&(a,b)&h&(\#C,\#L)&(H,J)&\text{points}&n&\text{rank}\\\hline
 3&(2,0)&1&(1,6)&(18,8)&1710&1780&1710\\
 3&(1,1)&1&(1,6)&(19,8)&1890&1960&1890\\
 4&(2,0)&1&(0,6)&(15,6)&3808&3878&3808\\
 4&(1,1)&1&(0,6)&(16,6)&4284&5350&4284\\
 5&(2,0)&2&(0,5)&(18,5)&10640&11800&10615\\
 5&(1,1)&1&(0,5)&(14,5)&6720&7900&6708
\end{array}
\]

In the last two cases the final step of Algorithm~\ref{alg:span} gives
\[
\begin{array}{c|r|r|r}
(a,b)&\text{size of the stacked matrix}&\text{rank}&
                         \dim\mathcal H\\\hline
(2,0)&50\times190&35&50-35=15\\
(1,1)&24\times120&14&24-14=10
\end{array}
\]
By Lemma~\ref{lem:span} these are upper bounds over the general
common parameter family.

\runin{Three parameters}
Use the sections with coefficient rows $T_{500}(l,m)$ separately.
For each take all minors of $L$ of order seven of the least possible
column weight $H$. Evaluate on $\Delta_3(H)$. The ranks are
\[
\begin{array}{c|rrr|rr|r}
 (a,b)&m&l&H&\text{minors per section}&\text{columns}&\text{rank}\\\hline
 (2,0)&54&51&29&108&5508&4960\\
 (2,1)&40&357&40&36&12852&12341
\end{array}
\]
For instance, the first row has six columns of weight four and
three of weight five in $L$. A minor of weight $29$ uses all six
lighter columns and one other column, giving $3\binom97=108$
choices. In both rows the rank is $\binom{H+3}{3}$, as required.

\pdfbookmark[1]{References}{ref:list}

\end{document}